\documentclass[11pt]{amsart}

\usepackage{amsmath,amssymb,amsthm,mathtools}
\usepackage[margin=1.1in]{geometry}
\usepackage{microtype}
\usepackage{xcolor}
\usepackage{graphicx}
\usepackage{tikz}
\usetikzlibrary{patterns.meta}
\usepackage{hyperref}
\usepackage{enumitem}

\newtheorem{theorem}{Theorem}[section]
\newtheorem{proposition}[theorem]{Proposition}
\newtheorem{lemma}[theorem]{Lemma}
\newtheorem{corollary}[theorem]{Corollary}
\newtheorem{maintheorem}{Theorem}

\theoremstyle{remark}
\newtheorem{remark}[theorem]{Remark}

\DeclareMathOperator{\diver}{div}
\DeclareMathOperator{\tr}{tr}
\DeclareMathOperator{\sign}{sign}

\newcommand{\R}{\mathbb{R}}
\newcommand{\Z}{\mathbb{Z}}
\newcommand{\N}{\mathbb{N}}
\newcommand{\TT}{\mathbb{T}^d_L}
\newcommand{\Ld}{\mathcal{L}^d}
\newcommand{\Hd}{\mathcal{H}^{d-1}}
\newcommand{\Id}{\mathrm{I}}
\newcommand{\ub}{\widetilde u}
\newcommand{\cI}{\mathcal{I}}
\newcommand{\cH}{\mathcal{H}}
\newcommand{\cW}{\mathcal{W}}
\newcommand{\cL}{\mathcal{L}}
\newcommand{\cF}{\mathcal{F}}
\newcommand{\II}{\mathrm B_\Gamma}
\DeclareMathOperator{\arsinh}{arsinh}
\DeclareMathOperator{\artanh}{artanh}
\def\Xint#1{\mathchoice
  {\XXint\displaystyle\textstyle{#1}}%
  {\XXint\textstyle\scriptstyle{#1}}%
  {\XXint\scriptstyle\scriptscriptstyle{#1}}%
  {\XXint\scriptscriptstyle\scriptscriptstyle{#1}}%
  \!\int}
\def\XXint#1#2#3{{\setbox0=\hbox{$#1{#2#3}{\int}$}
  \vcenter{\hbox{$#2#3$}}\kern-.5\wd0}}
\def\fint{\Xint-}

\title[A calibration approach to lamellar minimizers]{A calibration approach to lamellar minimizers of the Ohta--Kawasaki and Yukawa energies}
\author{Dario Reggiani}
\address[Dario Reggiani]{Applied Mathematics M\"unster, University of M\"unster\\
	Einsteinstrasse 62, 48149 M\"unster, Germany}
\email{dario.reggiani@uni-muenster.de}

\begin{document}

\begin{abstract}
	We construct a calibration field for the sharp-interface Ohta--Kawasaki energy and its Yukawa-screened counterpart with symmetric composition. For each admissible configuration, the energy excess over the energy density of the optimal lamella is written as the sum of three nonnegative terms: an interfacial term measuring the misalignment of the field with the normal to the interface, a volume term measuring the excess of its amplitude, and a volume term measuring its deviation from a locally one-dimensional structure. The calibrating vector field depends on the field generated by the competitor configuration itself. As a consequence, in every dimension $d\ge2$ and under periodic and zero-flux Neumann boundary conditions, we prove that periodic lamellae are the only global minimizers whenever their optimal width is compatible with the domain. When the composition has a non-zero average, for the Ohta--Kawasaki energy, the same calibration construction gives an identity with a signed remainder. Combining this identity with the uniform regularity of global minimizers of Ohta--Kawasaki and an absorption estimate, we prove that in dimensions $2\le d\le7$, for sufficiently small average composition, the optimal biased stripes are the only global minimizers whenever they are compatible with the domain.
\end{abstract}

\maketitle

\subsection*{AI usage statement}
\noindent Large language models contributed decisively to this work. We describe their role in chronological order. The calibration for the Ohta--Kawasaki energy with nonzero average composition was first produced in dimension two by OpenAI's ChatGPT-6 Astra, in an exploratory exchange in which the author asked for an explicit threshold on $|m|$ below which the minimality of biased stripes could be proved in $d=2$. To do so, the model found the calibration and an explicit, although extremely small, threshold of order $2^{-20000}$, essentially without further input from the author. The calibration was exploiting a particular two-dimensional structure (see Remark \ref{rem:2d}), and so it was not clear if it was possible to extend it in higher dimensions. This exploration was then not pursued further at the time.

Later, the author wanted to try a strategy to tackle the minimality of biased lamellae for the Ohta--Kawasaki energy at non-zero composition (for $d=2,3$): turn the comparison certificate in \cite{R} into a quantitative rigidity estimate, and combine it with the local minimality argument of \cite{AFM}, and uniform density estimates of \cite{ACO}. When the author discussed this strategy with the same model, it observed that the resulting threshold for the non-zero average would likely depend on the size of the torus, and suggested exploring the calibration path instead. At the author's request, it found a way to generalize the calibration to every dimension. It then proposed a strategy to obtain a threshold independent of the torus, based on the uniform regularity of global minimizers and on an absorption estimate (which ideas are essentially contained in Lemma~\ref{lem:regularty}, Proposition~\ref{prop:absorbtion} and Lemma~\ref{lem: curv}). In further exchanges with the same model, the calibration was then extended to the Yukawa energy (Section~\ref{sec: cali}).

Anthropic's Claude Opus 5.5 was then used to rewrite several arguments. In particular, it found a simpler argument for the proof of Proposition~\ref{prop:absorbtion}, and it gave alternative proofs of some of the estimates on the coefficients in Section~\ref{sec: cali}. The same Claude model was also then used in drafting some parts of the text and produce some of the figures. The author verified all arguments and rewrote the proofs in the present form. The author takes full responsibility for the content of this paper.

\section{Introduction}\label{sec:introduction}

The competition between interfacial energy and nonlocal repulsion
is a fundamental mechanism underlying pattern formation and symmetry
breaking. Interfacial energy favours the formation of large domains,
whereas repulsive interactions favour their subdivision into smaller
regions. The balance between these effects can select a characteristic
length scale and give rise to ordered patterns, including droplets,
cylinders, and lamellae.
The formation of layered patterns selects a preferred direction,
even when the interfacial energy and the interaction kernel are isotropic.
A central example is the Ohta--Kawasaki model,
introduced in \cite{OK86} to describe microphase separation in diblock
copolymer melts.

A diblock copolymer consists of two chemically distinct polymer
blocks joined by a covalent bond. The incompatibility of the two
blocks favours segregation, while their connectivity prevents
separation into macroscopically large pure phases.
The relative length of the two blocks determines the morphology.
For symmetric and weakly asymmetric copolymers, lamellar phases of
alternating layers are observed experimentally and predicted by
mean-field theory, whereas strongly asymmetric compositions lead to
cylindrical, spherical or gyroid structures.
The Ohta--Kawasaki functional describes this mechanism through a
local phase-separation energy coupled to a nonlocal term of
Coulomb type (see the derivation from a mean-field description in
\cite{CR03}).

In the standard formulation, on a domain $\Omega\subset\R^d$,
the diffuse-interface energy takes the form
\[
\int_\Omega
\left(
\frac{\varepsilon}{2}|\nabla u|^2
+ \frac{1}{\varepsilon}W(u)
\right)\,dx
+
\gamma
\bigl\langle u-m,(-\Delta)^{-1}(u-m)\bigr\rangle .
\]
Here $u$ is a parameter which describes the local composition,
$W$ is a suitable double-well potential, $\varepsilon$ is a parameter measuring the
thickness of the transition layers, and the quantity
\[
m=\fint_\Omega u\,dx
\]
is the prescribed average composition.
In the sharp-interface description, the order parameter takes
values in $\{-1,1\}$ and the local contribution becomes an
interfacial energy. Absorbing the surface-tension constant into
$J>0$, the resulting functional is
\[
J|Du|(\Omega)+\gamma \bigl\langle u-m,(-\Delta)^{-1}(u-m)\bigr\rangle,
\qquad u\in BV(\Omega;\{-1,1\}).
\]

\begin{figure}[h]
	\centering
	{\setlength{\tabcolsep}{2pt}%
	\begin{tabular}{cccc}
		\includegraphics[width=.23\textwidth]{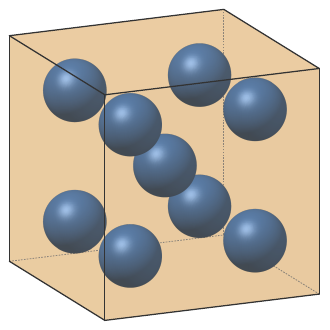} &
		\includegraphics[width=.23\textwidth]{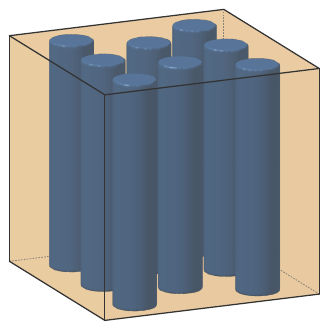} &
		\includegraphics[width=.23\textwidth]{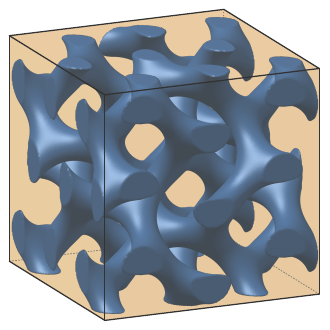} &
		\includegraphics[width=.23\textwidth]{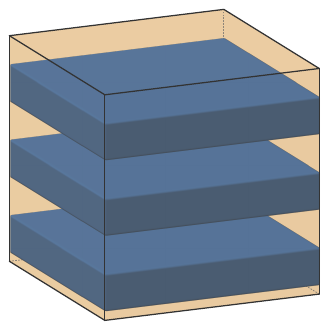}\\
		(a) & (b) & (c) & (d)
	\end{tabular}}
	\caption{Schematic morphologies of microphase separation in diblock copolymers, where only one of the two phases is drawn. Asymmetric blocks: spheres (a), cylinders (b), gyroid (c). Equal block lengths: lamellae (d).}
	\label{fig:morphologies}
\end{figure}

A closely related class of models is obtained if one replaces the
Coulomb interaction with a screened Coulomb (also called Yukawa) interaction.
At the operator level, this amounts to replacing the inverse
Laplacian with $(-\Delta+\lambda^2)^{-1}$, for some $\lambda>0$.
Screened repulsive interactions are particularly relevant to
charged colloidal suspensions and models of protein solutions.
In these systems, short-range attraction can compete with
electrostatic repulsion screened by the surrounding medium,
leading to aggregation and spatially modulated structures
(see for instance \cite{Stradner04,CCA15}).

In the present paper we study the sharp-interface energies on the
flat torus $\TT=\R^d/(L\Z)^d$ with periodic boundary conditions, and on
the cube $Q_L=(0,L)^d$ with homogeneous Neumann boundary conditions,
namely
\[
\mathcal E_{\lambda,J,\gamma}(u)=J|Du|(\Omega)+\gamma\bigl\langle u,(-\Delta+\lambda^2)^{-1}u\bigr\rangle,\qquad
\mathcal E^m_{J,\gamma}(u)=J|Du|(\Omega)+\gamma\bigl\langle u-m,(-\Delta)^{-1}(u-m)\bigr\rangle,
\]
for $u\in BV(\Omega;\{-1,1\})$, where $\Omega$ is either the torus or the
cube and the inverse operators are taken with the corresponding
boundary conditions. For $\lambda=0$, the first functional is the
Ohta--Kawasaki energy with zero average, while for $\lambda>0$ it is the
Yukawa energy with free average. The second functional is the
Ohta--Kawasaki energy with prescribed average $m$. 
In both cases our interest is in the exact selection of lamellar
configurations, namely periodically alternating parallel layers whose
widths are determined by the competition between the two terms.
In contrast with \cite{R}, the approach in this paper is based on the use of a calibration. That is, we derive an identity expressing the energy excess over the optimal lamellar energy density as a sum of non-negative terms.

\subsection{Overview of the literature}
\label{subsec:literature}

The first rigorous results on periodic pattern selection were obtained
in one dimension. In \cite{Mu93} M\"uller proved periodicity of minimizers
for a related singularly perturbed variational problem with diffuse interfaces.
For the diblock copolymer functional, in both the diffuse and sharp-interface cases, Ren and Wei \cite{RW00,RW03} studied the structure of minimizers and the emergence of
increasingly fine periodic oscillations in singular limits.
We also refer to \cite{GLL09b} for a proof of periodicity of minimizers for reflection positive potentials, and to \cite{FL19} for a different proof of the periodicity of minimizers in the Coulomb case.

In higher dimensions, the difficulty is of a different nature.
The isotropy of the interfacial energy and interaction kernel
supplies no preferred a priori orientation in the ambient space.
Proving that minimizers are one-dimensional structures requires excluding arbitrary
multidimensional competitors, including configurations with curved
or rearranged layers.
A fundamental result of Alberti, Choksi, and Otto \cite{ACO}
shows that the energy of minimizers of the sharp-interface
Ohta--Kawasaki functional is approximately uniformly distributed
over subdomains that are large compared with the intrinsic length
scale (see also \cite{Spa09} for the diffuse-interface case).

Concerning the case of critical points and local minimality, Ren and Wei
\cite{RW05} studied perturbed lamellar solutions and their stability.
Choksi and Sternberg \cite{CS} derived the first and second
variations of the sharp-interface nonlocal isoperimetric functional.
Acerbi, Fusco, and Morini \cite{AFM} proved that strict positivity
of the second variation implies quantitative local minimality with
respect to $L^1$ perturbations (see also \cite{JP17} for the Neumann
case and \cite{Fio26} for related anisotropic local and global
minimality results for a lamella).
On the other hand, Cristoferi \cite{Cri18} constructed locally minimizing periodic
configurations near strictly stable periodic constant-mean-curvature
hypersurfaces. Acerbi, Chen, and Choi in \cite{ACC22} also obtained further
criteria for the local minimality of lamellae.

Global minimality has been established in particular geometric or
parameter regimes. Sternberg and Topaloglu \cite{ST} proved that, on
the flat two-dimensional torus, a single lamellar region is globally
minimizing for sufficiently weak nonlocal interaction and an
appropriate range of volume fractions (generalized also in higher dimension in \cite{AFM}). Morini and Sternberg
\cite{MS14} proved that minimizers in sufficiently thin domains are
striped, with transitions in the optimal number of layers as the
interaction strength varies. In both cases, the domain geometry or the
closeness to the local isoperimetric problem allows a complete
description of minimizers. Recently, in \cite{R}, global minimality of periodic
lamellae is proven for the isotropic Ohta--Kawasaki and Yukawa energies with
$m=0$ in dimensions $2\le d\le7$, and all global minimizers, under a compatibility condition, are characterized. The proof relies on radial comparison kernels acting as dual certificates. The features of these kernels are responsible for the restriction on the dimension.

There is also a complementary literature concerning the small-mass regimes,
which correspond to strongly asymmetric compositions.
In particular, the geometry of individual droplets and the minimality of balls at
small mass are studied in \cite{CiSp13,KM13,KM14,Jul14,BC14,FFMMM15,CR25}.
Effective energies, droplet distributions, and confinement are instead
analyzed in \cite{Mur10,CP10,CP11,GMS13,GMS14,KMN16,KMN20,ABCT20,FLS26}.

An analogous competition also arises in spin systems with short-range
ferromagnetic and long-range antiferromagnetic interactions. There,
lamellar patterns are expected to minimize the energy in suitable
regimes near the ferromagnetic transition, that is, when $J$
approaches a critical value $J_c$. For these systems and related
mean-field models, reflection positivity and localization have led
to periodic-ordering results \cite{GLL06,GLL09}, asymptotic optimality
of stripes \cite{GLS14}, and exact striped ground states near the
transition for sufficiently rapidly decaying interactions \cite{GS16}.

In the continuum setting, the main line of results
is based instead on a blow-down near the critical interaction strength.
As $J\to J_c^-$, the optimal period diverges. Then, after rescaling the lengths
by this period, one has that the energy $\Gamma$-converges to a limiting functional
with a structure encoding the competition between the local and the nonlocal terms.
For energies with an $\ell^1$-anisotropic perimeter and power-law
interactions with $p>2d$, Goldman and Runa \cite{GR19} identified such a limiting functional and showed that it is finite only on states that are striped.
Subsequently, Daneri and Runa \cite{DR19} transferred this rigidity back to
the original functional for $J$ suitably close to $J_c$ and for $p\ge d+2$.
Indeed, for the relevant exponents, one has that the limiting functional penalizes corners
infinitely, which forces interfaces to be flat and aligned with the
preferred directions. This then yields exact periodic stripe formation
(see also \cite{Ker22}).
Related results also extend to diffuse-interface models \cite{DKR22}.
For Yukawa-type interactions with $\ell^1$ anisotropy \cite{DR20},
the corresponding limiting penalty acts as a hard-core constraint
between neighbouring interfaces.
For the screened energy considered here, the critical value is
$J_c=\gamma\lambda^{-3}$, and thus the near-critical regime corresponds to
stripe widths much larger than the screening length.
Finally, Daneri and Runa in \cite{DR24} obtained the first rigorous
proof of spontaneous lamellar pattern formation for fully isotropic
continuum energies. In this case, for power-law kernels with exponent $p\ge d+3$,
the limiting functional penalizes the curvature of interfaces
infinitely, so its finite-energy states are lamellar.
As a consequence, for $J$ sufficiently close to $J_c$, minimizers are
close to periodic lamellae, and a stability argument around stripes then upgrades this
closeness to exact global minimality of periodic lamellae.

\smallskip
\noindent\emph{Calibrations.}
The method of calibrations provides a sufficient condition for
minimality by constructing an auxiliary vector field, or differential
form, which bounds the energy from below by a null Lagrangian and
attains the bound on the candidate minimizer. Its origins actually go back to
Wirtinger and de Rham \cite{Wir36,dR69}, and the theory was developed
by Harvey and Lawson \cite{HL82} for minimal sub-manifolds. Calibration
arguments have since been used for minimal cones, such as the Simons
cone \cite{DPP09}, and, using paired calibrations, for soap films and
interfaces separating several phases \cite{LM94}. For free-discontinuity
problems, Alberti, Bouchitt\'e, and Dal Maso \cite{ABDM03} introduced a
calibration method for the Mumford--Shah functional, later extended also to
local calibrations in \cite{MM01}. Moreover, Alberti, Ambrosio, and Cabr\'e in
\cite{AAC01} used a calibration technique to prove local minimality property of
monotone solutions of the Allen--Cahn equation. Calibrations also yield
proofs of the isoperimetric inequality in \cite{Hel94}, and of stability
inequalities for the Plateau problem \cite{DPM14}. Recently, Hensel and Laux \cite{HL26} also gave a
calibration proof of the sharp quantitative isoperimetric inequality. 
Similar techniques are also pivotal for the weak-strong uniqueness and
stability theory for multi-phase mean curvature flow \cite{FHLS25}.
For nonlocal perimeters, calibrations have been also used in \cite{Cab20,Pag20}. A calibration technique was also recently used to prove uniqueness and radial symmetry of magnetic skyrmions in
\cite{DFMSS26}. Finally, in the context of crystallization, Muratov and Simon \cite{MS26} also recently announced a calibration proof that triangular lattices uniquely minimize the energy of point charges in the plane interacting through the three-dimensional Coulomb potential. To the best of our knowledge, calibration arguments have not been used so far for isoperimetric problems with Coulomb or Yukawa competing interactions.

\subsection{Overview of the results and proof strategy}

We first consider zero preferred composition, under periodic and
zero-flux Neumann boundary conditions, in every dimension $d\ge2$.
As in \cite{R}, the relevant length scale is the width $h$ that
minimizes the energy density among periodic stripes, which is
characterized by $J=\gamma j_\lambda(h)$, where $j_\lambda$ is defined
in Section~\ref{sec:setting}. In the unscreened case this gives
$h=(12J/\gamma)^{1/3}$, while in the screened case a finite optimal
width exists precisely when $0<J/\gamma<\lambda^{-3}$. By scaling, we
set $\gamma=1$, and we write $\mathcal E_{\lambda,J}:=\mathcal E_{\lambda,J,1}$ and
$\mathcal E^m_J:=\mathcal E^m_{J,1}$. Our first main result (Theorem~\ref{thm:unified}) is
the exact identity
\[
\mathcal E_{\lambda,J}(u)-\sigma_\lambda(h)L^d=\cI(u)+\cH(u)+\cW_\lambda(u) \geq 0,
\]
valid for every admissible configuration $u$, where
$\sigma_\lambda(h)$ is the optimal stripe energy density. The three
terms on the right-hand side are nonnegative. As a consequence, we obtain the following result, which extends the
results of \cite{R} to every dimension $d\ge2$ (see
Theorem~\ref{thm:min} and Corollary~\ref{cor:neumann} for the precise
statements).

\begin{maintheorem}\label{thm:A}
	Let $d\ge2$, $\lambda\ge0$ and $J>0$, with $J<\lambda^{-3}$ if $\lambda>0$, and let $h>0$ be the optimal stripe width, that is, $J=j_\lambda(h)$. Then, on the torus $\TT$ and on the cube $Q_L$, periodic lamellae of width $h$ are global minimizers of $\mathcal E_{\lambda,J}$, that is, of the Ohta--Kawasaki energy with zero average ($\lambda=0$) and of the Yukawa energy with free average ($\lambda>0$), whenever they are compatible with the domain, i.e. whenever $|a|=L/(2h)$ for some $a\in\Z^d$ on the torus, and $L/h\in\N$ on the cube. In this case, they are the only global minimizers.
\end{maintheorem}

The identity is obtained by calibrating the perimeter with a vector
field built from the flux and the potential generated by the configuration itself.
Let $v$ be the potential associated with $u$ and $b=-\nabla v$ its
field. We set
\[
z=\beta_\lambda(|b|)\,\frac{b}{|b|},
\]
where $\beta_\lambda$ is an explicit profile with values in $[0,1]$,
determined by the optimal lamella. Since $|z|\le1$, we get
\[
J|Du|(\TT)=J\int_{\TT}u\,\diver z\,dx+\cI(u),\qquad
\cI(u)=2J\int_{\partial^*E}\bigl(1-z\cdot\nu_E\bigr)\,d\Hd\ge0 .
\]
The term $\cI$ is of the same form as the ones appearing in
\cite{FHLS25,HL26}. It vanishes exactly when, on the interface,
$b$ is an outer normal vector of modulus at least $A$, where $A$
is the maximal modulus attained by the field relative to the optimal
lamella. 
The profile $\beta_\lambda$ above is chosen so that the density $|b|^2+\lambda^2v^2+Ju\,\diver z$ equals the optimal energy density, up to the nonnegative term $\cH$ which is non-zero if $|b|>A$, and up to
a remainder vanishing if $b$ is locally one-dimensional. This last
remainder has a priori no sign. We thus remove its indefinite part by subtracting
a divergence term, whose flux through the interface vanishes, and
we complete the squares. The result is the nonnegative term
$\cW_\lambda$, which measures how far $Db$ is from the rank-one
structure of the optimal lamella. Unlike classical calibrations, the
calibrating field also depends on the structure of the competitor. The identity is exact for every configuration. The three terms vanish simultaneously only
on optimal lamellae yielding also the complete characterization of the
minimizers (under some compatibility assumptions). The Neumann case follows by even reflection. In Subsection~\ref{sec: ideas} we explain how all the objects of the
construction are forced by requiring the identity to be exact on the
optimal lamella.

We then consider the unscreened energy with nonzero average
$m\in(-1,1)$. In this case, for $|m|$ small, the natural expected candidates are the
optimal biased stripes. That is, periodic stripes whose positive and
negative layers have widths proportional to $1+m$ and $1-m$,
respectively, and whose period minimizes the energy density among such
profiles. The same construction of before using calibrations yields an identity
(Proposition~\ref{prop:mean}) in which the energy excess over the
optimal biased stripe energy density equals non-negative terms of the
same type as above, plus a remainder proportional to $m$, but which has no
sign in general. This is unavoidable: a nonnegative remainder
for every $m$ would imply the global minimality of biased stripes for
every average, which is numerically false when $|m|$ is close to $1$,
where configurations of droplets have lower energy. We remark that in one dimension, the periodicity of minimizers is known for every
average composition (see \cite{RW03,FL19} for the Coulomb case and \cite{GLL09b} for general reflection positive potentials). In higher dimensions, our second
main result is the following (see Theorem~\ref{thm:biased} and
Corollary~\ref{cor:biasedneumann} for the precise statements).

\begin{maintheorem}\label{thm:B}
	Let $2\le d\le7$. There exists $m_d>0$ (depending only on the dimension) such that, for every $J>0$ and every average $m$ with $|m|<m_d$, on the torus $\TT$ and on the cube $Q_L$, the optimal biased stripes are global minimizers of the Ohta--Kawasaki energy $\mathcal E^m_J$ whenever they are compatible with the domain. In this case, they are the only global minimizers.
\end{maintheorem}

The proof combines the calibration identity with two further ingredients. First,
building on \cite{ACO,AFM}, we show that global minimizers on large
tori have interfaces of class $C^{3,\alpha}$, with curvature bounds and
reach bounded from below uniformly in the size of the torus, and that,
for a suitable normalization of the potential, they satisfy the
Euler--Lagrange equation $JH+2v=0$ on the interface (see Lemma~\ref{lem:regularty}). 
This is exactly where the restriction $d\le7$ enters. Second, for such configurations we prove an absorption estimate (Proposition~\ref{prop:absorbtion}) where the signed remainder is bounded by a constant multiple of the nonnegative part of the identity,
uniformly in the size of the torus. It is then absorbed for $|m|$
small. A key step is a cancellation property of the total mean
curvature (Lemma~\ref{lem: curv}): under uniform bounds on the
curvature and its derivative, on the reach, and on the inradius of $E$,
the integral of $H$ over the interface is controlled by the squared
$L^2$ norms of the second fundamental form and of its derivative. Away
from the set where the curvature is not small, the phase $E$ is a
union of thin slabs bounded by two almost flat faces, whose
contributions to the total mean curvature cancel to first order.

The paper is organized as follows. In Section~\ref{sec:notation} we
fix the notation. In Section~\ref{sec:setting} we introduce the setting
and explain the ideas of the construction in the unscreened case with
$m=0$. In Section~\ref{sec: cali} we construct the calibration for the
Ohta--Kawasaki and Yukawa energies, prove the identity, and deduce the
global minimality of lamellae. Finally, in Section~\ref{sec:mean} we
treat the case of a nonzero average.

\subsection{Outlook}

We remark that the threshold $m_d$ in Theorem~\ref{thm:biased} is not explicit. This is due to the fact that the proof of Lemma~\ref{lem:regularty} relies on compactness arguments. Even making every step quantitative and following the constants line by line, it is unlikely that this strategy would give a threshold of order $10^{-1}$ in $d=2,3$, which is the range where stripes are expected to be minimizers (at least in dimension two, see \cite{CMW11}). Reaching it requires probably new ideas.

\subsection*{Acknowledgments} 
\noindent This work was supported by the Deutsche Forschungsgemeinschaft (DFG, German Research Foundation)  under the Germany's Excellence Strategy EXC 2044/2-390685587, Mathematics M\"unster: Dynamics--Geometry--Structure.

\section{Notation and preliminaries}\label{sec:notation}

\noindent\textbf{General notation.} The symbols $|x|$ and $x\cdot y$ denote the Euclidean norm and scalar product, and $e_1,\dots,e_d$ are the coordinate unit vectors. For $r>0$ and $x\in\R^d$ we set
\[
B_r(x):=\{y\in\R^d:\ |y-x|<r\},\qquad B_r:=B_r(0),\qquad \mathbb S^{d-1}:=\partial B_1,
\]
and we denote by $Q_r(x):=x+\bigl(-\tfrac r2,\tfrac r2\bigr)^d$ the open cube of side $r$ centred at $x$, while $Q_L:=(0,L)^d$. For $e\in\mathbb S^{d-1}$, the hyperplane orthogonal to $e$ is $e^\perp:=\{y\in\R^d:\ y\cdot e=0\}$. We write $x=(x',x_d)\in\R^{d-1}\times\R$, and we set
\[
B'_r:=\{x'\in\R^{d-1}:\ |x'|<r\},\qquad \mathbf C_r:=B'_r\times(-r,r).
\]
For a nonempty set $F\subset\R^d$, we write $\mathrm{dist}(x,F):=\inf_{y\in F}|x-y|$.

We denote with $\Ld$ the Lebesgue measure on $\R^d$ and by $\mathcal H^k$ the $k$-dimensional Hausdorff measure. For a measurable set $E$, we write $|E|:=\Ld(E)$, $\mathbf 1_E$ for its characteristic function, and $E\triangle F:=(E\setminus F)\cup(F\setminus E)$ for the symmetric difference. Equalities between measurable sets or functions are understood up to Lebesgue-null sets, unless otherwise stated. For a Radon measure $\mu$ and a Borel set $A$, the restriction of $\mu$ to $A$ is $(\mu\llcorner A)(B):=\mu(A\cap B)$.

For $L>0$, the torus $\TT:=\R^d/(L\Z)^d$ is endowed with the measure induced by the Lebesgue measure, so that $|\TT|=L^d$. A function on $\TT$ is identified with its $L$-periodic lift to $\R^d$, and we use the same symbol for both. Similarly, the periodic lift of a set $E\subset\TT$ is the $(L\Z)^d$-periodic subset of $\R^d$ whose projection on $\TT$ is $E$. Integration over the torus means integration over a fundamental cell, for instance $[0,L)^d$, and translations, balls and cubes in $\TT$ are understood through the periodic lift. If $\Omega$ is a measurable domain or a torus with $0<|\Omega|<\infty$, the average of $u\in L^1(\Omega)$ is
\[
\fint_\Omega u\,dx:=\frac{1}{|\Omega|}\int_\Omega u\,dx ,
\]
and the pairing $\langle u_1,u_2\rangle$ denotes $\int_\Omega u_1u_2\,dx$ for real-valued $u_1,u_2\in L^2(\Omega)$. We use the usual Sobolev space $H^1(\Omega)$ of $L^2$ functions with first weak derivatives in $L^2$.

\medskip
\noindent\textbf{Functions of bounded variation and perimeter.} For an open set $\Omega\subset\R^d$, the space $BV(\Omega)$ consists of the functions $u\in L^1(\Omega)$ whose distributional gradient $Du$ is a finite $\R^d$-valued Radon measure, and $|Du|$ denotes its total variation measure. On a torus the definition uses smooth periodic test fields; in particular, the variation on a torus includes any jump across the identified faces of a fundamental cell. On $Q_L$, instead, $|Du|(Q_L)$ is the relative variation inside the cube and contains no contribution from its faces. A measurable set $E$ has finite perimeter in $\Omega$ if $\mathbf 1_E\in BV(\Omega)$, and in this case $P(E;\Omega):=|D\mathbf 1_E|(\Omega)$. We denote by $\partial^*E$ its reduced boundary and by $\nu_E$ its measure-theoretic outer unit normal, so that
\[
D\mathbf 1_E=-\nu_E\,\Hd\llcorner\partial^*E,\qquad |D\mathbf 1_E|=\Hd\llcorner\partial^*E .
\]
Among the representatives of $E$ we always choose one with $\partial E=\overline{\partial^*E}$, see \cite[Chapter~12]{Mag}. If $\partial E$ is of class $C^1$, then $\partial^*E=\partial E$ and $\nu_E$ is the classical outer unit normal. We write $BV(\Omega;\{-1,1\})$ for the $BV$ functions taking only the values $-1$ and $1$ almost everywhere. For such a function, with $E:=\{u=1\}$, one has
\[
u=2\mathbf 1_E-1,\qquad Du=-\nu_E\,|Du|,\qquad |Du|=2\,\Hd\llcorner\partial^*E,\qquad |Du|(\Omega)=2P(E;\Omega).
\]
For $g\in BV(\Omega)$, scalar, vector or matrix valued, $[g]=g^+-g^-$ denotes the usual jump of $g$.  We use the same notation whenever the one-sided traces on $\partial^*E$ exist.

\medskip
\noindent\textbf{$\Lambda$-minimizers and excess.} Let $\Lambda\ge0$ and $r_0>0$. A set $E\subset\TT$ of finite perimeter is a \emph{$(\Lambda,r_0)$-minimizer of the perimeter} if
\[
P(E;\TT)\le P(F;\TT)+\Lambda|E\triangle F|\quad\text{whenever } E\triangle F\subset\subset B_r(x),\ x\in\TT,\ 0<r\le r_0 .
\]
For $x\in\partial E$ and $r>0$, the \emph{spherical excess} of $E$ at $x$ at scale $r$ is
\[
\mathbf e(E,x,r):=\inf_{e\in\mathbb S^{d-1}}\frac{1}{r^{d-1}}\int_{\partial^*E\cap B_r(x)}\frac{|\nu_E-e|^2}{2}\,d\Hd ,
\]
see \cite[Chapter~22]{Mag}. It measures how far $\partial E$ is from a hyperplane inside $B_r(x)$. At points where $\partial E$ is of class $C^1$ it tends to $0$ as $r\downarrow0$.

\medskip
\noindent\textbf{Hypersurfaces.} Let $\Gamma=\partial E$ be a compact hypersurface of class $C^2$ without boundary, in $\R^d$ or in $\TT$, oriented by the outer unit normal $\nu=\nu_E$, and let $T_y\Gamma=\nu(y)^\perp$ be its tangent space at $y\in\Gamma$. For a vector $w\in\R^d$ at a point $y\in\Gamma$ we write $w_{\tan}:=w-(w\cdot\nu(y))\,\nu(y)$. For $\tau\in T_y\Gamma$ and a $C^1$ map $X$ on $\Gamma$, scalar or vector valued, $\partial_\tau X$ denotes the derivative of $X$ along $\tau$. The tangential gradient $\nabla^\Gamma g$ of a $C^1$ function $g$ on $\Gamma$ is the vector of $T_y\Gamma$ such that $\nabla^\Gamma g\cdot\tau=\partial_\tau g$ for every $\tau\in T_y\Gamma$. Equivalently, $\nabla^\Gamma g=(\nabla g)_{\tan}$ for every $C^1$ extension of $g$. For a $C^1$ vector field $X$ on $\Gamma$, its tangential divergence is $\diver_\Gamma X:=\sum_{i=1}^{d-1}\tau_i\cdot\partial_{\tau_i}X$, where $\tau_1,\dots,\tau_{d-1}$ is an orthonormal basis of $T_y\Gamma$. If $X$ is tangent to $\Gamma$, its covariant derivative is $\nabla^\Gamma_\tau X:=(\partial_\tau X)_{\tan}$, and covariant derivatives of tangent tensor fields are defined by the Leibniz rule. For instance, $(\nabla^\Gamma_\tau\II)X:=\nabla^\Gamma_\tau(\II X)-\II\,\nabla^\Gamma_\tau X$. Tensors on $T_y\Gamma$ are paired by the Hilbert--Schmidt product $\langle\cdot,\cdot\rangle$, computed in any orthonormal basis of $T_y\Gamma$, and $|\cdot|$ is the corresponding norm.

The second fundamental form $\II(y)$ is the endomorphism $\tau\mapsto\partial_\tau\nu(y)$ of $T_y\Gamma$. It is symmetric, and we identify it with the bilinear form $(\tau,\sigma)\mapsto\sigma\cdot\II(y)\tau$. Its eigenvalues are the principal curvatures of $\Gamma$ at $y$, and the mean curvature is given by
\[
H:=\tr\II=\diver_\Gamma\nu .
\]
With this convention, $H=(d-1)/r$ for $\partial B_r$. Moreover, $|H|\le\sqrt{d-1}\,|\II|$.

\medskip
\noindent\textbf{Reach.} Following \cite{Fed59}, a closed set $\Gamma\subset\R^d$ has \emph{reach at least $\rho>0$} if every $x\in\R^d$ with $\mathrm{dist}(x,\Gamma)<\rho$ has a unique nearest point in $\Gamma$. When $\Gamma=\partial E$, we speak of \emph{two-sided reach}, to stress that both the points of $E$ and those of its complement are considered. For $\Gamma\subset\TT$, these notions refer to its periodic lift. If $\Gamma$ is a $C^2$ hypersurface with two-sided reach at least $\rho$, then its principal curvatures are bounded by $1/\rho$ in absolute value (see for instance \cite[Theorem~2.5 and Remark~2.8]{Dal18}). Moreover, since $\pm\nu(y)$ are normal vectors to $\Gamma$ at $y$, the point $y$ is the unique nearest point of $y+t\nu(y)$ on $\Gamma$ for $|t|<\rho$. In particular, the map $(y,t)\mapsto y+t\nu(y)$ is injective on $\Gamma\times(-\rho,\rho)$, and $\mathrm{dist}(y+t\nu(y),\Gamma)=|t|$.

\medskip
\noindent\textbf{One-dimensional configurations.} We call a function $u:\R^d\to\{-1,1\}$ \emph{one-dimensional}, or \emph{striped}, if there exist $\nu\in\mathbb S^{d-1}$ and $g\in BV(I;\{-1,1\})$ for every bounded open interval $I\subset\R$, such that $u(x)=g(x\cdot\nu)$ for almost every $x\in\R^d$. For a function on $\TT$ this definition refers to its periodic lift, and for a function on $Q_L$ the identity is required for almost every $x\in Q_L$. We use the same terms for the positive phase $\{u=1\}$. If $g$ is nonconstant, its jumps describe complete parallel interfaces, the regions between consecutive interfaces are the \emph{layers}, and the distance between consecutive interfaces is the \emph{layer width}. We use the words \emph{lamellae} and \emph{periodic stripes} as synonyms.

\section{Setting and main ideas}\label{sec:setting}

\subsection{Setting}

Let $d\ge2$, $L>0$, $\lambda\ge0$ and $J,\gamma>0$. We work either on the
flat torus $\TT$ or on the cube $Q_L$.

\medskip
\noindent\textbf{Configurations.} Let $\Omega\in\{\TT,Q_L\}$. For
$u\in BV(\Omega;\{-1,1\})$ we always write $E:=\{u=1\}$, as in Section~\ref{sec:notation}. The admissible classes are
\[
	\mathcal A_\lambda(\Omega):=
	\begin{cases}
		BV(\Omega;\{-1,1\}), & \lambda>0,\\
		\bigl\{u\in BV(\Omega;\{-1,1\}):\ \fint_{\Omega}u=0\bigr\}, & \lambda=0.
	\end{cases}
\]

\medskip
\noindent\textbf{Potentials and energies.} For $u\in\mathcal A_\lambda(\Omega)$
we denote by $v=R^{\mathrm{per}}_\lambda u$ the periodic solution of
$-\Delta v+\lambda^2v=u$ on $\TT$, and by $v=R^{N}_\lambda u$ the weak
solution of the same equation on $Q_L$ with zero-flux Neumann boundary
condition, that is,
\[
	\int_{Q_L}\bigl(\nabla v\cdot\nabla\psi+\lambda^2v\psi\bigr)\,dx
	=\int_{Q_L}u\,\psi\,dx\qquad\text{for every }\psi\in H^1(Q_L).
\]
For $\lambda=0$ these problems are solvable because $u$ has zero average, and
we normalize $\fint v=0$, for $\lambda>0$ no constraint on the average is
needed. For $\flat\in\{\mathrm{per},N\}$ we set
\[
	N^\flat_\lambda(u):=\langle u,R^\flat_\lambda u\rangle
	=\int_\Omega \bigl(|\nabla v|^2+\lambda^2v^2\bigr)\,dx,\qquad
	\mathcal E^\flat_{\lambda,J,\gamma}(u):=J|Du|(\Omega)+\gamma N^\flat_\lambda(u).
\]
Since $\mathcal E^\flat_{\lambda,J,\gamma}=\gamma\,\mathcal E^\flat_{\lambda,J/\gamma,1}$, we set
$\gamma=1$ throughout, and all statements extend to general $\gamma>0$ by
replacing $J$ with $J/\gamma$. We write
\[
	\mathcal E_{\lambda,J}:=\mathcal E^{\mathrm{per}}_{\lambda,J,1},\qquad
	\mathcal E^N_{\lambda,J}:=\mathcal E^N_{\lambda,J,1}.
\]
For $\lambda=0$ we call $\mathcal E_{0,J}$ and $\mathcal E^N_{0,J}$ the Ohta--Kawasaki energies, and for $\lambda>0$ we call $\mathcal E_{\lambda,J}$ and $\mathcal E^N_{\lambda,J}$ the Yukawa energies.
On the torus we define the field
\[
	b:=-\nabla v,\qquad n:=b/|b|\ \ (|b|>0),\qquad
	\ub:=\diver b=u-\lambda^2v ,
\]
so that $Db=-D^2v$ is symmetric, $\ub=u$ for $\lambda=0$, and
\begin{equation}\label{eq:energy}
	\mathcal E_{\lambda,J}(u)=J|Du|(\TT)+\int_{\TT}\bigl(|b|^2+\lambda^2v^2\bigr)\,dx .
\end{equation}

\medskip
\noindent\textbf{Stripes and parameters.} For $h>0$, $\nu\in\mathbb S^{d-1}$
and $\varphi\in\R$, the periodic stripes
\[
	U_{h,\nu,\varphi}(x):=\sign\cos\Bigl(\frac{\pi}{h}\,x\cdot\nu+\varphi\Bigr)
\]
have layers of width $h$ and period $2h$ in the direction $\nu$. They define
functions on $\TT$ if and only if $\nu=2ha/L$ for some $a\in\Z^d$, which then
satisfies $|a|=L/(2h)$. For $h>0$ let
\[
	j_\lambda(h):=\frac{\sinh(\lambda h)-\lambda h}{\lambda^3\bigl(1+\cosh(\lambda h)\bigr)},\qquad
	\sigma_\lambda(h):=\frac{\cosh(\lambda h)-1}{\lambda^2\bigl(1+\cosh(\lambda h)\bigr)}
	\qquad(\lambda>0),
\]
and $j_0(h):=h^3/12$, $\sigma_0(h):=h^2/4$. If $J=j_\lambda(h)$, stripes of
width $h$ are optimal among periodic stripes and $\sigma_\lambda(h)$ is their
energy density. We call these stripes \emph{optimal lamellae}. Throughout we fix $h>0$ and set $J:=j_\lambda(h)$. The whole
construction is organised around the \emph{interface amplitude}
\[
	A:=\frac{\tanh(\lambda h/2)}{\lambda}\qquad\Bigl(A:=\frac h2\ \text{if }\lambda=0\Bigr).
\]
Using $\frac{\sinh x}{1+\cosh x}=\tanh\frac x2$,
$\frac{x}{1+\cosh x}=\frac x2\operatorname{sech}^2\frac x2$,
$\frac{\cosh x-1}{1+\cosh x}=\tanh^2\frac x2$ and
$\frac{\lambda h}2=\artanh(\lambda A)$, one finds
\begin{equation}\label{eq:JA}
	\sigma_\lambda(h)=A^2,\qquad
	J=\frac{\lambda A-(1-\lambda^2A^2)\artanh(\lambda A)}{\lambda^3}
	\quad\Bigl(J=\frac{2A^3}{3},\ \text{if }\lambda=0\Bigr).
\end{equation}

\subsection{Ideas of the construction for $\lambda=0$ and $m=0$}\label{sec: ideas}

Here we have $\lambda=0$, so that $\ub=u\in\{\pm1\}$, $-\Delta v=u$,
and $A=h/2$, $A^3=3J/2$ by \eqref{eq:JA}. We explain how the objects $A$,
$\beta_0$, $\omega$, $f$ appears and are forced once
one asks for an identity which is exact on the optimal lamella. The guiding
principle is:

\begin{quote}
\emph{write the energy as $A^2|\TT|$ plus quantities vanishing on the optimal
lamella, and make every difference of the flux $b$ from the optimal configuration into a sum of squares plus a divergence term integrating to zero.}
\end{quote}

\subsection*{The optimal lamella in field variables}

Let $u=U_{h,e,\varphi}$ be a periodic stripe of width $h$ and normal $e$.
Then $b(x)=B(x\cdot e)e$ with $B'=u$. 
$B$ increases with slope $1$ across the positive layers and
decreases with slope $1$ across the negative ones. Since $b$ has zero average, we have that $B$ oscillates between $-A$ and $A$ with width $h=2A$, i.e. $A=h/2$.

The energy density of the lamella can then be expressed through $A$ alone. Each
period $2h=4A$ contains two interfaces, each of cost $J|Du|=2J$, and the
average of the square of a linear saw-tooth of amplitude $A$ is $A^2/3$, so
\[
  e(A)=\frac{4J}{4A}+\frac{A^2}{3}=\frac{J}{A}+\frac{A^2}{3}.
\]
Minimizing in $A$ we get
\[
  e'(A)=0\iff A^3=\frac{3J}{2},\qquad e(A)=\frac{2A^2}{3}+\frac{A^2}{3}=A^2,
\]
Hence the optimal width is $h=2A$, with $J=j_0(h)$ and $e(A)=A^2=\sigma_0(h)$, in agreement with \eqref{eq:JA}.

Two features of the optimal lamella will be the equality conditions of the
calibration:
\begin{enumerate}
  \item[(i)] $|b|\le A$ everywhere, and $b=A\nu_E$ on $\partial E$
  (on the interfaces the field has maximal amplitude and points outward from
  the positive phase);
  \item[(ii)] $Db=u\,n\otimes n$. That is, the field is one-dimensional and varies
  only along its own direction.
\end{enumerate}

\subsection*{Calibrating the perimeter}

The classical way to bound an area from below is to test it with a vector
field of norm at most one. We look for a field which depends only on $b$ and
is radial in $b$:
\[
  z:=\beta_0(|b|)\,\frac{b}{|b|}=\beta_0(|b|)\,n,\qquad 0\le\beta_0\le 1.
\]
Since $|z|\le1$,
\[
  J|Du|(\TT)=2J\int_{\partial E}z\cdot\nu_E\,d\Hd
  +\underbrace{2J\int_{\partial E}\bigl(1-z\cdot\nu_E\bigr)\,d\Hd}_{=:\cI\ \ge 0}.
\]
By (i), we want $z=\nu_E$ where $b=A\nu_E$. That is, $\beta_0(A)=1$.
Using $Du=-2\nu_E\Hd\llcorner\partial E$ and divergence theorem, we get
\[
  2J\int_{\partial E}z\cdot\nu_E\,d\Hd=J\int_{\TT}u\,\diver z \,dx .
\]
So the energy can be rewritten as
\begin{equation}\label{eq:I-bulk}
  \mathcal E_{0,J}(u)=\cI+\int_{\TT}\Bigl[|b|^2+J\,u\,\diver z \Bigr]dx.
\end{equation}

\subsection*{Isolating the optimal energy density}

First we compute the volume density for a one-dimensional field as in (ii). If
$Db=u\,n\otimes n$, then $\nabla |b|=Db\,n=u\,n$ and
\[
  \diver z=\beta_0(|b|)\, \diver n+ \beta_0'(|b|)\, \nabla |b|\cdot n=u\,\beta_0'(|b|)
\]
So that, using $u^2=1$, the integrand in \eqref{eq:I-bulk} equals to
\[
  |b|^2+J\beta_0'(|b|).
\]
The optimal lamella in $B$ visits every amplitude $|b|\in[0,A]$. For the identity to be
exact on it we ask that this density be constant and equal to the
optimal energy density $A^2$ for all $|b|\in[0,A]$:
\[
  |b|^2+J\beta_0'(|b|) \equiv A^2
  \iff
  \beta_0'(r)=\frac{A^2-r^2}{J}=\frac{3}{2A^3}(A^2-r^2),\qquad r=|b|\in[0,A],
\]
where we used that $A^3=3J/2$. Regularity of $z$ at $b=0$ requires $\beta_0(0)=0$,
hence
\[
  \beta_0(r)=\frac{3A^2r-r^3}{2A^3}\quad(0\le r\le A).
\]
Remarkably, the normalization coming from the optimality of $A$ yields exactly
$\beta_0(A)=1$ (the calibration constraint of the previous section) together with
$\beta_0'(A)=0$, so $\beta_0\in C^1(0,\infty)$. Moreover, $\beta_0$ is increasing on $[0,A]$, thus $0\le\beta_0\le1$.

For $r>A$ the optimal lamella gives no constraint, we thus saturate the calibration setting $\beta_0(r)=1$. Therefore,
\[
  |b|^2+J\beta_0'(|b|)=A^2+(|b|^2-A^2)_+ ,
\]
which produces the second defect
\[
\cH:=\int_{\TT}(|b|^2-A^2)_+\,dx\ge0,
\] 
measuring how much field is exceeding the amplitude of the optimal lamella. 

\begin{figure}[h]
	\centering
	\begin{tikzpicture}[x=3.2cm,y=2.4cm]
		\draw[->] (0,0) -- (2.2,0) node[below] {$r$};
		\draw[->] (0,0) -- (0,1.3) node[left] {$\beta_0(r)$};
		\draw[dashed] (1,0) -- (1,1);
		\draw[dashed] (0,1) -- (1,1);
		\draw[thick,domain=0:1,samples=80,smooth] plot (\x,{(3*\x-\x^3)/2});
		\draw[thick] (1,1) -- (2.1,1);
		\draw (1,0) -- (1,-0.03) node[below] {$A$};
		\draw (2,0) -- (2,-0.03) node[below] {$2A$};
		\draw (0,1) -- (-0.03,1) node[left] {$1$};
		\node[below left] at (0,0) {$0$};
	\end{tikzpicture}
	\caption{The profile $\beta_0$ of the calibration: $\beta_0(r)=\frac{3A^2r-r^3}{2A^3}$ for $0\le r\le A$ and $\beta_0(r)=1$ for $r>A$.}
	\label{fig:beta}
\end{figure}
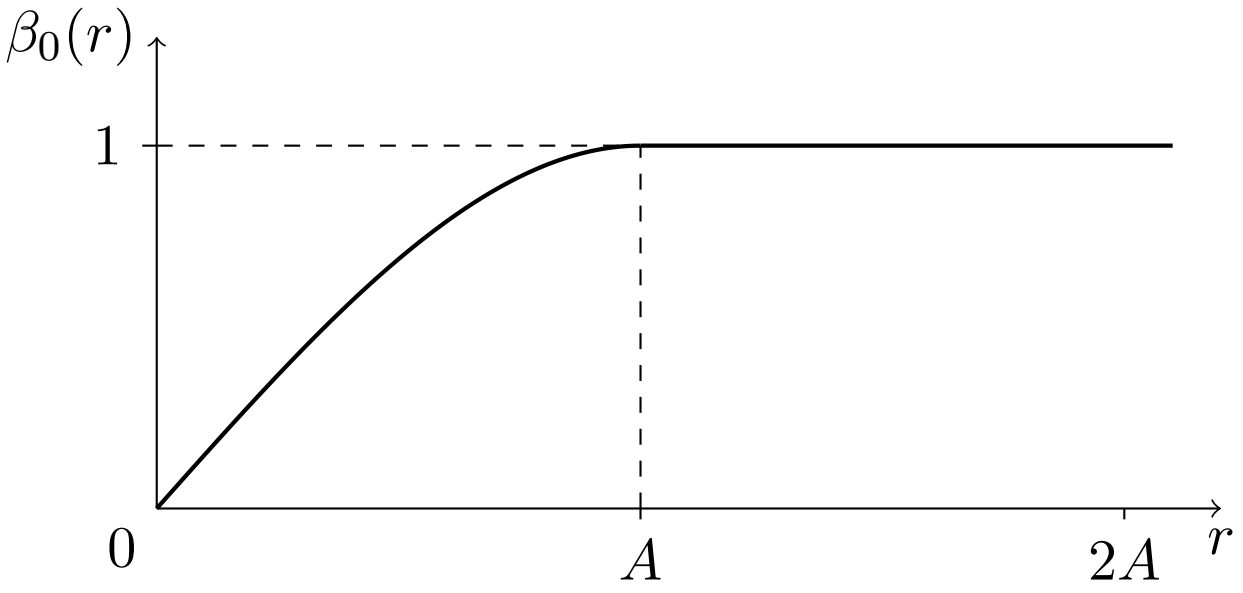

\subsection*{The multidimensional error}

For a general field, it is clear that (ii) fails. We must quantify this failure. Since $Db$
is symmetric, we have that $\nabla |b|=Db\,n$ whenever $|b|>0$, and
\[
  b\cdot Db\,b=u\,|b|^2-b\cdot Y,\qquad\text{where}\qquad
  Y:=(u\,\Id-Db)\,b.
\]
The vector field $Y$ vanishes exactly when $Db\,b=u\,b$, which is the
rank-one condition in (ii) tested in the direction of $b$. Observe that for a general configuration we have
\[
  \operatorname{div}z=\nabla\big(\beta_0(|b|)\big)\cdot n+\beta_0(|b|)\operatorname{div}n
  =\beta_0'(|b|)\;n\cdot Db\,n+\frac{\beta_0(|b|)}{|b|}\big(\operatorname{div}b-n\cdot Db\,n\big),
\]
and thus the integrand in \eqref{eq:I-bulk} becomes
\[
  |b|^2+Ju\diver z=A^2+(|b|^2-A^2)_+ +\omega(|b|)\,u\,b\cdot Y,
  \quad\text{where}\quad
  \omega(|b|)=\frac{J}{|b|^3}\Big(\beta_0(|b|)-|b|\,\beta_0'(|b|)\Big),
\]
Thus, $\omega$ is the additional weight produced by
differentiating the calibration. From the explicit expression of $\beta_0$ we get
\[
  \omega(|b|)=\frac{J}{A^3}=\frac23\quad(|b|\le A),\qquad
  \omega(|b|)=\frac{J}{|b|^3}=\frac{2A^3}{3|b|^3}\quad(|b|>A).
\]
Hence $\omega$ is positive. So far we obtained
\begin{equation}\label{eq:m0-partial}
  \mathcal E_{0,J}(u)-A^2|\TT|=\cI+\cH+\int_{\TT}\omega(|b|)\,u\,b\cdot Y\,dx .
\end{equation}
The last term has no sign, and the remaining task is to show that its integral is
nonnegative.

\subsection*{Completing the squares}

Fix a point with $|b|>0$ and an orthonormal basis whose first vector is $n$.
By symmetry we get
\[
  Db=\begin{pmatrix} s & \zeta^{T}\\ \zeta & M\end{pmatrix},\qquad
  s=n\cdot Db\,n,\quad \kappa:=\tr M .
\]
Thus, $u=\tr Db=s+\kappa$, $Db\,b=|b|(s\,n+\zeta)$ and
\[
  Y=|b|(\kappa\,n-\zeta),\qquad b\cdot Y=|b|^2\kappa,\qquad
  \omega(|b|)\,u\,b\cdot Y=\omega(|b|) |b|^2\,(s\kappa+\kappa^2).
\]
The dangerous term is the mixed product $s\kappa$ between $s$ and the transverse divergence $\kappa$. We remove it by
subtracting an object of the type  $\diver(f(|b|)Y)$, whose integral vanishes. Inside each
phase $u$ is constant and $\partial_j\diver b=0$ for $j=1,\dots,d$, hence
\[
  \diver Y=u^2-|Db|^2=2(s\kappa-|\zeta|^2)+\kappa^2-|M|^2,\qquad
  \nabla |b|\cdot Y=|b|\,(s\kappa-|\zeta|^2),
\]
and therefore
\[
  \diver(f(|b|)Y)=\Bigl(\frac{f'(|b|)}{|b|}+\frac{2f(|b|)}{|b|^2}\Bigr)|b|^2(s\kappa-|\zeta|^2)
  +f(|b|)\,(\kappa^2-|M|^2).
\]
To cancel exactly the mixed product $\omega(|b|) |b|^2 s\kappa$ we impose the ODE
\[
  |b|f'(|b|)+2f(|b|)=\omega(|b|) |b|^2\iff (|b|^2f(|b|))'=|b|^3\omega,
  \qquad\text{i.e.}\quad
  f(|b|)=\frac1{|b|^2}\int_0^{|b|}\tau^3\omega(\tau)\,d\tau,
\]
imposing regularity of the solution at $|b|=0$. Explicitly we get
\[
  f(|b|)=\frac{|b|^2}{6}\quad(|b|\le A),\qquad
  f(|b|)=\frac{2A^3}{3|b|}-\frac{A^4}{2|b|^2}\quad(|b|>A).
\]
With this choice the mixed products cancel and
\[
  \omega(|b|)\,u\,b\cdot Y-\diver(f(|b|)Y)
  =\underbrace{\omega(|b|) |b|^2|\zeta|^2+(\omega(|b|) |b|^2-f(|b|))\kappa^2+f(|b|)|M|^2}_{=:W}.
\]
All three coefficients are positive for $|b|>0$. Indeed,
$\omega(|b|) |b|^2-f(|b|)=|b|^2/2$ and $f(|b|)=|b|^2/6$ for $|b|\le A$, while for $|b|>A$,
$\omega(|b|) |b|^2-f(|b|)=A^4/(2|b|^2)$ and $f(|b|)=A^3(4|b|-3A)/(6|b|^2)$. Hence $W\ge0$. In particular, since $|Db-u\,n\otimes n|^2=\kappa^2+2|\zeta|^2+|M|^2$, notice that the term $W$ is a weighted measure of the failure of the condition in (ii).

\begin{figure}[h]
	\centering
	\begin{tabular}{cc}
		\includegraphics[width=.4\textwidth]{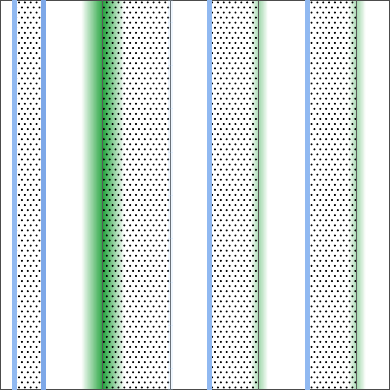} & \includegraphics[width=.4\textwidth]{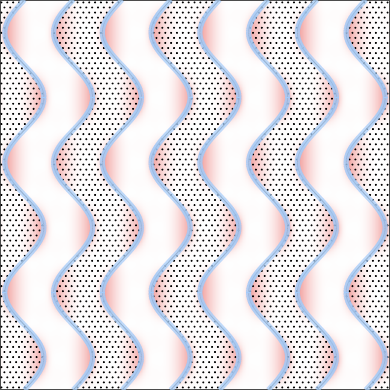}\\
		(a) & (b)\\[2mm]
		\includegraphics[width=.4\textwidth]{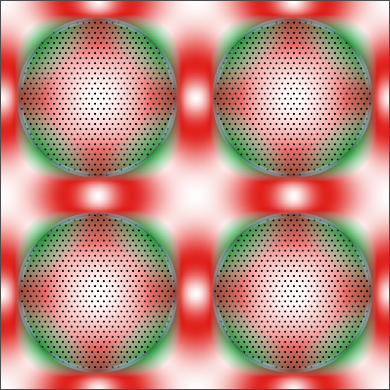} & \includegraphics[width=.4\textwidth]{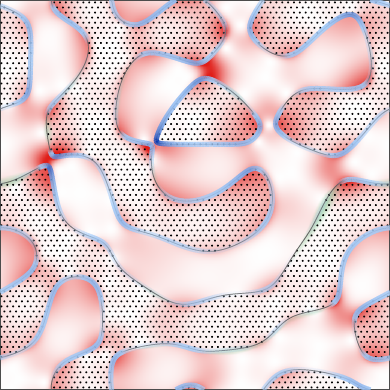}\\
		(c) & (d)
	\end{tabular}

	\medskip
	\definecolor{Ilow}{rgb}{0.70,0.85,1.00}\definecolor{Ihigh}{rgb}{0.00,0.20,0.70}
	\definecolor{Hhigh}{rgb}{0.15,0.65,0.25}\definecolor{Whigh}{rgb}{0.88,0.12,0.10}
	\begin{tikzpicture}
		\foreach \x/\lab/\cl/\ch in {0/\cI/Ilow/Ihigh, 4/\cH/white/Hhigh, 8/\cW/white/Whigh}{
			\node[left] at (\x,0.1) {$\lab$};
			\shade[left color=\cl, right color=\ch, draw=black!60, line width=0.3pt] (\x,0) rectangle (\x+2.2,0.2);
		}
	\end{tikzpicture}
	\caption{The densities of the defects in \eqref{eq:m0-identity} for four configurations with $d=2$, $L=8$ and $h=1$: (a) a one-dimensional configuration with layers which are too narrow or too wide, (b) undulated lamellae, (c) droplets, (d) a labyrinthine configuration. The set $E$ is dotted. The interface is colored in blue according to the density of $\cI$, and the volume in green and red according to the densities of $\cH$ and $\cW$, respectively. Darker shades correspond to larger values, on a common scale for all panels.}
	\label{fig:defects}
\end{figure}
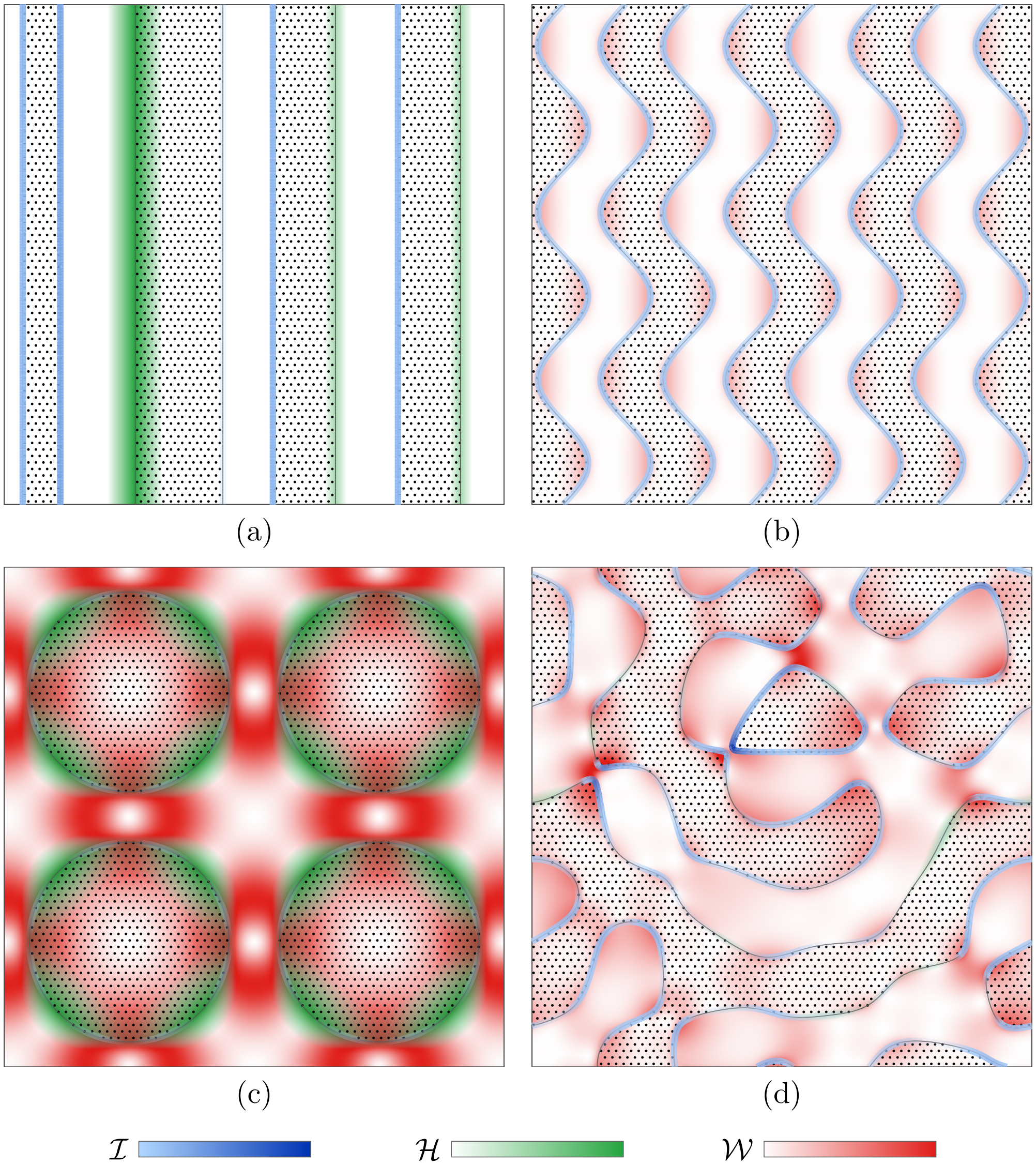

\subsection*{No flux at the interface}

We finally need to check that the integral over $\TT$ of the divergence term $\diver(fY)$ is zero. To do this we assume $\partial E$ is smooth, so that $Db$ has one sided traces on $\partial E$.  We start observing that the field $b$ is
continuous, hence its tangential derivatives match across $\partial E$. The
symmetry of $Db$ and the fact that $\tr Db=u$ forces the condition
$[Db]=[u]\,\nu_E\otimes\nu_E$, and thus
\[
[Y]=[u]\,b-[Db]\,b=[u]\bigl(b-(b\cdot\nu_E)\nu_E\bigr),\qquad [fY]\cdot\nu_E=0 .
\]
This entails that the jump of $Y$ is tangential. That is, the two one-sided fluxes cancel and
$\int_{\TT}\diver(fY)=0$. Therefore, from \eqref{eq:m0-partial} we conclude that, whenever $\partial E$ is smooth,
\begin{equation}\label{eq:m0-identity}
	\mathcal E_{0,J}(u)-\sigma_0(h)\,L^d=\cI+\cH+\cW\ \ge\ 0,\qquad
	\cW:=\int_{\TT}W\,dx.
\end{equation}

\subsection*{Summary of the construction}

The construction follows a rigid chain:
\[
\text{optimal lamella}
\ \longrightarrow\ A
\ \longrightarrow\ \beta_0
\ \longrightarrow\ \omega
\ \longrightarrow\ Y,\ f
\ \longrightarrow\ W.
\]
\begin{itemize}
	\item[-] $A$: the interface amplitude of the optimal sawtooth, $A=h/2$.
	\item[-] $\beta_0$: the primitive of the gap $A^2-|b|^2$, which makes the volume
	density constant along the lamella, set as $1$ above $A$.
	\item[-] $\omega$: the weight generated when the configuration is not one-dimensional.
	\item[-] $f$: the unique regular multiplier for which $\diver(fY)$
	cancels the sign-indefinite term $s\kappa$.
\end{itemize}
The three defects measure three different departures from the optimal lamella:
\begin{itemize}
	\item[-] $\cI$: the field $b$ is too weak or misaligned on the interface,
	\item[-] $\cH$: the field $b$ exceeds the optimal amplitude on $\TT$,
	\item[-] $\cW$: the field $b$ is not locally one-dimensional.
\end{itemize}
All three vanish on optimal lamellae, and conversely
$\cI=\cH=\cW=0$ forces (i)--(ii), hence the lamellar structure with width
$2A=h$.

For a nonzero average $m$, we have $\ub=\diver b=u-m$, and the only change is $\ub^2=1-m^2-2m\ub$ instead of $u^2=1$. The
constant part $1-m^2$ is absorbed in the definition of $A$, while the
phase-dependent part leaves a signed remainder. So the construction is no longer a real calibration (the remainder is signed) when $m \neq 0$ (see Section \ref{sec:mean}).

\begin{remark}[The two-dimensional case]\label{rem:2d}
	In dimension two there is actually a simpler interpretation to cancel the sign-indefinite term $s\kappa$. The block $M$ is exactly the scalar $\kappa$, so $\kappa^2-|M|^2=0$
	and $s\kappa-|\zeta|^2=\det Db$. The divergence correction then reads as
	\[
	\diver\bigl(f(|b|)Y\bigr)=\omega(|b|) |b|^2\,\det Db.
	\]
	which is a null Lagrangian. The normal component of its associated field on $\partial E$ involves only tangential derivatives and so there is no flux at the interface.
\end{remark}

\section{A unified calibration for the Ohta--Kawasaki and Yukawa energies}\label{sec: cali}

\subsection{Setting}

From now on $\lambda\ge0$ is arbitrary, and we use the notation of
Section~\ref{sec:setting}. In particular $\ub=u-\lambda^2v$, $J=j_\lambda(h)$, and $A$
satisfies \eqref{eq:JA}. For $\lambda=0$ all objects below reduce to those of
Subsection~\ref{sec: ideas}.

\subsection{The one-dimensional profile}

Let $u=U_{h,e,\varphi}$ and $b=B(x\cdot e)e$. On each layer $u$ is constant,
$B'=u-\lambda^2v$ and $v'=-B$, so that
\[
\frac{d}{dx}\bigl(B^2-\lambda^2v^2+2uv\bigr)=2B(u-\lambda^2v)+2\lambda^2vB-2uB=0 .
\]
On the other hand, at the interfaces we have $v=0$ and $|B|=A$. Indeed, if we choose $\varphi=0$, on the layer $\{|x\cdot e|<h/2\}$ we have that $v=\lambda^{-2}\bigl(1-\cosh(\lambda x\cdot e)/\cosh(\lambda h/2)\bigr)$ and $B(s)=\sinh(\lambda s)/(\lambda\cosh(\lambda h/2))$, while on the other layers $v$ and $B$ follow by the antisymmetry of $u$ with respect to the interfaces. In particular, $|B|\le A$ and $|B|=A$ exactly at the interfaces (for $\lambda=0$, $B(s)=s$ and $A=h/2$). Hence, recalling $|b|^2=B^2$, the optimal profile lies on the curve
\begin{equation}\label{eq:FI}
	|b|^2-\lambda^2v^2+2uv=A^2=\sigma_\lambda(h).
\end{equation}
This implies that the conserved quantity equals the optimal energy density. 
On the optimal profile, the slope $uB'=u(u-\lambda^2v)=1-\lambda^2uv$ is
positive, and by \eqref{eq:FI} it is determined by the amplitude alone.
Indeed, since $u^2=1$, \eqref{eq:FI} is the quadratic equation
$\lambda^2(uv)^2-2uv+(A^2-|b|^2)=0$ for $uv$. Its solution, vanishing at the
interfaces where $|b|=A$ and $v=0$, for $|b| \leq A$ is given by
\[
uv=\frac{1-\mathcal{C}(|b|)}{\lambda^2}=\frac{A^2-|b|^2}{1+\mathcal{C}(|b|)},\qquad \mbox{for } \ \
\mathcal{C}(|b|):=\sqrt{1-\lambda^2(A^2-|b|^2)}.
\]
In particular, we have that $uB'=\mathcal{C}(|B|)$, that is, $\mathcal{C}(|b|)$ is the slope of the optimal profile at amplitude $|b|$. 
The radicand is positive, since $1-\lambda^2(A^2-|b|^2)\ge1-\lambda^2A^2
=\operatorname{sech}^2(\lambda h/2)$ for $|b|\le A$. For $\lambda=0$ the profile
is the sawtooth of Subsection~\ref{sec: ideas} and $\mathcal{C}\equiv1$. Amplitudes $|b|>A$ are never
attained by the profile, and there we set $\mathcal{C}:=1$. With this convention, we can define for every $r \geq 0$
\[
\mathcal{C}(r):=\sqrt{1-\lambda^2(A^2-r^2)_+}\ \in\bigl(0,1\bigr].
\]

\subsection{The coefficients}

With $\mathcal{C}$ as above, we define the function $\beta_\lambda$ on $[0,\infty)$ as the unique solution of
\[
\beta_\lambda(0)=0,\qquad
\beta_\lambda'(r)=\frac{2\bigl(1-\mathcal{C}(r)\bigr)}{J\lambda^2}=\frac{2(A^2-r^2)_+}{J\bigl(1+\mathcal{C}(r)\bigr)},
\]
and, for $r>0$, the weights
\[
\omega(r):=\frac{J}{r^3}\Bigl(\beta_\lambda(r)-r\,\beta_\lambda'(r)\Bigr),\qquad
f(r):=\frac1{r^2}\int_0^r\frac{t^3\,\omega(t)}{\mathcal{C}(t)}\,dt .
\]
We then define the calibration field and the scalar defect
\[
z:=\beta_\lambda(|b|)\,n\quad(z:=0\ \text{if } b=0),\qquad
\eta:=\lambda v-\frac{u\bigl(1-\mathcal{C}(|b|)\bigr)}{\lambda}
=\lambda\Bigl(v-u\,\frac{(A^2-|b|^2)_+}{1+\mathcal{C}(|b|)}\Bigr).
\]

\medskip
\noindent\emph{The case $\lambda=0$.} Notice that for $\lambda=0$, we have $\mathcal{C}\equiv1$ and $\eta\equiv0$, so that $\beta_0$, $z$, $\omega$ and $f$ are the same as in Subsection~\ref{sec: ideas}.

Before introducing the relevant quantities for the calibration equality, we list some useful properties of the objects defined above. 

\begin{lemma}[Properties of the coefficients]\label{lem:coeff}
	Let $\lambda\ge0$, $h>0$ and $J=j_\lambda(h)$. The following facts hold.
	\begin{enumerate}[label=(\roman*)]
		\item $\beta_\lambda$ is nondecreasing, $\beta_\lambda(0)=0$ and $\beta_\lambda(A)=1$. Hence
		$0\le\beta_\lambda\le1$, and $|z|\le1$.
		\item $\beta_\lambda$ and $f$ are $C^1$ functions, and $\omega$ extends to a continuous function on $[0,\infty)$. On $[0,A)$, $\beta_\lambda$ is odd, $\omega$ and $f$ are even, and all of them are analytic. Hence, $z$, $\omega(|b|)$ and $f(|b|)$ are smooth functions of $b$ near $b=0$.
		\item For every $r>0$ we have $\bigl(r^2f(r)\bigr)'=r^3\omega(r)/\mathcal{C}(r)$.
		\item For every $r>0$ we have $\omega(r)>0$, $f(r)>0$ and
		\[
		\frac{\omega(r)\,r^2}{\mathcal{C}(r)}-f(r)>\frac{\lambda^2}{4}\,\frac{\omega(r)^2r^4}{\mathcal{C}(r)^2}.
		\]
		Moreover, $f(r)=O(r^2)$ as $r\to0$.
		\item For fixed $h$, as $\lambda\to0$ all coefficients converge locally uniformly in $(u,v,|b|)$ to those of $\lambda=0$. In particular, $\eta\to0$.
	\end{enumerate}
\end{lemma}

\begin{proof}
	We first derive integral formulae for the coefficients. Since $\mathcal{C}(r)^2=\mathcal{C}(0)^2+\lambda^2r^2$ for $r\le A$, we have $\mathcal{C}'(r)=\lambda^2r/\mathcal{C}(r)$ on $(0,A)$. Hence, by definition of $\beta_\lambda$,
	\[
	\beta_\lambda'(r)=\frac2J\int_{\min\{r,A\}}^A\frac{t}{\mathcal{C}(t)}\,dt\quad(r\ge0), \qquad \beta_\lambda''(r)=-\frac{2r}{J\,\mathcal{C}(r)}\quad(0<r<A).
	\]
	Using that $\frac{d}{dr}\bigl(\beta_\lambda(r)-r\beta_\lambda'(r)\bigr)=-r\beta_\lambda''(r)$, which is equal to $2r^2/(J\mathcal{C}(r))$ on $(0,A)$ and vanishes on $(A,\infty)$, and $\beta_\lambda(0)=0$, we get
	\begin{equation}\label{eq:omegaint}
		\omega(r)=\frac{2}{r^3}\int_0^{\min\{r,A\}}\frac{t^2}{\mathcal{C}(t)}\,dt\qquad \mbox{for }r>0.
	\end{equation}
	
	To prove (i) observe that $\beta_\lambda'\ge0$, and by Fubini's theorem
	$\beta_\lambda(A)=\frac2J\int_0^A t^2/\mathcal{C}(t)\,dt$. We claim that
	\begin{equation}\label{eq:J2}
		\int_0^A\frac{t^2}{\mathcal{C}(t)}\,dt=\frac J2 .
	\end{equation}
	For $\lambda=0$ this is the identity $A^3/3=J/2$. For $\lambda>0$ instead, using $\lambda^2t^2=\mathcal{C}(t)^2-\mathcal{C}(0)^2$, $\bigl(t\,\mathcal{C}(t)\bigr)'=\mathcal{C}(t)+\lambda^2t^2/\mathcal{C}(t)$ and $\mathcal{C}(A)=1$, we have
	\[
	2\lambda^2\int_0^A\frac{t^2}{\mathcal{C}(t)}\,dt=\int_0^A\Bigl(\bigl(t\,\mathcal{C}(t)\bigr)'-\frac{\mathcal{C}(0)^2}{\mathcal{C}(t)}\Bigr)dt
	=A-\mathcal{C}(0)^2\int_0^A\frac{dt}{\mathcal{C}(t)} .
	\]
	Using that $\mathcal{C}(0)^2=1-\lambda^2A^2=\operatorname{sech}^2(\lambda h/2)$ and $\lambda A/\mathcal{C}(0)=\sinh(\lambda h/2)$, we conclude that
	$\int_0^A dt/\mathcal{C}(t)=\lambda^{-1}\arsinh\bigl(\lambda A/\mathcal{C}(0)\bigr)=h/2=\artanh(\lambda A)/\lambda$. Thus, \eqref{eq:J2} follows from \eqref{eq:JA}. Hence $\beta_\lambda(A)=1$, and since $\beta_\lambda'=0$ on $[A,\infty)$, we get $0\le\beta_\lambda\le1$. Finally, $|z|=\beta_\lambda(|b|)$.
	
	To prove (ii) and (iii), observe that (iii) is the definition of $f$. For $r\le A$, using $t=rs$ we get
	\[
	\omega(r)=2\int_0^1\frac{s^2}{\mathcal{C}(rs)}\,ds,\qquad
	f(r)=r^2\int_0^1\frac{s^3\,\omega(rs)}{\mathcal{C}(rs)}\,ds .
	\]
	Since $\mathcal{C}$ is positive, even and analytic on $(-A,A)$, the functions $\omega$, $f$ and $\beta_\lambda'$ are even and analytic on $[0,A)$, so that $\beta_\lambda$ is odd. In particular, $\omega$ and $f$ are well defined at $0$, and $\omega(|b|)$, $f(|b|)$ and $z=\bigl(\beta_\lambda(|b|)/|b|\bigr)\,b$ are smooth functions of $b$ near $b=0$. By \eqref{eq:omegaint} and \eqref{eq:J2}, the function $\omega$ is continuous on $[0,\infty)$, and $\omega(r)=J/r^3$ for $r\ge A$. Moreover, $\beta_\lambda'$ is continuous and $\beta_\lambda'(A)=0$, hence $\beta_\lambda\in C^1$, and $f\in C^1$ by (iii).
	
	We now show (iv). Positivity of $\omega$ and $f$ follows from their explicit formulae, and $f(r)=O(r^2)$ as $r\to0$ from the formula above. Fix $0<r\le A$. By \eqref{eq:omegaint} we have
	\[
	\frac{\omega(r)\,r^2}{\mathcal{C}(r)}=2\int_0^1s^2\,\frac{r}{\mathcal{C}(rs)}\,\frac{r}{\mathcal{C}(r)}\,ds ,
	\]
	and both $r/\mathcal{C}(rs)=r\big/\sqrt{\mathcal{C}(0)^2+\lambda^2r^2s^2}$ and $r/\mathcal{C}(r)$ are positive and strictly increasing in $r$. Therefore, the map $r\mapsto\omega(r)r^2/\mathcal{C}(r)$ is strictly increasing on $(0,A]$, and thus
	\[
	f(r)=\frac1{r^2}\int_0^rt\,\frac{\omega(t)\,t^2}{\mathcal{C}(t)}\,dt<\frac12\,\frac{\omega(r)\,r^2}{\mathcal{C}(r)} .
	\]
	Moreover, since $\lambda^2t^2<\mathcal{C}(t)^2\le\mathcal{C}(r)^2$ for $0\le t\le r$, we estimate
	\[
	\lambda^2\,\frac{\omega(r)\,r^2}{\mathcal{C}(r)}=\frac{2}{r\,\mathcal{C}(r)}\int_0^r\frac{\lambda^2t^2}{\mathcal{C}(t)}\,dt
	<\frac{2}{r\,\mathcal{C}(r)}\int_0^r\mathcal{C}(t)\,dt\le2 .
	\]
	Combining the last two inequalities, we get
	\[
	\frac{\omega(r)\,r^2}{\mathcal{C}(r)}-f(r)-\frac{\lambda^2}{4}\,\frac{\omega(r)^2r^4}{\mathcal{C}(r)^2}
	>\frac14\,\frac{\omega(r)\,r^2}{\mathcal{C}(r)}\Bigl(2-\lambda^2\,\frac{\omega(r)\,r^2}{\mathcal{C}(r)}\Bigr)>0 .
	\]
	For $r>A$ we have $\mathcal{C}(r)=1$, $\omega(r)r^2=J/r$ and $\bigl(r^2f(r)\bigr)'=J$, so that
	\[
	\frac{d}{dr}\Bigl[r^2\Bigl(\omega(r)\,r^2-f(r)-\frac{\lambda^2}{4}\,\omega(r)^2r^4\Bigr)\Bigr]
	=\frac{d}{dr}\Bigl[Jr-r^2f(r)-\frac{\lambda^2J^2}{4}\Bigr]=0 .
	\]
	Hence, for $r>A$, the left-hand side of the inequality in (iv) equals $A^2/r^2$ times its value at $r=A$, which is positive by the previous case.
	
	Finally, for (v), taking the limit $\lambda\to0$ with $h$ fixed we have $A\to h/2$, $J\to h^3/12$, and $\mathcal{C}\to1$ uniformly on bounded sets. Hence, by the integral formulae above and dominated convergence, $\beta_\lambda$, $\beta_\lambda'$, $\omega$ and $f$ converge locally uniformly to the corresponding functions for $\lambda=0$. Moreover, fixing $u$ and $v$, we have that
	$\eta=\lambda\bigl(v-u(A^2-|b|^2)_+/(1+\mathcal{C}(|b|))\bigr)\to0$.
\end{proof}

\subsection{The calibration identity}

We are now ready to define the relevant quantities and state the main theorem.

Let $u\in\mathcal A_\lambda(\TT)$ such that $\partial \{u=1\}=\partial E$ is smooth. We set in each phase
\[
Y:=(\ub\,\Id-Db)\,b.
\]
At points with $|b|>0$ we use the block decomposition of Subsection~\ref{sec: ideas} in a
basis with first vector $n=b/|b|$:
\[
Db=\begin{pmatrix}s&\zeta^T\\ \zeta&M\end{pmatrix},\qquad \kappa=\tr M,\qquad \ub=s+\kappa .
\]
Define
\begin{equation}\label{eq:Wl}
	W_\lambda:=\eta^2+\frac{\omega(|b|)\,|b|^2}{\mathcal{C}(|b|)}\bigl(|\zeta|^2+\kappa^2+\lambda\,\eta\,\kappa\bigr)+f(|b|)\bigl(|M|^2-\kappa^2\bigr)
	\quad(|b|>0),\qquad W_\lambda:=\eta^2\quad(b=0).
\end{equation}
By definition $W_\lambda$ is a continuous function of $(b,Db,v)$ on $\{b\ne0\}$ within each phase. For points with $b=0$, observe that the quantities
$|\zeta|,|\kappa|,|M|$ are all bounded by $\sqrt d\,|Db|$, that $\mathcal{C}\ge\sqrt{1-\lambda^2A^2}>0$, and that $\omega$ is bounded, and $f(r)=O(r^2)$ close to $0$ by Lemma~\ref{lem:coeff}. Therefore, $W_\lambda$ is a continuous function of $(b,Db,v)$ in each phase. Moreover, completing the square, at points with $|b|>0$ we have
\begin{equation}\label{eq:Wsq}
	\begin{split}
	W_\lambda={}&\Bigl(\eta+\frac{\lambda\,\omega(|b|)\,|b|^2}{2\,\mathcal{C}(|b|)}\,\kappa\Bigr)^2+\frac{\omega(|b|)\,|b|^2}{\mathcal{C}(|b|)}\,|\zeta|^2\\
	&+\Bigl(\frac{\omega(|b|)\,|b|^2}{\mathcal{C}(|b|)}-f(|b|)-\frac{\lambda^2}{4}\,\frac{\omega(|b|)^2|b|^4}{\mathcal{C}(|b|)^2}\Bigr)\kappa^2+f(|b|)\,|M|^2 .
	\end{split}
\end{equation}
Hence, by Lemma~\ref{lem:coeff}(iv), $W_\lambda\ge0$, and at points with $|b|>0$ we have $W_\lambda=0$ if and only if $\zeta=0$, $M=0$ and $\eta=0$. For $\lambda=0$, $W_0=W$ is the same quantity of Subsection~\ref{sec: ideas}.

\begin{theorem}[Calibration identity]\label{thm:unified}
	Let $d\ge2$, $\lambda\ge0$, $h>0$ and $J=j_\lambda(h)$. For every
	$u\in\mathcal A_\lambda(\TT)$ define
	\[
	\cI(u):=2J\int_{\partial^*E}\bigl(1-z\cdot\nu_E\bigr)\,d\Hd,\quad
	\cH(u):=\int_{\TT}(|b|^2-A^2)_+\,dx,\quad
	\cW_\lambda(u):=\int_{\TT}W_\lambda\,dx,
	\]
	where $b=-\nabla v\in W^{1,p}(\TT)$ for every $p<\infty$ and $W_\lambda$ is
	evaluated almost everywhere. Then $\cI,\cH,\cW_\lambda\ge0$ and
	\begin{equation}\label{eq:BVid}
		\mathcal E_{\lambda,J}(u)-\sigma_\lambda(h)L^d=\cI(u)+\cH(u)+\cW_\lambda(u).
	\end{equation}
\end{theorem}

Before proving Theorem \ref{thm:unified} we need two results. One concerning the regularity of the potential, the other concerning further properties of the coefficients defined above.

\begin{lemma}\label{lem:reg}
	Under the assumptions of Theorem~\ref{thm:unified}, and assuming also that $E=\{u=1\}$ has $C^{1,\alpha}$ boundary for some $\alpha \in (0,1)$, we have
	$v\in C^{1,\gamma}(\TT)$ for every $\gamma<1$, $v$ is smooth in the interior of each phase, the two-sided trace of $Db$ on $\partial E$ is well defined and continuous on each side, and on $\partial E$ we have $[\ub]=[u]=2$ and $[Db]=2\,\nu_E\otimes\nu_E.$
\end{lemma}

\begin{proof}
	Since $u\in L^\infty$, by standard regularity results we have $v\in W^{2,p}(\TT)$ for every $p<\infty$. Hence, $v\in C^{1,\gamma}$ for every $\gamma<1$. 
	Differentiating the equation, for $k=1,\dots,d$, the function $\partial_kv\in W^{1,p}(\TT)$ is a weak solution of
	\[
	-\Delta(\partial_kv)=\diver(u\,e_k)-\lambda^2\partial_kv ,
	\]
	with divergence datum $u\,e_k$, constant in each phase, and source term
	$-\lambda^2\partial_kv$, which is a bounded function since
	$v\in C^{1,\gamma}$. Applying the piecewise regularity theorem for elliptic
	equations with piecewise H\"older data across $C^{1,\alpha}$ interfaces
	\cite[Theorem~1.1]{LiNirenberg} in a neighbourhood of each point of
	$\partial E$, we obtain that $\partial_kv$ is $C^{1,\alpha'}$ up to
	$\partial E$ from each side, for some $\alpha'>0$. Hence $Db=-D^2v$ extends
	to a $C^{0,\alpha'}$ function up to $\partial E$ from each side. In each
	phase we have $\Delta v=\lambda^2v-u$ with $u$ constant, so $v$ is smooth there.
	
	Using that $v$ is continuous, $[\ub]=[u]-\lambda^2[v]=[u]=2$. Since $b$
	is continuous and $C^1$ up to $\partial E$ from each side, its tangential derivatives
	along $\partial E$ coincide from both sides, so $[Db]\,\xi=0$ for every
	$\xi\perp\nu_E$, and therefore $[Db]=c\otimes\nu_E$ for some $c\in\R^d$. As
	$[Db]$ is symmetric and $\nu_E \neq 0$, we infer $c=\mu\,\nu_E$. Finally,
	taking traces gives $\mu=[\tr Db]=[\ub]=2$.
\end{proof}

\begin{lemma}[Pointwise identities]\label{lem:pw}
	Under the assumptions of Lemma \ref{lem:reg} we have that at every point in the interior of either phase the following hold
	\begin{align}
		|b|^2+\lambda^2v^2+J\,u\,\diver z&=A^2+(|b|^2-A^2)_++\eta^2+\omega(|b|)\,u\,b\cdot Y,\label{eq:P1}\\
		\eta^2+\omega(|b|)\,u\,b\cdot Y&=W_\lambda+\diver\bigl(f(|b|)Y\bigr).\label{eq:P2}
	\end{align}
\end{lemma}

\begin{proof}
	Using the definition in \eqref{eq:Wl} and recalling Lemma~\ref{lem:coeff}(ii), we have that all terms in \eqref{eq:P1} and \eqref{eq:P2} are continuous in the interior of each phase. Moreover, since the set $\{b\ne0\}\cup\operatorname{int}\{b=0\}$ is dense in $\TT$, it suffices to verify the identities on this dense subset.
	
	\emph{Points with $b\ne0$.} Recall that $\nabla|b|=Db\,n$ and
	$b\cdot Db\,b=\ub|b|^2-b\cdot Y$ by definition of $Y$. Hence, as in Subsection~\ref{sec: ideas},
	\[
	\diver z=\beta_\lambda'(|b|)\,n\cdot Db\,n+\frac{\beta_\lambda(|b|)}{|b|}\bigl(\ub-n\cdot Db\,n\bigr)
	=\ub\,\beta_\lambda'(|b|)+\frac{\omega(|b|)}{J}\,b\cdot Y .
	\]
	Using the fact that $u^2=1$ and $u\,\ub=1-\lambda^2uv$, we compute
	\[
	|b|^2+\lambda^2v^2+J\,u\,\diver z=|b|^2+\lambda^2v^2+J\beta_\lambda'(|b|)(1-\lambda^2uv)+\omega(|b|)\,u\,b\cdot Y.
	\]
	For $|b|\le A$ recall that by definition $J\beta_\lambda'(|b|)=2(1-\mathcal{C}(|b|))/\lambda^2$ and $1-\mathcal{C}(|b|)^2=\lambda^2(A^2-|b|^2)$, thus
	\[
	\begin{split}
	|b|^2+\lambda^2v^2+\frac{2(1-\mathcal{C}(|b|))}{\lambda^2}-2(1-\mathcal{C}(|b|))uv
	&=A^2+\lambda^2v^2-2(1-\mathcal{C}(|b|))uv+\frac{(1-\mathcal{C}(|b|))^2}{\lambda^2}\\
	&=A^2+\eta^2 .
	\end{split}
	\]
	For $|b|>A$ we have instead $\beta_\lambda'(|b|)=0$, $\mathcal{C}(|b|)=1$ and $\eta=\lambda v$. Therefore the scalar part is given by
	$A^2+(|b|^2-A^2)+\eta^2$. For $\lambda=0$, this is $J\beta_0'(|b|)=A^2-|b|^2$ and $\eta=0$.
	Hence this proves \eqref{eq:P1}.
	
	For \eqref{eq:P2} we recall that
	\begin{gather*}
	Y=|b|(\kappa n-\zeta),\qquad b\cdot Y=|b|^2\kappa,\qquad
	\nabla|b|\cdot Y=|b|(s\kappa-|\zeta|^2),\\
	\diver Y=\ub^2-|Db|^2=2(s\kappa-|\zeta|^2)+\kappa^2-|M|^2 .
	\end{gather*}
	By Lemma~\ref{lem:coeff}(iii) we have $|b|f'(|b|)+2f(|b|)=\omega(|b|)\,|b|^2/\mathcal{C}(|b|)$. Using also the fact that $s\kappa=\ub\kappa-\kappa^2$, we get
	\[
	\diver\bigl(f(|b|)Y\bigr)=\frac{\omega(|b|)\,|b|^2}{\mathcal{C}(|b|)}\bigl(\ub\kappa-\kappa^2-|\zeta|^2\bigr)+f(|b|)\bigl(\kappa^2-|M|^2\bigr).
	\]
	On the other hand, $u\,\mathcal{C}(|b|)-\ub=u\,\mathcal{C}(|b|)-u+\lambda^2v=\lambda\eta$ by definition of $\eta$, so that
	\[
	\omega(|b|)\,u\,b\cdot Y=\omega(|b|)\,|b|^2u\kappa=\frac{\omega(|b|)\,|b|^2}{\mathcal{C}(|b|)}\bigl(\ub+\lambda\eta\bigr)\kappa .
	\]
	Subtracting the two quantities, we obtain
	\[
	\omega(|b|)\,u\,b\cdot Y-\diver\bigl(f(|b|)Y\bigr)=\frac{\omega(|b|)\,|b|^2}{\mathcal{C}(|b|)}\bigl(|\zeta|^2+\kappa^2+\lambda\eta\kappa\bigr)+f(|b|)\bigl(|M|^2-\kappa^2\bigr)=W_\lambda-\eta^2 .
	\]
	This proves \eqref{eq:P2}.
	
	\emph{Interior points of $\{b=0\}$.} In the interior of the set where $b=0$, we have $Db=0$ and $Y=0$. Since $f(|b|)$ and
	$z$ are smooth functions of $b$ by Lemma~\ref{lem:coeff}(ii), and $f(0)=0$, we get $\diver(f(|b|)Y)=0$ and
	$\diver z=\beta_\lambda'(0)\ub$. Thus, we can reason for \eqref{eq:P1} similarly as above. For \eqref{eq:P2}, it is enough to recall that for $b=0$ we have $W_\lambda=\eta^2$.
\end{proof}

\begin{proof}[Proof of Theorem~\ref{thm:unified}]
	We first assume that $E=\{u=1\}$ has $C^2$ boundary. Since $|z|\le1$ and $W_\lambda\ge0$, we have $\cI,\cW_\lambda,\cH \geq 0$. Since $u$ is constant in each phase and $Du=-2\nu_E\,\Hd\llcorner\partial E$,
	the divergence theorem in both phases, applied to the continuous field
	$z$, gives
	\[
	J|Du|(\TT)=\cI(u)+2J\int_{\partial E}z\cdot\nu_E\,d\Hd
	=\cI(u)+J\int_{\TT}u\,\diver z\,dx .
	\]
	Integrating equation \eqref{eq:P1} and then \eqref{eq:P2} gives
	\[
	\mathcal E_{\lambda,J}(u)-A^2L^d=\cI(u)+\cH(u)+\cW_\lambda(u)+\int_{\TT}\diver\bigl(f(|b|)Y\bigr)\,dx .
	\]
	By Lemma~\ref{lem:reg} and the continuity of $b$ we have
	\[
	[Y]=[\ub]\,b-[Db]\,b=2\bigl(b-(b\cdot\nu_E)\nu_E\bigr),
	\]
	yielding $[f(|b|)Y]\cdot\nu_E=0$. Thus the boundary contributions of
	the two phases cancel. Here we used the divergence theorem in each phase for the field $f(|b|)Y$, which is continuous up to $\partial E$ by Lemma~\ref{lem:reg} and has bounded divergence by \eqref{eq:P2}. Since $\partial E$ is of class $C^2$, we can apply it on the subsets of each phase at distance larger than $s$ from $\partial E$, and then let $s\downarrow0$. Since $A^2=\sigma_\lambda(h)$, \eqref{eq:BVid} follows.
	For $\lambda=0$ all coefficients reduce to those of Subsection~\ref{sec: ideas} and $\eta=0$.
	
	We now remove the above assumption to show \eqref{eq:BVid} for every $u \in \mathcal{A}_\lambda(\TT)$. Non-negativity follows again from $|z|\le1$ and $W_\lambda\ge0$. We have that $u=2\mathbf 1_E-1$ with $P(E;\TT)<\infty$. By \cite[Theorem~13.8]{Mag}, whose proof applies verbatim on $\TT$, there
	exist open sets $F_j$ with smooth boundary such that $|F_j\triangle E|\to0$ and
	$P(F_j;\TT)\to P(E;\TT)$. Fix a field $T\in C^\infty(\TT;\R^d)$ with
	$\int_E\diver T\,dx>0$ and let $(f_t)$ be its flow. Arguing as in the proof of
	\cite[Lemma~17.21]{Mag}, uniformly in $j$ large, we can find $t_j\to0$ such that the sets
	$E_j:=f_{t_j}(F_j)$ has smooth boundary, $|E_j|=|E|$, $|E_j\triangle E|\to0$
	and $P(E_j;\TT)\to P(E;\TT)$.
	
	Set $u_j:=2\mathbf 1_{E_j}-1$. Since the functions are
	binary, we have that $u_j\to u$ in every $L^p$ for every $p<\infty$, and, up to a subsequences, pointwise almost everywhere on $\TT$. Moreover, $Du_j \stackrel{*}{\rightharpoonup} Du$ on $\TT$ and $|Du_j|(\TT)\to|Du|(\TT)$.
	
	Let $v_j,b_j$ be the potential and the field of $u_j$, and let
	$z_j$, $\eta_j$, $W_j$ be the corresponding quantities defined above associated to $u_j$.
	Equality \eqref{eq:BVid} for smooth sets gives for every $j$
	\begin{equation}\label{eq:approx}
		\mathcal E_{\lambda,J}(u_j)-\sigma_{\lambda}(h)L^d
		=\cI(u_j)+\cH(u_j)+\cW_\lambda(u_j) .
	\end{equation}
	We now pass to the limit in each term.
	
	\emph{Fields.} Since the function $u_j-u$ has zero average, elliptic estimates for the operator $R^{\mathrm{per}}_\lambda$ give
	$\|v_j-v\|_{W^{2,p}}\le C_p\|u_j-u\|_{L^p}\to0$ for every $p<\infty$. This gives
	$b_j\to b$ in $W^{1,p}$. Choosing $p>d$, we get $v_j\to v$ and $b_j\to b$
	uniformly, and $Db_j\to Db$ in $L^2$.
	
	\emph{Energy.} By approximation, $J|Du_j|(\TT)\to J|Du|(\TT)$, and
	$\int(|b_j|^2+\lambda^2v_j^2)\to N^\mathrm{per}_\lambda(u)$ by uniform convergence.
	Therefore, $\mathcal E_{\lambda,J}(u_j)\to \mathcal E_{\lambda,J}(u)$.
	
	\emph{Interface defect.} The map $b\mapsto\beta_\lambda(|b|)\,b/|b|$, extended by $0$ at $b=0$, is continuous, thus
	$z_j\to z$ uniformly on $\TT$. Therefore,
	\[
	\left|\int_{\TT} z_j\cdot dDu_j-\int_{\TT} z\cdot dDu\right|
	\le\|z_j-z\|_\infty|Du_j|(\TT)+\left|\int_{\TT} z\cdot d(Du_j-Du)\right|\longrightarrow0,
	\]
	and together with $|Du_j|(\TT)\to|Du|(\TT)$ this gives $\cI(u_j)\to\cI(u)$.
	
	\emph{Amplitude defect.} Using the uniform convergence of $b_j$ on $\TT$ we get $\cH(u_j)\to\cH(u)$.
	
	\emph{Multidimensional defect.} Since $v_j\to v$ and $b_j\to b$ uniformly on $\TT$ and
	$u_j(x) \to u(x)$ for almost every $x \in \TT$, we have $\eta_j\to\eta$ almost everywhere on $\TT$. Moreover, observe that $|\eta_j|$ is bounded uniformly in $j$ by definition. As $W_\lambda$ is a continuous function of $(b,Db,v)$ in
	each phase, and, up to a further subsequence, $Db_j\to Db$ almost everywhere on $\TT$, we have $W_j\to W_\lambda$ almost everywhere on $\TT$. Moreover, the
	functions $\omega(|b_j|)$, $f(|b_j|)$ and $1/\mathcal{C}(|b_j|)$ are bounded uniformly in $j$, by the uniform convergence of $b_j$ and since $\mathcal{C}\ge\sqrt{1-\lambda^2A^2}>0$. Hence, $0\le W_j\le C (1+|Db_j|^2)$ for every $j$ and some $C>0$. Since $|Db_j|^2\to|Db|^2$ in $L^1$, by the dominated convergence theorem we have $\cW_\lambda(u_j)\to\cW_\lambda(u)$.
	
	Therefore, passing to the limit in \eqref{eq:approx} proves \eqref{eq:BVid} for every $u \in \mathcal{A}_\lambda(\TT)$.
\end{proof}

\subsection{Global minimality of lamellae}
Using Theorem \ref{thm:unified} we can now prove global minimality of lamellae in the class $\mathcal{A}_\lambda(\TT)$ for every $d \geq 2$.

\begin{theorem}\label{thm:min}
	Let $d\ge2$, $\lambda\ge0$, $h>0$ and $J=j_\lambda(h)$. Every
	$u\in\mathcal A_\lambda(\TT)$ satisfies
	\begin{equation}\label{eq:1}
		\mathcal E_{\lambda,J}(u) \ge \sigma_\lambda(h)\,L^d .
	\end{equation}
	Equality holds if and only if
	\[
	u(x)=\sign\cos\Bigl(\frac{2\pi}{L}a\cdot x+\varphi\Bigr)
	\]
	for some $\varphi\in\R$ and some $a\in\Z^d\setminus\{0\}$ with
	$|a|=L/(2h)$. In particular, the minimum equals $\sigma_\lambda(h)L^d$ if and
	only if such an $a \in \Z^d$ exists, and in that case the global minimizers are exactly the functions of the above form.
\end{theorem}

Before proving the theorem, we need a preliminary result yielding a rigidity condition whenever $\cW_\lambda(u)=\cI(u)=\cH(u)=0$.

\begin{lemma}[Rigidity in $BV$]\label{lem:rigidity}
	Let $u\in\mathcal A_\lambda(\TT)$ and assume $\cI(u)=\cH(u)=\cW_\lambda(u)=0$.
	Then we have that $u=\sign\cos\bigl(\frac{2\pi}{L}a\cdot x+\varphi\bigr)$ for some
	$\varphi\in\R$ and some $a\in\Z^d\setminus\{0\}$ with $|a|=L/(2h)$.
\end{lemma}

\begin{proof}
	Recall that $b=-\nabla v\in W^{1,p}(\TT)$ for every $p<\infty$, so $b$ is
	continuous on $\TT$. Write $Du=-\nu_E|Du|$.
	
	Since $\cH(u)=0$ and $b$ is continuous,
	we have that $|b|\le A$ everywhere. Moreover,
	\[
	\cI(u)=J\int_{\TT}(1-z\cdot\nu_E)\,d|Du|,
	\]
	with $|z|=\beta_\lambda(|b|)\le1$, and $\beta_\lambda<1$ on $[0,A)$.
	Hence, $\cI(u)=0$ gives the condition $b=A\nu_E$ $|Du|$-a.e.. In turn, by continuity, this implies
	\begin{equation}\label{eq:2}
	\operatorname{spt}|Du|\subset\{|b|=A\}.
	\end{equation}
	Let $U:=\TT\setminus\operatorname{spt}|Du|$. On each connected component of
	$U$ we have $Du=0$ and thus $u$ is almost everywhere constant. In particular, on every connected component $-\Delta v+\lambda^2v$ is constant and hence the potential $v$ is smooth and $\Delta b=\lambda^2 b$. In particular, $b$ is
	analytic on $U$. Note that, setting $O:=\{b\ne0\}$, the sets $O$ and $U$ are open and cover $\TT$.
	Moreover, $U\ne\TT$. Indeed, otherwise we would have that $u$ is a constant function, which is excluded by the zero average for $\lambda=0$, and by the inequality $\mathcal E_{\lambda,J}(\pm1)=L^d/\lambda^2>A^2L^d$ for $\lambda>0$.
	
	On the set $O$, by \eqref{eq:Wsq} and Lemma~\ref{lem:coeff}(iv), the condition $W_\lambda=0$ almost everywhere gives $\zeta=0$,
	$M=0$, $\kappa=0$ and $\eta=0$ almost everywhere on $O$. 
	Hence, we have that $Db=\ub\,n\otimes n$ almost everywhere on $O$, where $n=b/|b|\in W^{1,p}_{\rm loc}(O)$. By the chain rule,
	$Dn=|b|^{-1}(\Id-n\otimes n)Db=0$ almost everywhere. Thus $n$, and hence $P:=n\otimes n$, is locally constant on $O$.
	
	Fix a point $x_0\in\TT\setminus O$, so $b(x_0)=0$
	and, by \eqref{eq:2}, $x_0\in U$. 
	Let $D\subset U$ be a small ball around $x_0$. If we had $b\equiv0$ on
	some ball in $D$, analyticity would give $b\equiv0$ on the connected component
	$U'$ of $U$ containing $D$. Since $U\ne\TT$, $\partial U'\neq\emptyset$ and
	$\partial U'\subset\operatorname{spt}|Du|$, where $|b|=A$, this would contradict
	continuity. Hence the set $O\cap D$ is dense in $D$. Since $n$ is locally constant we can find a ball in $O\cap D$ such that $n\equiv e$ on that ball. There we then have $b-(b\cdot e)e\equiv0$. Thus, by analyticity we also have
	$b\parallel e$ on $D$, and $P=e\otimes e$ on $O\cap D$. Therefore, $P$ extends to
	a locally constant map on $\TT$, but since $\TT$ is connected, we infer that $P\equiv
	e\otimes e$ for a fixed $e\in\mathbb S^{d-1}$, and $b\parallel e$ on the whole torus $\TT$.
	
	Recalling that $b=A \nu_E$ $|Du|$-a.e., we get $\nu_E=\pm e$
	$|Du|$-a.e.. Hence, $\xi\cdot Du=0$ for every $\xi\perp e$. This implies that on the
	periodic lift $u,b,v$ are of the type $u(x)=g(x\cdot e)$ with $g\in BV_{\rm loc}(\R;\{-1,1\})$,
	$b=B(x\cdot e)e$ with $B'=g-\lambda^2 V$, and $v=V(x\cdot e)$. Moreover, the jump set
	of $g$ is locally finite, and at each jump we have $|B|=A$. Since $b=A\nu_E$ on the jumps, we infer that $B=-A$ at the left end and $B=A$ at the right end of each positive layer, and conversely for the negative layers.
	
	Using the condition $\eta=0$ on $O$ and continuity (on each layer $B''=\lambda^2B$ and $B$ is not constant, so that the zeros of $B$ are isolated and $O$ is dense in the layer), we get that $gB'=\mathcal{C}(|B|)>0$
	on each layer, so $B$ is strictly monotone from $\mp A$ to $\pm A$. Thus, $B$ is a $C^1$ bijection of the layer onto $[-A,A]$, integration with a change of variables $s \mapsto B(s)$ gives
	\[
	\int_{-A}^{A}\frac{dB}{\mathcal{C}(|B|)}
	=\frac2\lambda\artanh(\lambda A)=h
	\qquad(\text{and }2A=h\text{ if }\lambda=0).
	\]
	Thus $u$ is a periodic stripe of width $h$ with normal $e$. It is
	well defined on $\TT$ if and only if $a:=Le/(2h)\in\Z^d$, which gives
	$|a|=L/(2h)$.
\end{proof}

We are now ready to prove Theorem \ref{thm:min}.

\begin{proof}[Proof of Theorem \ref{thm:min}]
The inequality follows from Theorem~\ref{thm:unified}, since the right hand side of \eqref{eq:BVid} is non-negative. 
If $u$ is a striped set as in the statement, it has zero average and
flat interfaces. Since it is a one-dimensional set and $\eta=0$ on the optimal profile, it gives $\cW_\lambda(u)=0$. Moreover, by definition of $u$, we have $|b| \leq A$ and $b=A\nu_E$ on the interfaces. Therefore,
$\cI(u)=\cH(u)=0$.

Conversely, if equality holds, Theorem~\ref{thm:unified}
gives $\cI(u)=\cH(u)=\cW_\lambda(u)=0$. Lemma~\ref{lem:rigidity} shows in turn
that $u$ is of the form as in the statement.
\end{proof}

Having the periodic global minimizers classification at hand, the complete characterization of global minimizers in the Neumann case readily follows.

\begin{corollary}\label{cor:neumann}
	Let $d\ge2$, $\lambda\ge0$, $h>0$ and $J=j_\lambda(h)$. Every
	$u\in\mathcal A_\lambda(Q_L)$ satisfies
	\[
	\mathcal E^N_{\lambda,J}(u) \ge \sigma_\lambda(h)\,L^d .
	\]
	Equality is attained if and only if $L/h$ is a positive integer. In
	this case the global minimizers are exactly the functions of the type $
	u(x)=\pm\sign\cos\bigl(\frac{\pi }{h}\,x_j\bigr)$ for $j\in\{1,\dots,d\}$.
\end{corollary}

\begin{proof}
	Let $U$ be the even reflection of $u$ across the faces of $Q_L$,
	extended periodically to $\mathbb T^d_{2L}$. Then $U \in
	\mathcal A_\lambda(\mathbb T^d_{2L})$ and
	$\mathcal E^N_{\lambda,J}(u)=2^{-d}\mathcal E^{\mathrm{per}}_{\lambda,J}(U)$ (see
	\cite[Lemma~6.6]{R}). The lower bound and the characterization of the
	equality cases then follow from Theorem~\ref{thm:min} on
	$\mathbb T^d_{2L}$ together with the reflection symmetries of $U$,
	exactly as in \cite[Section~6]{R}.
\end{proof}

\section{Minimizers of Ohta--Kawasaki with nonzero average}\label{sec:mean}

In this section we show that for $2\le d\le7$ there exists $m_d>0$ such that,
for every $0<|m|<m_d$ and every torus compatible with the optimal biased
stripe, the global minimizers with average $m$ are optimal biased stripes.
The proof combines a (non-sharp) calibration identity for $m\neq0$ with a
regularity property of global minimizers. We work in the periodic
setting. The Neumann case follows by reflection as in
Section~\ref{sec: cali}.

\medskip
\noindent\textbf{Notation for this section.} In this section $J>0$ is fixed
and $\lambda=0$. Let $m\in(-1,1)$ and
\[
\mathcal A^m(\TT):=\Bigl\{u\in BV(\TT;\{-1,1\}):\ \fint_{\TT}u=m\Bigr\}.
\]
For $u\in\mathcal A^m(\TT)$ set $\ub:=u-m$, so that $\ub=1-m$ on $E$ and $\ub=-(1+m)$ on $\TT\setminus E$. Here, $v$
denotes the zero-average solution of $-\Delta v=\ub$, and $b:=-\nabla v$,
so that $\diver b=\ub$. The energy is given by
\[
\mathcal E^m_J(u):=J|Du|(\TT)+N^{\mathrm{per}}_0(\ub)=J|Du|(\TT)+\int_{\TT}|b|^2\,dx .
\]
Similarly, on the cube we set $\mathcal A^m(Q_L):=\{u\in BV(Q_L;\{-1,1\}):\ \fint_{Q_L}u=m\}$ and $\mathcal E^{N,m}_J(u):=J|Du|(Q_L)+N^N_0(\ub)$, where $N^N_0$ is defined in Section~\ref{sec:setting}.
The optimal amplitude now depends on $m$. We define
\[
A^3:=\frac{3J(1-m^2)}{2}, \qquad P_m:=\frac{2A}{1-m^2}.
\]
For $|m|<1$ let $s_m:\R\to\{-1,1\}$ be the $2P_m$-periodic profile
\[
s_m(t):=
\begin{cases}
	1, & t\in[0,(1+m)P_m) \pmod{2P_m},\\
	-1, & t\in[(1+m)P_m,2P_m) \pmod{2P_m},
\end{cases}
\]
whose positive and negative layers have widths $(1+m)P_m=2A/(1-m)$ and
$(1-m)P_m=2A/(1+m)$. Note that $\fint s_m=m$. The \emph{optimal biased stripes}
are the functions $u(x)=s_m(x\cdot\nu+\tau)$, with $\nu\in\mathbb S^{d-1}$ and
$\tau\in\R$. Such a function is an element of $\mathcal A^m(\TT)$ if and
only if $\nu=2P_m a/L$ for some $a\in\Z^d$, which then satisfies
$|a|=L/(2P_m)$. Moreover, by definition the optimal biased stripes have energy density $A^2$.

\begin{figure}[h]
	\centering
	\begin{tikzpicture}[x=1.05cm,y=1.05cm]
		\def\Lt{4.4721}
		\tikzset{dotted set/.style={pattern={Dots[radius=0.5pt,distance=2.8pt]}}, iface/.style={black!65, line width=0.3pt}}
		\begin{scope}
			\clip (0,0) rectangle (\Lt,\Lt);
			\begin{scope}[rotate=26.5651]
				\foreach \k in {-1,0,1,2,3}{
					\fill[dotted set] ({2*\k+0.3},-3) rectangle ({2*\k+0.3+4/3},5);
					\draw[iface] ({2*\k+0.3},-3) -- ({2*\k+0.3},5) ({2*\k+0.3+4/3},-3) -- ({2*\k+0.3+4/3},5);
				}
				\draw[->, line width=0.9pt, color={rgb,1:red,0;green,0.3;blue,0.7}] (2.9,0.9) -- (3.9,0.9) node[right, fill=white, inner sep=1pt] {$e$};
			\end{scope}
		\end{scope}
		\draw[black!70, line width=0.5pt] (0,0) rectangle (\Lt,\Lt);
		\node at (\Lt/2,-0.4) {(a)};
		\begin{scope}[xshift=5.6cm]
			\foreach \a/\b in {0/{2/3}, {4/3}/{8/3}, {10/3}/4}{
				\fill[dotted set] (0,\a) rectangle (4,\b);
			}
			\foreach \y in {2/3, 4/3, 8/3, 10/3}{\draw[iface] (0,\y) -- (4,\y);}
			\draw[black!70, line width=0.5pt] (0,0) rectangle (4,4);
			\draw[|<->|, line width=0.4pt] (4.25,4/3) -- node[right] {$(1+m)P_m$} (4.25,8/3);
			\draw[<->|, line width=0.4pt] (4.25,8/3) -- node[right] {$(1-m)P_m$} (4.25,10/3);
			\node at (2,-0.4) {(b)};
		\end{scope}
	\end{tikzpicture}
	\caption{Optimal biased stripes for $m=1/3$, so that the positive layers (dotted) are twice as wide as the negative ones. (a) On the torus with $L=2\sqrt5\,P_m$ and $e=(2,1)/\sqrt5$, that is $a=(2,1)$. (b) On the square $Q_L$ with $L=4P_m$ and Neumann boundary conditions, as in Corollary~\ref{cor:biasedneumann}: the layers are parallel to a face, and the boundary cuts the extreme layers at their midpoints.}
	\label{fig:biased}
\end{figure}
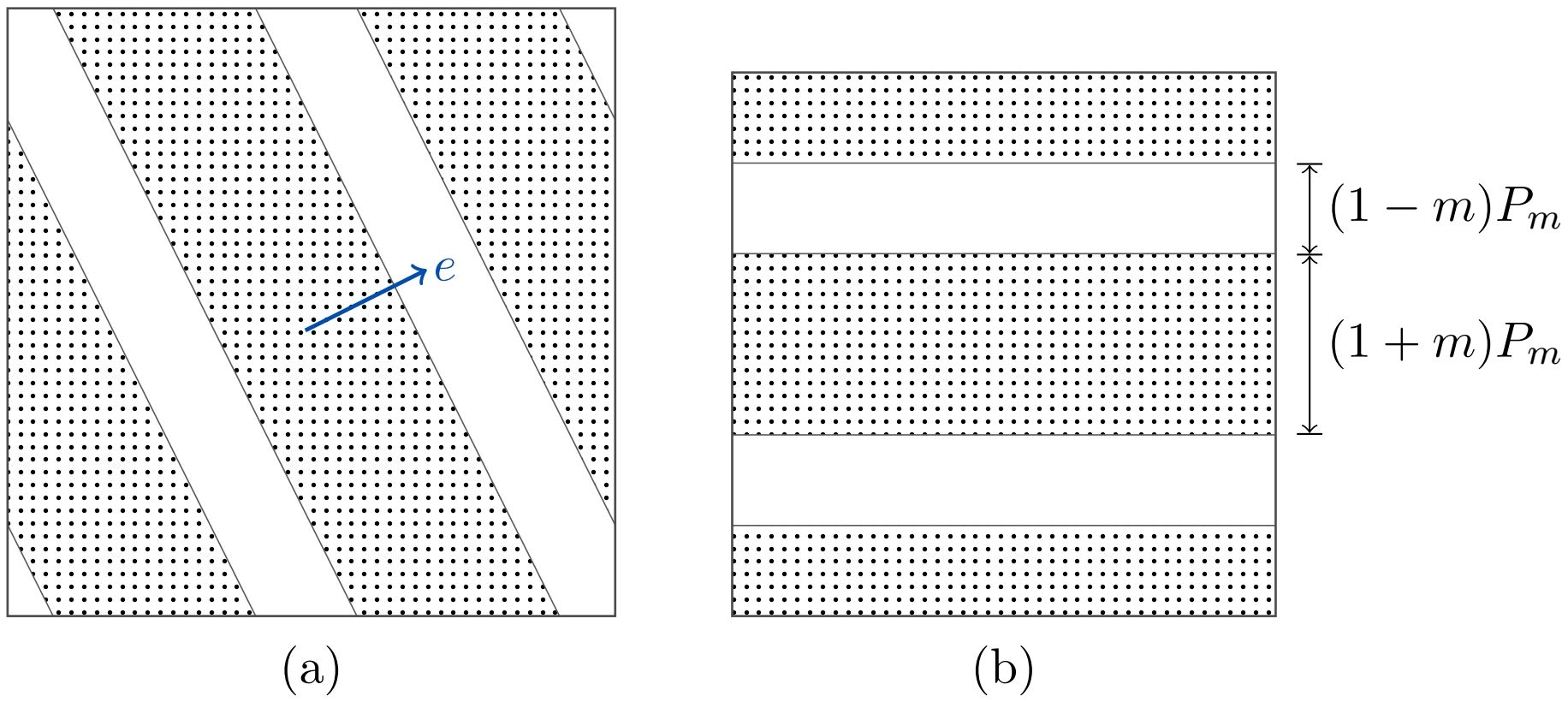

The main result of this section is the following.

\begin{theorem}\label{thm:biased}
	For every $2\le d\le7$ there exists $m_d>0$ such that, for every $J>0$,
	every $L>0$ and every $|m|<m_d$, each $u\in\mathcal A^m(\TT)$ satisfies
	\begin{equation}\label{eq:biased}
		\mathcal E^m_J(u) \ge \left(\frac{3J(1-m^2)}{2}\right)^{2/3}L^d=A^2L^d .
	\end{equation}
	Equality holds if and only if $u(x)=s_m(x\cdot e+\tau)$ for some
	$\tau\in\R$ and $e=2P_m a/L$ with $a\in\Z^d\setminus\{0\}$ and
	$|a|=L/(2P_m)$. In particular, if such an $a \in \Z^d$ exists, the minimum of
	$\mathcal E^m_J$ on $\mathcal A^m(\TT)$ equals $A^2L^d$, and the global minimizers
	are exactly the optimal biased stripes compatible with $\TT$.
\end{theorem}

We now introduce the non-sharp calibration result, which is the first of the main ingredients in the proof of Theorem \ref{thm:biased}.

Let $\beta_0$ be given by the explicit formula in Subsection~\ref{sec: ideas}, with the new $A$ (depending on $m$), let $z:=\beta_0(|b|)\,n$ ($z:=0$ if $b=0$), and set, for $r>0$,
\[
\omega(r):=\frac{J(1-m^2)}{r^3}\Bigl(\beta_0(r)-r\,\beta_0'(r)\Bigr)=
\begin{cases}\frac23,& r\le A,\\[1mm] \frac{2A^3}{3r^3},& r>A,\end{cases}
\qquad
f(r):=\frac1{r^2}\int_0^r t^3\omega(t)\,dt .
\]
Let $Y:=(\ub\,\Id-Db)\,b$. At points with $|b|>0$, write $Db$ in block form as in
Subsection~\ref{sec: ideas}, now with $\ub=\tr Db=s+\kappa$, and set
\[
W:=\omega(|b|)\,|b|^2|\zeta|^2+\bigl(\omega(|b|)\,|b|^2-f(|b|)\bigr)\kappa^2+f(|b|)\,|M|^2\quad(|b|>0),\qquad W:=0\quad(b=0).
\]
Finally define
\[
\cI(u):=2J\int_{\partial^*E}\bigl(1-z\cdot\nu_E\bigr)\,d\Hd,\ \ 
\cH(u):=\int_{\TT}(|b|^2-A^2)_+\,dx,\ \ 
\cL(u):=\int_{\TT}\ub\,\min\{|b|^2,A^2\}\,dx,
\]
\[
\cW_+(u):=\int_{E}W\,dx,\qquad \cW_-(u):=\int_{\TT\setminus E}W\,dx, \qquad
\cF(u):=\int_{\partial E}f(|b|)\,Y\cdot\nu_E\,d\Hd,
\]
and $\cW(u):=\cW_+(u)+\cW_-(u)$. The integrand of $\cF(u)$ is well defined, since $Y\cdot\nu_E$ has the same trace from both sides of $\partial E$ (by Lemma~\ref{lem:reg} applied to $\widetilde{u}$).

\begin{proposition}\label{prop:mean}
	Fix $d \geq 2$ and $m \in (-1,1)$. Let $u\in\mathcal A^m(\TT)$ and assume that $\partial E$
	is of class $C^2$. Then
	\begin{align}
		\mathcal E^m_J(u)-A^2L^d
		&=\cI(u)+\cH(u)+\frac{\cW(u)}{1-m^2}+\frac{2m}{1-m^2}\,\cL(u) \label{eq:mean1}\\
		&=\cI(u)+\cH(u)+\frac{\cW_+(u)}{(1-m)^2}+\frac{\cW_-(u)}{(1+m)^2}
		+\frac{4m}{(1-m^2)^2}\,\cF(u) .\label{eq:mean2}
	\end{align}
	Equation \eqref{eq:mean1} actually holds for every $u \in \mathcal{A}^m(\TT)$.
	
\end{proposition}

\begin{remark}\label{rem:signed}
	We remark that the terms $\cI,\cH,\cW,\cW_\pm$ are non-negative, while the terms $\cL$ and $\cF$ have no sign in general. Since $|E|=\frac{1+m}{2}L^d$ and
	$|\TT\setminus E|=\frac{1-m}2L^d$, we have
	\[
	\cL(u)=\frac{(1-m^2)L^d}{2}\Bigl(\fint_E\min\{|b|^2,A^2\}\,dx
	-\fint_{\TT\setminus E}\min\{|b|^2,A^2\}\,dx\Bigr).
	\]
	That is, $\cL$ essentially measures the imbalance of the (truncated) field
	between the two different phases, and either phase may carry the larger intensity.
	Similarly, $\cF$ is the flux of $f(|b|)Y$ through $\partial E$. However, this flux may point either way, giving the unchecked sign. Notice that actually for the optimal biased stripes both terms vanish. Indeed, $Y=0$, so $\cF=0$, and each phase has $\fint\min\{|b|^2,A^2\}=A^2/3$, so $\cL=0$.
	Hence \eqref{eq:mean1} and \eqref{eq:mean2} are exact on biased stripes.
	
	We also emphasize that, for $m\ne0$, these terms cannot be expected to be non-negative in general. Indeed, by \eqref{eq:mean1}, the condition $m\,\cL(u)\ge0$ for all $u\in\mathcal A^m(\TT)$ would give $\mathcal E^m_J\ge A^2L^d$, that is, global
	minimality of biased stripes for every $m\in(-1,1)$. The same conclusion
	would follow from $m\,\cF(u)\ge0$ by \eqref{eq:mean2}. This is numerically false for $|m|$ close to $1$, where configurations of droplets have strictly lower
	energy.
\end{remark}

We now prove Proposition~\ref{prop:mean}. The proof follows the lines of the
proof of Theorem~\ref{thm:unified}, with some modifications due to the
non-zero average of $u$. We highlight the points where the two proofs differ.

\begin{proof}
	We argue as in the proof of Theorem~\ref{thm:unified}, with $u$ replaced by
	$\ub$. Indeed, notice that $\ub$ is constant in each phase and
	$[\ub]=[u]=2$, so Lemma~\ref{lem:reg} and the interface cancellation apply
	unchanged. Only two points change.
	
	Since $u\in\{\pm1\}$, we have $\ub^2=1-m^2-2m\,\ub$ instead of $u^2=1$. Recalling $A^3=3J(1-m^2)/2$, the computation of $\diver z$ in Subsection~\ref{sec: ideas}, with $u$ replaced by $\ub$, gives
	\[
	J(1-m^2)\,\diver z=\ub\,\bigl(A^2-\min\{|b|^2,A^2\}\bigr)+\omega(|b|)\,b\cdot Y .
	\]
	Therefore,
	\[
	|b|^2+J\ub\,\diver z
	=A^2+(|b|^2-A^2)_+-\frac{2m}{1-m^2}\,\ub\,\bigl(A^2-\min\{|b|^2,A^2\}\bigr)
	+\frac{\omega(|b|)}{1-m^2}\,\ub\,b\cdot Y .
	\]
	Since $\int_{\TT}\ub\,dx=0$, integrating gives
	\[
	\mathcal E^m_J(u)-A^2L^d=\cI(u)+\cH(u)+\frac{2m}{1-m^2}\,\cL(u)
	+\frac1{1-m^2}\int_{\TT}\omega(|b|)\,\ub\,b\cdot Y\,dx .
	\]
	
	Using the fact that $\ub$ is constant in each phase, $\diver Y=\ub^2-|Db|^2$, and the choice of $f$ giving $|b|f'(|b|)+2f(|b|)=\omega(|b|)\,|b|^2$,
	gives that $\omega(|b|)\,\ub\,b\cdot Y=W+\diver(f(|b|)Y)$ in each phase. Recall that $\int_{\TT}\diver(f(|b|)Y)\,dx=0$, hence $\int_{\TT}\omega(|b|)\,\ub\,b\cdot Y\,dx=\cW(u)$, which proves \eqref{eq:mean1}.
	Set $G(r):=\int_0^r t\,\omega(t)\,dt$. Then we have
	$G(r)+rG'(r)=\min\{r^2,A^2\}$ and $G'(r)=r\,\omega(r)$, which yields
	\[
	\diver\bigl(G(|b|)b\bigr)=\ub\,\min\{|b|^2,A^2\}-\omega(|b|)\,b\cdot Y .
	\]
	By definition, $G(|b|)b$ is continuous on $\TT$, its divergence has zero integral, and thus $\cL(u)=\int_{\TT}\omega(|b|)\,b\cdot Y\,dx$. Integrating
	$\omega(|b|)\,\ub\,b\cdot Y=W+\diver(f(|b|)Y)$ separately over each phase, with outer
	normals $\nu_E$ and $-\nu_E$ respectively, gives
	\[
	(1-m)\int_E\omega(|b|)\,b\cdot Y\,dx=\cW_+(u)+\cF(u),\qquad
	-(1+m)\int_{\TT\setminus E}\omega(|b|)\,b\cdot Y\,dx=\cW_-(u)-\cF(u).
	\]
	Hence $\cL(u)=\cW_+(u)/(1-m)-\cW_-(u)/(1+m)+2\cF(u)/(1-m^2)$. Inserting this into
	\eqref{eq:mean1} and using
	$\frac1{1-m^2}+\frac{2m}{(1-m^2)(1-m)}=\frac1{(1-m)^2}$ and
	$\frac1{1-m^2}-\frac{2m}{(1-m^2)(1+m)}=\frac1{(1+m)^2}$ gives \eqref{eq:mean2}.
	
	Finally, \eqref{eq:mean1} extends to every $u\in\mathcal A^m(\TT)$ by the same
	volume preserving approximation used in the proof of Theorem \ref{thm:unified}.
\end{proof}

The second main ingredient is the following regularity property for global minimizers of $\mathcal E^m_J$. It follows essentially combining results from \cite{ACO} and \cite{AFM}. Given $E=\{u=1\}$, we set $\Gamma:=\partial E=\partial^* E$. When $\Gamma$ is of class $C^2$, $\II$ and $H$ denote its second fundamental form and its mean curvature, with the conventions of Section~\ref{sec:notation}.

\begin{lemma}\label{lem:regularty}
	Fix $2 \leq d \leq 7$, $\overline{m} \in (0,1)$, $J>0$, and assume $|m| \leq \overline{m}$. There exist $L_*,\rho,K>0$ such that the following hold. Let $L \geq L_*$, and let $u\in \mathcal{A}^m(\TT)$ be a global minimizer for $\mathcal E_J^m$ on $\TT$. Then, there is an additive normalization of $v$ for which
	\[
	JH+2v=0 \quad \mbox{on $\Gamma$}, \qquad \|v\|_{L^\infty}+\|b\|_{L^\infty} \leq K.
	\]
	The periodic lift of $\Gamma$ has reach at least $\rho$, it is a $C^{3,\alpha}$ hypersurface for every $\alpha<1$, and satisfies
	\[
	\| \II \|_{L^\infty(\Gamma)}+\| \nabla^\Gamma \II \|_{L^\infty(\Gamma)} \leq K, \qquad \|Db\|_{L^\infty(\TT)} \leq K.
	\]
	Moreover, there exists $R>0$ such that no ball of radius greater than $R$ is contained in the periodic lift of $E$.
	The constants above depends only on $d$, $J$ and $\overline{m}$.
\end{lemma}

We postpone its proof in the next subsection.

The third main ingredient is an absorption estimate for configurations whose interface
is regular and satisfies the Euler--Lagrange equation, such as the global minimizers in
Lemma~\ref{lem:regularty}. It states that the deviation of $\Gamma$ from a flat interface
and the signed terms in \eqref{eq:mean2} are controlled by the nonnegative part of the
calibration identity,
\[
\mathcal D(u):=\cI(u)+\cH(u)+\frac{\cW(u)}{1-m^2}.
\]
All these quantities vanish on optimal biased stripes and are quadratic in the deviation
from them. Indeed, $\cI$ penalizes $b-A\nu_E$ on $\Gamma$, while $\cW$ penalizes the
derivatives of $b$ tangential to $\Gamma$, which are close to $A\,\II$ when
$b\approx A\nu_E$. The terms in \eqref{eq:abs2} are a priori only linear, but on $\Gamma$
we have $f(|b|)\,Y\cdot\nu_E\approx\frac{A^4}{6}H$, and to first order both $\int_\Gamma H$
and $\cF-\frac{A^4}{6}\int_\Gamma H$ are integrals of tangential divergences over the
closed surface $\Gamma$, hence their linear parts vanish.

\begin{proposition}\label{prop:absorbtion}
	Fix $d \geq 2$, $J>0$, $\overline{m}<1$, $\rho>0$, $R>0$, and $K<+\infty$. Let $|m|<\overline{m}$ and $u \in \mathcal{A}^m(\TT)$. Assume that the periodic lift of $\Gamma$ associated to $u$ is a $C^3$ surface with two-sided reach at least $\rho$, $\|\II\|_{L^\infty(\Gamma)}+\|\nabla^\Gamma\II\|_{L^\infty(\Gamma)}\le K$, $|b| \leq K$, the bounds on each phase $|Db| \leq K$ hold, and, for a constant $\mu \in \R$,
	\begin{equation}\label{eq:EL}
		JH+2v=\mu \qquad \mbox{on $\Gamma$}.
	\end{equation}
	Assume moreover that no ball of radius greater than $R$ is contained in the periodic lift of $E$. Then, 
	\begin{align}
		\int_\Gamma \left( |b-A\nu_E|^2 + |\II|^2+|\nabla^\Gamma \II|^2 \right) \, d\Hd & \leq C \mathcal{D}(u) , \label{eq:abs1} \\
		\left| \int_\Gamma H(x) \, d\Hd(x) \right|+\left| \cF(u)-\frac{A^4}{6} \int_\Gamma H(x) \, d\Hd(x) \right| & \leq C\mathcal{D}(u). \label{eq:abs2}
	\end{align}
	Above, the constant $C>0$ depends only on $d$, $J$, $\overline{m}$, $\rho$, $R$ and $K$, but not on $L>0$.
\end{proposition}

Since the proof of Proposition \ref{prop:absorbtion} is quite long, we also postpone it.
We are now ready to prove Theorem \ref{thm:biased}.

\begin{proof}[Proof of Theorem \ref{thm:biased}]
	We first assume $J=1$, fix $\overline m:=1/2$, and
	let $L\ge L_*$ and $|m|<\overline m$, where $L_*,\rho,K$ are given by
	Lemma~\ref{lem:regularty}. Notice that then we have $1\pm m\ge\frac12$, $1-m^2\ge\frac34$, and
	$A^3=\frac32(1-m^2)\le\frac32$. It is clear that by the direct method the functional $\mathcal E^m_1$ admits a global minimizer on $\mathcal A^m(\TT)$. Let $u$ be a global minimizer. By Lemma~\ref{lem:regularty}, the hypersurface $\Gamma=\partial E$ is $C^{3,\alpha}$ for every $\alpha<1$, whose periodic lift has two-sided reach at least $\rho$. Moreover, we have the estimates $\|b\|_{L^\infty}+\|Db\|_{L^\infty}\le K$, $|\mathrm B_\Gamma|+|\nabla^\Gamma\mathrm B_\Gamma| \le K$, and \eqref{eq:EL} holds with $\mu=0$, and no ball of radius greater that $R_0>0$ is contained in the periodic lift of $E$.
	We now divide the proof in five steps.
	
	\noindent \emph{Step 1:} By the previous considerations, the function $u$ satisfies the assumptions of Proposition~\ref{prop:absorbtion} with constants $\rho,K,R_0$ independent of $u$, $m$ and $L$. Let $C$ be the corresponding constant, which depends only on $d$ and these data. Then \eqref{eq:abs2} gives
	\[
	|\cF(u)|\le\frac{A^4}{6}\Bigl|\int_\Gamma H\,d\Hd\Bigr|
	+\Bigl|\cF(u)-\frac{A^4}{6}\int_\Gamma H\,d\Hd\Bigr|
	\le C_1\,\mathcal D(u),\qquad C_1:=C\Bigl(1+\frac{A^4}{6}\Bigr),
	\]
	and $C_1$ is bounded independently of $m$, using the fact that $A^3\le\frac32$. Recall from the proof of Proposition~\ref{prop:mean} that
	$\cL(u)=\cW_+(u)/(1-m)-\cW_-(u)/(1+m)+2\cF(u)/(1-m^2)$. Using the fact that $1\pm m\ge\frac12$,
	$\cW(u)\le (1-m^2)\,\mathcal D(u)\le\mathcal D(u)$, we estimate
	\[
	|\cL(u)|\le 2\,\cW(u)+\frac83\,|\cF(u)|\le C_{\cL}\,\mathcal D(u),\qquad
	C_{\cL}:=2+\frac83\,C_1 .
	\]
	
	\noindent \emph{Step 2: Choice of $m_d$ and inequality.} By \eqref{eq:mean1} we have
	\[
	\mathcal E^m_1(u)-A^2L^d=\mathcal D(u)+\frac{2m}{1-m^2}\,\cL(u)
	\ge\Bigl(1-\frac{2|m|\,C_{\cL}}{1-m^2}\Bigr)\mathcal D(u).
	\]
	Using that the function $t\mapsto(1-t^2)/(2t)$ is strictly decreasing on $(0,1)$, we can choose $m_d\in(0,\frac12]$ such that $C_{\cL}\le(1-m_d^2)/(2m_d)$. Then, for every
	$0\leq|m|<m_d$ we have $2|m|C_{\cL}<1-m^2$, and thus
	\begin{equation}\label{eq:kappa}
		\mathcal E^m_1(u)-A^2L^d\ge\kappa_m\,\mathcal D(u),\qquad
		\kappa_m:=1-\frac{2|m|\,C_{\cL}}{1-m^2}>0.
	\end{equation}
	Since $m_d$ depends only on $d$ through the constant $C_{\cL}$, this gives $\mathcal E^m_1(u)\ge A^2L^d$. Since $u$ was a global minimizer, every $w\in\mathcal A^m(\TT)$ satisfies $\mathcal E^m_1(w)\ge \mathcal E^m_1(u)\ge A^2L^d$. This proves \eqref{eq:biased}.
	
	\noindent \emph{Step 3: equality.} Let $w\in\mathcal A^m(\TT)$ such that
	$\mathcal E^m_1(w)=A^2L^d$. By the previous step we have that $w$ is a global minimizer. Hence, all the above properties apply to $w$. Thus, \eqref{eq:kappa} gives $\mathcal D(w)=0$, which in turn implies $\cI(w)=\cH(w)=\cW(w)=0$. 
	We now argue similarly as in Lemma~\ref{lem:rigidity}, with
	$\lambda=0$ and $u$ replaced by $\ub$. We only indicate the changes. 
	The condition $\cH(w)=0$ gives $|b|\le A$, while $\cI(w)=0$ gives $b=A\nu_E$ on
	$\Gamma$. 
	On $\{b\ne0\}$, the condition $\cW(w)=0$ gives the structure $Db=\ub\,n\otimes n$ and $Dn=0$.
	In the interior of each phase $\ub$ is constant, hence $b$ is harmonic and thus
	analytic. Arguing as in Lemma~\ref{lem:rigidity}, we can find $e\in\mathbb S^{d-1}$ with the property that $b\parallel e$ on $\TT$ and $\nu_E=\pm e$ on $\Gamma$. 
	Hence, on the periodic lift we have $w(x)=g(x\cdot e)$ and $b=B(x\cdot e)e$ with $B'=g-m$. On each positive layer $B'=1-m$ and $B$ increases from $-A$ to $A$, so the layer has width $2A/(1-m)=(1+m)P_m$. On each negative layer $B'=-(1+m)$ and $B$ decreases
	from $A$ to $-A$, so the layer has width $2A/(1+m)=(1-m)P_m$. Therefore,
	$w(x)=s_m(x\cdot e+\tau)$ for some $\tau\in\R$. Since $s_m$ has period
	$2P_m$, the function $w$ is $L$-periodic in each coordinate direction if and
	only if $Le_i\in2P_m\Z$ for all $i$, that is, $a:=Le/(2P_m)\in\Z^d$. Thus,
	$|a|=L/(2P_m)$. On the other hand, for the optimal biased stripes, we have $\mathcal D=0$ and $\cL=0$ (see Remark~\ref{rem:signed}), so equality holds by \eqref{eq:mean1}.
	
	\noindent \emph{Step 4: Small tori.} Let now $0<L<L_*$ and $u\in\mathcal A^m(\TT)$. Choose $N\in\N$ such that $NL\ge L_*$, and let $\check u$ be the periodic extension of $u$ to $\mathbb T^d_{NL}$. Then, by definition we have $\check u\in\mathcal A^m(\mathbb T^d_{NL})$ since the average is unchanged, and $\mathcal E^m_1(\check u;\mathbb T^d_{NL})=N^d\mathcal E^m_1(u;\TT)$. The previous two steps applied on
	$\mathbb T^d_{NL}$ give \eqref{eq:biased} for $u$ on $\TT$. If equality holds for $u$, then it holds also for $\check u$, This implies $\check u(x)=s_m(x\cdot e+\tau)$. 
	Since $\check u$ is $L$-periodic in each coordinate direction, the same argument at the end of the previous step gives $a:=Le/(2P_m)\in\Z^d$ with $|a|=L/(2P_m)$, and thus $u$ is the corresponding optimal biased stripe on $\TT$. The converse is identical as in the previous step.
	
	\noindent \emph{Step 5: General $J$.} For $J>0$ and $u\in\mathcal A^m(\TT)$, set
	$\ell:=J^{1/3}$ and $u_\ell(y):=u(\ell y)$ on $\mathbb T^d_{L/\ell}$, so that
	$u_\ell\in\mathcal A^m(\mathbb T^d_{L/\ell})$. The perimeter scales as $\ell^{d-1}$,
	and using that $-\Delta v=\ub$, the nonlocal term scales as $\ell^{d+2}$. Hence,
	\[
	\mathcal E^m_J(u;\TT)=\ell^{d-1}\Bigl(J\,|Du_\ell|(\mathbb T^d_{L/\ell})
	+\ell^3\!\int_{\mathbb T^d_{L/\ell}}|b_\ell|^2\,dy\Bigr)
	=J^{\frac{d+2}{3}}\,\mathcal E^m_1\bigl(u_\ell;\mathbb T^d_{L/\ell}\bigr).
	\]
	Moreover, $A_J=J^{1/3}A_1$ and $P_m(J)=J^{1/3}P_m(1)$. Thus,
	$A_J^2L^d=J^{\frac{d+2}{3}}A_1^2(L/\ell)^d$, and the compatibility condition
	$|a|=L/(2P_m)$ is scale invariant. Therefore, applying the case $J=1$ to $u_\ell$ proves the theorem for every $J>0$ with the same $m_d$.
\end{proof}

Again, the Neumann case readily follows from Theorem \ref{thm:biased}.

\begin{corollary}\label{cor:biasedneumann}
	Let $2\le d\le7$ and let $m_d$ be as in Theorem~\ref{thm:biased}. For every $J>0$, every $L>0$ and every $|m|<m_d$, each $u\in\mathcal A^m(Q_L)$ satisfies
	\[
	\mathcal E^{N,m}_J(u)\ge A^2L^d .
	\]
	Equality is attained if and only if $L/P_m$ is a positive integer. In this case the global minimizers are exactly the functions $u(x)=s_m(x_j+c)$, with $j\in\{1,\dots,d\}$ and $c\in\bigl\{\frac{1+m}{2}P_m,\frac{3+m}{2}P_m\bigr\}$.
\end{corollary}

\begin{proof}
	The proof follows again using reflection and appealing to Theorem \ref{thm:biased}, as in the proof of Corollary \ref{cor:neumann}. We consider $U$ the even reflection of $u$ across the faces of $Q_L$, extended periodically to $\mathbb T^d_{2L}$. The reflections preserve the average, so that $U\in\mathcal A^m(\mathbb T^d_{2L})$, and the proof of \cite[Lemma~6.6]{R} applies verbatim with $u$ replaced by $\ub$, giving $\mathcal E^{N,m}_J(u)=2^{-d}\mathcal E^m_J(U;\mathbb T^d_{2L})$. Hence, the lower bound follows from Theorem~\ref{thm:biased} on $\mathbb T^d_{2L}$. If equality holds, then we have $U(x)=s_m(x\cdot e+\tau)$ for some $e\in\mathbb S^{d-1}$ and $\tau\in\R$. Since $U$ is invariant under the reflections $x_i\mapsto-x_i$, for $i=1,\dots,d$, we have $e=\pm e_j$ for some $j$. Notice that the centers of symmetry of $s_m$ are exactly the midpoints of its layers, namely the points $\frac{1+m}{2}P_m+kP_m$, $k\in\Z$. Hence, we have $U(x)=s_m(x_j+c)$ with $c$ as in the statement, up to translations by multiples of $2P_m$. Since $U$ is also invariant under $x_j\mapsto2L-x_j$, the point $c+L$ is a center of symmetry of $s_m$ as well, and thus $L/P_m\in\N$. Conversely, if $L \in \N P_m$, the functions in the statement belong to $\mathcal A^m(Q_L)$, and their reflections are optimal biased stripes compatible with $\mathbb T^d_{2L}$, attaining equality in Theorem~\ref{thm:biased}.
\end{proof}

\subsection{Proof of Lemma \ref{lem:regularty}}
In this subsection we give a proof of Lemma \ref{lem:regularty} concerning the regularity of global minimizers of the energy $\mathcal E_J^m$ on $\TT$. Its proof combines regularity results for local minimizers \cite[Section 2]{AFM} together with the uniform energy distribution of global minimizers \cite{ACO}.

\begin{proof}[Proof of Lemma \ref{lem:regularty}]
	Throughout the proof we will call a constant \emph{admissible} if it depends only on
	$d$, $J$ and $\overline m$, $C>0$ will denote an admissible constant that may
	change from line to line. For $F\subset\TT$ of finite perimeter we use the convention of writing $u_F:=2\mathbf 1_F-1$. We first show that the bounds are independent of the scale once this is large enough.

	\noindent\textit{Step 1: bounds from \cite{ACO}.}
	The results of \cite{ACO} are stated on a cube with no-flux boundary
	conditions (i.e. Neumann), but their proofs are local, and so they apply to global minimizers of $\mathcal E^m_J$ on $\TT$. Indeed, setting
	$OK(u,b):=J|Du|(\TT)+\int_{\TT}|b|^2$ for $\diver b=u-m$, we have
	\[
	\mathcal E^m_J(u)=\min\{OK(u,b):\ \diver b=u-m\},
	\]
	with the minimum attained exactly at $b=-\nabla v$. Hence, $u$ is a
	global minimizer of $\mathcal E^m_J$ if and only if $(u,-\nabla v)$ is a global
	minimizer of $OK$, which, after the change of variables $x\mapsto x/s$ with
	$s^3=J/2$, is the formulation of \cite{ACO}. Their arguments compare a
	minimizing pair $(u,b)$ with competitors that coincide with it outside a cube $Q$,
	preserve the average $\int_Q u$, and match the normal trace of $b$ on $\partial Q$. On the torus such competitors are admissible and have average $m$, and since on the torus every cube is interior, the cases near the boundary treated in \cite{ACO} do not
	arise. Moreover, their constants depends only on the dimension $d$ and on $m$. A careful inspection of their proof reveals that the actual dependence on $m$ enters through $1/(1-|m|)$ (see the last part of the proof of Lemma 3.1, the lines (4.19), (4.22), and (5.24) in \cite{ACO}). Therefore, since $|m|\le\overline{m}<1$, by \cite[Theorems~1.1 and~1.3, Lemma~3.6]{ACO} there exist
	admissible $L_0,K_0$ such that, for $L\ge L_0$ and every global minimizer $u$,
	denoting by $v_0$ the potential with $\int_{\TT}v_0=0$,
	\begin{equation}\label{eq:ACObounds}
		\|v_0\|_{L^\infty}+\|b\|_{L^\infty}\le K_0,
		\qquad
		|Du|(Q_\ell(x))\le K_0\,\ell^d\quad\mbox{for all } x\in\TT,\ \ell\in[1,L].
	\end{equation}

	\noindent\textit{Step 2: localized volume-fixing field.}
	Since $\diver b=1-m$ on $E$ and $\diver b=-(1+m)$ on
	$\TT\setminus E$, for $x \in \TT$ and $\ell>0$ we get
	\[
	2|E\cap Q_\ell(x)|-(1+m)\ell^d=\int_{Q_\ell(x)}(u-m)\, dy=\int_{\partial Q_\ell(x)}b\cdot\nu \, d\Hd\ge-2dK_0\ell^{d-1},
	\]
	so that $|E\cap Q_\ell(x)|\ge\frac{1+m}4\ell^d$ for every
	$\ell\ge 4dK_0/(1-\overline m)$.
	
	Take now a cut-off function $\chi\in C^\infty_c(Q_2(0))$ with $0\le\chi\le1$ and $\chi=1$ on $Q_1(0)$,
	a standard even mollifier $\vartheta$, and set $\chi_x(y):=\chi((y-x)/\ell)$,
	$\vartheta_\varepsilon(y):=\varepsilon^{-d}\vartheta(y/\varepsilon)$,
	and $X_x:=\chi_x\nabla (\vartheta_\varepsilon*v_0)$. Then we have
	$\nabla (\vartheta_\varepsilon*v_0)=-\vartheta_\varepsilon*b$, and $D^2 (\vartheta_\varepsilon*v_0)=-D\vartheta_\varepsilon*b$. Therefore by \eqref{eq:ACObounds} we get
	\begin{equation}\label{eq:Xbounds}
		\|X_x\|_{L^\infty}\le K_0,\qquad
		\|DX_x\|_{L^\infty}\le C K_0\big(\ell^{-1}+\varepsilon^{-1}\big),\qquad
		\operatorname{spt}X_x\subset Q_{2\ell}(x).
	\end{equation}
	Since $\Delta (\vartheta_\varepsilon*v_0)=-\vartheta_\varepsilon*\ub$, it holds
	\[
	-\int_E\diver X_x
	=\int_{\TT}\chi_x\mathbf 1_E\,(u-m)
	+\int_{\TT}(u-m)\,\big(\vartheta_\varepsilon*(\chi_x\mathbf 1_E)-\chi_x\mathbf 1_E\big)
	-\int_E\nabla\chi_x\cdot\nabla (\vartheta_\varepsilon*v_0) .
	\]
	The first term in the right hand side is at least $(1-m)|E\cap Q_\ell(x)|\ge\frac{1-m^2}4\ell^d$. The
	second is bounded by $2\varepsilon\,|D(\chi_x\mathbf 1_E)|(\TT)\le C\varepsilon(K_0+1)\ell^d$ by
	\eqref{eq:ACObounds}, while the third is bounded by $CK_0\ell^{d-1}$. Choosing first
	$\ell$ and then $\varepsilon$ admissible, we obtain
	\begin{equation}\label{eq:volfix}
		\Big|\int_E\diver X_x\Big|=\Big|\int_{\partial^*E}X_x\cdot\nu_E\,d\Hd\Big|\ge\frac{1-m^2}{8}\,\ell^d
		\qquad\mbox{for every } x\in\TT .
	\end{equation}
	From now on $\ell$ and $\varepsilon$ are fixed, so all the bounds in
	\eqref{eq:Xbounds} are admissible.

	\begin{figure}[h]
		\centering
		\begin{tabular}{cc}
			\includegraphics[width=.42\textwidth]{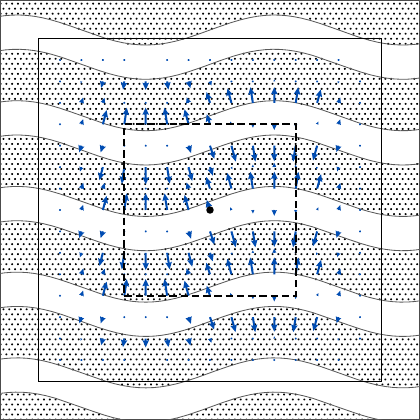} & \includegraphics[width=.42\textwidth]{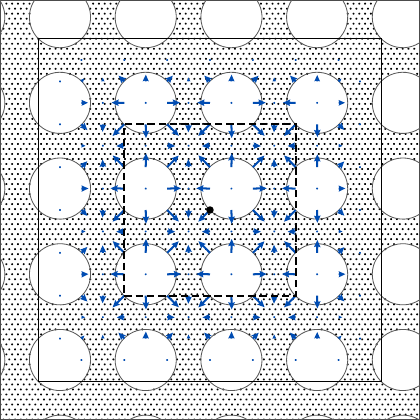}\\
			(a) & (b)
		\end{tabular}
		\caption{The volume-fixing field $X_x$ of Step~2 for $m=1/5$ and two configurations: (a) perturbed biased stripes, (b) droplets of the negative phase. The set $E$ is dotted, the point in the center is $x$, and the dashed and solid squares are $Q_\ell(x)$ and $Q_{2\ell}(x)$, respectively. In $Q_\ell(x)$ the field equals $-\vartheta_\varepsilon*b$, and across $\partial E$ it points into $E$, so that its flux through $\partial E$ has a sign, as quantified in \eqref{eq:volfix}.}
		\label{fig:volfix}
	\end{figure}

	\noindent\textit{Step 3: Euler--Lagrange equation.}
	We now extend the nonlocal Coulomb term to sets of any volume by consider the solution of the problem
	$-\Delta v_F=u_F-\fint_{\TT}u_F$. For $X\in C^1(\TT;\R^d)$ and
	$\Phi_t:=\mathrm{id}+tX$, the first variation of the perimeter
	\cite[Theorem~17.5]{Mag} and the identity
	$\frac{d}{dt}\big|_{t=0}\int_{\TT}u_{\Phi_t(E)}\varphi=2\int_{\partial^*E}\varphi\,X\cdot\nu_E\,d\Hd$ for every $\varphi \in C^1(\TT)$, in particular for $\varphi=v_0$ together with the fact that $\int_{\TT}v_0=0$, give
	\[
	\frac{d}{dt}\Big|_{t=0}\mathcal E^m_J\big(u_{\Phi_t(E)}\big)
	=2J\int_{\partial^*E}\diver_\Gamma X\,d\Hd+4\int_{\partial^*E}v_0\,X\cdot\nu_E\,d\Hd .
	\]
	Since $u$ minimizes under the volume constraint, arguing as in
	\cite[Theorem~17.20]{Mag} there exists $\mu\in\R$ such that
	\begin{equation}\label{eq:ELweak}
		2J\int_{\partial^*E}\diver_\Gamma X\,d\Hd+4\int_{\partial^*E}v_0\,X\cdot\nu_E\,d\Hd
		=\mu\int_{\partial^*E}X\cdot\nu_E\,d\Hd
		\qquad\forall\,X\in C^1(\TT;\R^d).
	\end{equation}
	The formulation above is the weak form of the Euler--Lagrange equation obtained in \cite{CS,Mur10,ST}.
	Testing \eqref{eq:ELweak} with $X=X_x$ and using \eqref{eq:ACObounds},
	\eqref{eq:Xbounds} and \eqref{eq:volfix}, we estimate
	\[
		|\mu|\,\frac{1-m^2}8\ell^d \leq
		|\mu|\left| \int_E \diver X_x \right| \leq
		2J P(E;Q_{2\ell}(x)) CK_0(\ell^{-1}+\varepsilon^{-1})+4K_0^2 P(E;Q_{2\ell}(x)) \leq C\ell^d.
	\]
	Hence $|\mu|\le C$. Setting $v:=v_0-\mu/4$, we have $\|v\|_{L^\infty}+\|b\|_{L^\infty}\le C$, and \eqref{eq:ELweak} holds with $v$ in place of $v_0$ and right-hand side equal to $0$.

	\noindent\textit{Step 4: uniform $\Lambda$-minimality.}
	We now claim that there are admissible $\Lambda>0$ and $r_0\in(0,1]$ such that
	\begin{equation}\label{eq:Lambdamin}
		P(E;\TT)\le P(F;\TT)+\Lambda|E\triangle F|
		\qquad\mbox{whenever } E\triangle F\subset\subset B_r(x),\ r\le r_0 .
	\end{equation}
	We essentially follow the scheme in \cite{AFM}. However, to obtain constants independent of $L$ we replace the penalization by the explicit volume-fixing field $X_x$, and the global Lipschitz bound on the nonlocal term, which is not uniform in $L$, by an expansion around $v_0$.
	
	We may assume $P(F;B_r(x))\le P(E;B_r(x))$. Set
	$\delta:=|F|-|E|$, so $|\delta|\le|E\triangle F|\le|B_{r_0}|$, and consider
	$g(t):=|\Phi_t(F)|$ with $\Phi_t:=\mathrm{id}+tX_x$. Then we have
	$g'(0)=\int_F\diver X_x$. Notice that it differs from $\int_E\diver X_x$ by at most
	$d\|DX_x\|_{L^\infty}|E\triangle F|$. 
	On the other hand, for every $|t|\le(2\|DX_x\|_{L^\infty})^{-1}$, since $\det D\Phi_t>0$ and so the map $\Phi_t$ is a diffeomorphism, we estimate
	\[
	|g''(t)|\le C \|DX_x\|_{L^\infty}^2\,
	|F\cap Q_{2\ell}(x)|
	\le C \|DX_x\|_{L^\infty}^2\,(2\ell)^d
	\le C\ell^d ,
	\]
	where in the last step we used \eqref{eq:Xbounds} and the fact that $\ell$ and $\varepsilon$ are fixed admissible constants.
	By \eqref{eq:volfix} and the estimates on $g'(0)$ and $g''(t)$, we can thus pick $r_0>0$ small and admissible with the property that there is $t$ with $|t|\le C|\delta|\ell^{-d}$ and $|\Phi_t(F)|=|E|$. 
	Set $G:=\Phi_t(F)$, so that $u_G\in\mathcal A^m(\TT)$ and
	$E\triangle G\subset Q_{2\ell}(x)$. Using the fact that $\mathrm{Lip}(\Phi_t)\le1+C|t|$ and
	$P(F;Q_{2\ell}(x))\le P(E;Q_{2\ell}(x))\le C\ell^d$, we estimate
	\[
	P(G;\TT)\le P(F;\TT)+C|\delta|,
	\qquad
	|E\triangle G|\le|E\triangle F|+C|t|\,\|X_x\|_{L^\infty}P(F;Q_{2\ell}(x))\le C|E\triangle F|.
	\]
	For the Coulomb term, consider the difference $u_G-u$, it has zero average, is supported in $Q_{2\ell}(x)$ and satisfies $\|u_G-u\|_{L^2}^2=4|E\triangle G|$. With
	$-\Delta w_G=u_G-u$ and using the Poincar\'e inequality on $Q_{2\ell}(x)$, we estimate
	\begin{align*}
	\int_{\TT}|\nabla v_G|^2-\int_{\TT}|\nabla v|^2
	&=2\int_{\TT}v_0(u_G-u)+\int_{Q_{2\ell}(x)}(u_G-u)(w_G-\textstyle\fint_{Q_{2\ell}(x)}w_G) \\
	&\le 4K_0|E\triangle G|+C\ell^2\|u_G-u\|_{L^2}^2\le C|E\triangle F| .
	\end{align*}
	Combining the inequalities above with $\mathcal E^m_J(u)\le \mathcal E^m_J(u_G)$, we conclude \eqref{eq:Lambdamin}.

	\noindent\textit{Step 5: uniform $C^{1,\gamma}$ regularity.}
	By \eqref{eq:Lambdamin}, $E$ is a $(\Lambda,r_0)$-minimizer of the perimeter
	with admissible $\Lambda$ and $r_0$. Since $d\le7$, its singular set is empty, so
	(for the normalized representative) $\Gamma=\partial E=\partial^*E$ is a
	$C^{1,\gamma}$ hypersurface with $\gamma<1/2$ \cite[Theorem 26.3 and Theorem 28.1(i)]{Mag}. 
	In particular, we claim that there exist admissible $r_1\in(0,r_0]$ and $C_1>0$ such
	that, for every $x\in\Gamma$, in coordinates with $x=0$ and $\nu_E(x)=e_d$, we can write
	\begin{equation}\label{eq:graph}
		E\cap\mathbf C_{r_1}=\{y_d<\psi(y')\}\cap\mathbf C_{r_1},\quad
		\psi(0)=0,\ \nabla\psi(0)=0,\quad
		\|\nabla\psi\|_{L^\infty}\le\tfrac1{10},\quad
		\|\psi\|_{C^{1,\gamma}(B'_{r_1})}\le C_1,
	\end{equation}
	Using an $\varepsilon$-regularity argument as in \cite[Theorem 26.3]{Mag}, it suffices to find an admissible small $r_1 \leq r_0$ such that the excess satisfies $\mathbf e(E,x,r_1)<\varepsilon_0(d,\gamma)$ for every
	$x\in\Gamma$. Assume by contradiction that there are $L_k\ge L_*$, global minimizers $u_k$, and points $x_k=0\in\partial E_k$ with $\mathbf e(E_k,0,1/k)\ge\varepsilon_0$.
	By compactness of $(\Lambda,r_0)$-minimizers \cite[Chapter~21]{Mag}, up to a
	subsequence, we have that $E_k\to E_\infty$ in $L^1(B_{r_0})$, where $E_\infty$ is a
	$(\Lambda,r_0)$-minimizer in $B_{r_0}$, and $0\in\partial E_\infty$ by
	Hausdorff convergence of the boundaries. Since $d\le7$, we have that $0$ is a regular point of $\partial E_\infty$, thus $\mathbf e(E_\infty,0,s)<\varepsilon_0/2$ for some
	small $s>0$, which we choose with $\Hd(\partial E_\infty\cap\partial B_s)=0$. By the convergence of $D \mathbf 1_{E_k}$ and $|D \mathbf 1_{E_k}|$ to $D\mathbf 1_{E_\infty}$ and $|D\mathbf 1_{E_\infty}|$ (see \cite[Chapter~21]{Mag}), we get
	$\mathbf e(E_k,0,s)<\varepsilon_0$ for $k$ large. By the $\varepsilon$-regularity theorem \cite[Theorem~26.3]{Mag} applied at scale $s$, for $k$ large $\partial E_k\cap B_{s/2}$ is the graph of a function whose $C^{1,\gamma}$ norm is bounded independently of $k$. Hence $\mathbf e(E_k,0,r)\le Cr^{2\gamma}$ for $r\le s/4$, with $C$ independent of $k$, which contradicts $\mathbf e(E_k,0,1/k)\ge\varepsilon_0$ for $k$ large.

	\noindent\textit{Step 6: Euler--Lagrange equation and $C^{3,\alpha}$ bounds.}
	Using that $\Delta v=-(u-m)$, \eqref{eq:ACObounds}, and Step 3, by interior $W^{2,p}$
	estimates we infer that $\|v\|_{C^{1,\gamma}(B_1(x))}\le C$ for every $x\in\TT$ and
	$\gamma<1$. The weak equation of Step 3 hence gives $JH+2v=0$ on $\Gamma$, which in
	the coordinates of \eqref{eq:graph} is an elliptic equation for $\psi$: 
	\[
		\diver'\left( \frac{\nabla \psi}{\sqrt{1+|\nabla \psi|^2}} \right)= \frac{2}{J} v(y',\psi(y')), \qquad y' \in B'_{r_1}.
	\]
	The bootstrap argument of \cite{AFM}, based on
	Schauder estimates, then yields $\|\psi\|_{C^{3,\alpha}(B'_{r_1/4})}\le C$ for
	every $\alpha<1$, since its constants depend only on
	$\|\psi\|_{C^{1,\gamma}(B'_{r_1})}$ and $\|v\|_{C^{1,\gamma}(B_{r_1}(x))}$ for some fixed $\gamma<1/2$, which are admissible. Hence, $\Gamma$ is a $C^{3,\alpha}$ hypersurface for every $\alpha<1$, and $\|\II\|_{L^\infty}+\|\nabla^\Gamma\II\|_{L^\infty}\le C$.

	\noindent\textit{Step 7: bound on $Db$.}
	Let $x\in\Gamma$. As in the proof of Lemma~\ref{lem:reg}, $\partial_kv$ solves
	$-\Delta(\partial_kv)=\diver(u\,e_k)$ in $B_{r_1/4}(x)$, where $u$ is constant
	on each side of the interface $\Gamma\cap B_{r_1/4}(x)$, whose $C^{3,\alpha}$
	norm is admissible by \eqref{eq:graph}. Therefore, the estimate in
	\cite[Theorem~1.1]{LiNirenberg}, after rescaling $B_{r_1/4}(x)$ to the unit
	ball, gives
	\[
	\|\partial_kv\|_{C^{1,\alpha'}(\overline{E}\cap B_{r_1/8}(x))}
	+\|\partial_kv\|_{C^{1,\alpha'}(\overline{E^c}\cap B_{r_1/8}(x))}
	\le C\big(\|\partial_kv\|_{L^\infty(B_{r_1/4}(x))}+1\big)\le C .
	\]
	If instead $\mathrm{dist}(y,\Gamma)\ge r_1/8$, then $\partial_kv$ is harmonic
	in $B_{r_1/8}(y)$ and $|D\partial_kv(y)|\le Cr_1^{-1}\|b\|_{L^\infty}\le C$.
	Hence we conclude that $\|Db\|_{L^\infty}\le C$.

	\noindent\textit{Step 8: reach and inradius.}
	Let $K$ be an admissible constant bounding all the quantities above in \eqref{eq:graph} for every $x\in\Gamma$, and also
	$\|D^2\psi\|_{L^\infty(B'_{r_1/4})} \leq K$ for every $x\in\Gamma$.
	Set $\rho:=\min\{1/K,\,r_1/16\}$. Let $z \in \TT$ such that $\tau:=\mathrm{dist}(z,\Gamma)<\rho$,
	and let $x,y\in\Gamma$ be nearest points to $z$. Then $(z-x)\parallel\nu_E(x)$,
	and, using the coordinates \eqref{eq:graph} at $x$ (and replacing $\psi$ by
	$-\psi$ if needed), $z=(0,\tau)$. Since $|y-x|\le2\tau<r_1/8$, we have that $y=(y',\psi(y'))$ with
	$|y'|\le \tau$ and $|y'|^2+(\psi(y')-\tau)^2=\tau^2$. Using that
	$|\psi(y')|\le|y'|/10<\tau$, this forces
	\[
	\frac{|y'|^2}{2\tau}\le \tau-\sqrt{\tau^2-|y'|^2}=\psi(y')\le\frac K2|y'|^2 .
	\]
	Since $\tau<1/K$, we get $y'=0$, that is, $y=x$. Hence, every point at distance
	less than $\rho$ from $\Gamma$ has a unique nearest point, that is, the reach
	of $\Gamma$ (and of its periodic lift) is at least $\rho$. 
	
	Finally, observe that for a ball $B_R(x)$ contained in the
	periodic lift of $E$ by the divergence theorem we have
	\[
	(1-\overline{m})|B_R|\le\int_{B_R(x)}(u-m)\,dy=\int_{B_R(x)}\diver b\,dy
	=\int_{\partial B_R(x)}b\cdot\nu\,d\Hd\le K\,|\partial B_R|=\frac{dK}{R}\,|B_R| .
	\]
	Thus, no ball of radius larger than $R:=dK/(1-\overline{m})$ is contained in the periodic lift of $E$. This concludes the proof taking $L_*:=\max\{L_0,4\ell\}$.
\end{proof}

\subsection{Proof of Proposition \ref{prop:absorbtion}}
In this subsection we give the proof of Proposition \ref{prop:absorbtion}. Before proving it, we need the following result asserting that we can bound the integral of the curvature with the squared $L^2$ norm of the second fundamental form and its derivative. The idea of its proof is the following. The set where the curvature is not small has a cost which is linear in $\int_\Gamma|\II|^2$. Away from it, the phase $E$ is a union of thin slabs bounded by two almost flat faces. We then use a diffeomorphism to collapse each slab onto its middle surface: along this deformation the total mean curvature changes only by quadratic terms, and at the end the contributions of the two faces of each slab cancel, since they have opposite orientations.

\begin{lemma}\label{lem: curv}
	Let $d \geq 2$ and let $E$ be a set on the torus $\TT$ with $C^3$ boundary $\Gamma=\partial E=\partial^* E$. Assume that
	\[
	 \Vert \II \Vert_{L^\infty(\Gamma)}+\Vert \nabla^\Gamma \II \Vert_{L^\infty(\Gamma)} \leq M,
	\]
	that the periodic lift of $\Gamma$ has two-sided reach of at least $\rho>0$ and that no ball of radius greater than $R>0$ is contained in $E$. Then,
	\begin{equation}\label{eq:curv}
		\left| \int_\Gamma H(x) \, d\Hd(x) \right| \leq C(d,\rho,R,M) \int_\Gamma \left( |\II|^2+|\nabla^\Gamma \II|^2 \right) \, d\Hd.
	\end{equation}
\end{lemma}

\begin{proof}
	Throughout the proof, $\nu=\nu_E$ is the outer normal, $C,c>0$ denote constants depending only on $d,\rho,R,M$, whose value may change from line to line. We also set
	\[
	\mathcal K:=\int_\Gamma\bigl(|\II|^2+|\nabla^\Gamma\II|^2\bigr)\,d\Hd .
	\]
	Recall that $|H|\le\sqrt{d-1}\,|\II|$ and $\bigl|H^2-|\II|^2\bigr|\le(d-1)|\II|^2$, with $H^2=|\II|^2$ if $d=2$.

	\noindent\textit{Step 0: reductions and choice of the parameters.}
	Both sides of equation \eqref{eq:curv} are continuous with respect to $C^3$ convergence of $\Gamma$, and the assumptions are stable under such approximations, up to replacing $\rho,R,M$ by $\rho/2,2R,2M$. Hence we may assume that $\Gamma$ is smooth. We fix a dimensional constant $\theta_0\in(0,1/100]$ small enough for the smallness conditions below to hold, and then we take
	\[
	S:=\frac{32(R+\rho+1)}{\theta_0},\qquad \varepsilon:=\frac{\theta_0}{100\,S}.
	\]
	In particular, $16R\le S\theta_0/2$ and $\varepsilon R\le\theta_0^2/3200$.
	
	We may also assume $L\ge1000S$. Otherwise, it is enough to take $k_0\in\N$ with $k_0L\ge1000S$ and periodically repeat the set $E$ in $\mathbb T^d_{k_0L}$. This leaves the assumptions unchanged, since they are either local or formulated on the periodic lift of $E$, and both sides of \eqref{eq:curv} are simply multiplied by $k_0^d$. Then every ball of radius $100S$ or less in $\TT$ is isometric to a Euclidean ball.
	
	\emph{Area density.} Let $r_0:=\frac12\min\{\rho,1/M\}$. Using the two-sided reach assumption, we infer that the map $(y,t)\mapsto y+t\nu(y)$ is injective on the tubular neighborhood $\Gamma\times(-r_0,r_0)$. Moreover, by the choice of $r_0$, the Jacobian given by $\prod_{j}(1+t\kappa_j(y))$ is bounded away from zero by $2^{1-d}$, where $\kappa_j$ are the principal curvatures of $\Gamma$. Since  $(\Gamma\cap B_a(x))\times(-r_0,r_0)$ is contained in $B_{a+r_0}(x)$, we estimate $2^{2-d}r_0\,\Hd(\Gamma\cap B_a(x))\le|B_{a+r_0}(x)|$. For every $x \in \TT$ we thus have
	\begin{equation}\label{eq:areadens}
		\Hd\bigl(\Gamma\cap B_a(x)\bigr)\le C\,a^d\qquad\text{for every }r_0\le a\le100S .
	\end{equation}
	
	\emph{Sheets.} We also recall the following fact. Let $x\in\Gamma$ and $r,q>0$ with $16q r\le\theta_0$, and assume that $|\II|\leq q$ on $\Gamma\cap B_{4r}(x)$.
	In coordinates with $x=0$ and $\nu(x)=e_d$, there is a relatively open set
	$U\subset\Gamma$ containing $x$, which we call the \emph{sheet} of $x$ of radius $2r$,
	that is the graph $\{(y',\psi(y')):|y'|<2r\}$ of a $C^3$ function $\psi$ with
	\begin{equation}\label{eq:sheet}
		\psi(0)=0,\quad \nabla\psi(0)=0,\quad |\nabla\psi|\le4q r,\quad
		|D^2\psi|\le2q,\quad |\nu-e_d|\le3q r\ \text{ on }U .
	\end{equation}
	Indeed, the orthogonal projection on the hyperplane $e_d^\perp$ restricted to $\Gamma$ is a local diffeomorphism at the points where $\nu\cdot e_d>0$. Using the backwards projection, we lift the radial segments of $\{|y'|<2r\}$. As long as a lift stays in $B_{4r}(x)$, the normal moves at most by $q$ times its length along it. Hence $\nu\cdot e_d$ stays close to $1$ and the lift of a segment of length at most $2r$ has length at most $3r$. In particular, it is contained in $B_{3r}(x)$. By a continuity argument, all lifts exist, have length at most $3r$, are contained in $B_{3r}(x)$, and satisfy $|\nu-e_d|\le3q r$. Their endpoints form the graph of a function $\psi$ over $\{|y'|<2r\}$. The bounds on $\psi$ follow from those on $\nu$ and $\II$, in particular $|\psi(y')|\leq q|y'|^2$.

	\noindent\textit{Step 1: the high curvature set.}
	Let $Z:=\{x\in\Gamma:\ |\II(x)|\ge\varepsilon\}$ and $r_*:=\varepsilon/(16M)$. Let $\mathcal P=\{\bar x_1,\dots,\bar x_N\}\subset Z$ be a family of points with $|\bar x_i-\bar x_j|\ge6r_*$ for $i\neq j$, with $N=0$ if $Z=\emptyset$, such that $Z\subset\bigcup_jB_{6r_*}(\bar x_j)$. Using \eqref{eq:sheet} with $q=M$ and $r=r_*$, we infer that the sheet $U_j$ associated to $\bar x_j$ of radius $2r_*$ is contained in $B_{3r_*}(\bar x_j)$, has area at least $\Hd(B'_{2r_*})$, and each of its points has geodesic distance on $\Gamma$ of at most $3r_*$ from $\bar x_j$. Since $\bigl|\nabla^\Gamma|\II|\bigr|\le|\nabla^\Gamma\II|\le M$, we infer $|\II|\ge\varepsilon-3Mr_*\ge\varepsilon/2$ on $U_j$. Using the fact that the sheets $U_j$ are pairwise disjoint, we estimate
	\begin{equation}\label{eq:Nbound}
		N\,\Hd(B'_{2r_*})\,\frac{\varepsilon^2}{4}\le\int_\Gamma|\II|^2\,d\Hd\le\mathcal K,\qquad\text{that is,}\qquad N\le C\mathcal K .
	\end{equation}
	Set $\delta(x):=\mathrm{dist}(x,\mathcal P)$ for $x\in\TT$, with the convention  $\delta\equiv+\infty$ if $N=0$. By \eqref{eq:areadens} and \eqref{eq:Nbound} we have
	\begin{equation}\label{eq:badarea}
		\Hd\bigl(\Gamma\cap\{\delta\le80S\}\bigr)\le\sum_{j=1}^N\Hd\bigl(\Gamma\cap B_{80S}(\bar x_j)\bigr)\le CN\le C\mathcal K .
	\end{equation}

	\noindent\textit{Step 2: thin slabs away from $Z$.}
	Fix now $y_0\in\Gamma$ with $\delta(y_0)\ge40S$. We may assume $y_0=0$ and $\nu(y_0)=e_d$. Since $Z\subset\{\delta<6r_*\}$, we have $|\II|<\varepsilon$ on $\Gamma\cap B_{20S}(y_0)$. Hence, by \eqref{eq:sheet} with $q=\varepsilon$ and $r=4S$, every point $x\in\Gamma\cap B_{16R}(y_0)$ has a sheet $U_x$ of radius $8S$, which is a graph over $x+T_x\Gamma$ of a function $\psi_x$ such that $|\nabla\psi_x|\le16 \varepsilon S \le \theta_0/2$, $|D^2\psi_x|\le2\varepsilon$ and $|\psi_x(y')|\le\varepsilon|y'|^2$, and $|\nu-\nu(x)|\le12 \varepsilon S \le \theta_0/4$ on $U_x$.
	
	\emph{(a) Alignment.} We now claim that $\min |\nu(x)\mp e_d|\le\theta_0$ for every $x\in\Gamma\cap B_{16R}(y_0)$. 
	Assume that this is false. That is, for some $x \in \Gamma\cap B_{16R}(y_0)$ we have $|\nu(x)\cdot e_d|\le1-\theta_0^2/2$, so the projection of $e_d$ onto $T_x\Gamma$ has length at least $\theta_0/2$, and we can find at least a unit vector $w\in T_x\Gamma$ with $w\cdot e_d\ge\theta_0/2$. Consider the curve $\gamma(\tau):=x+\tau w+\psi_x(\tau w)\,\nu(x)\in U_x$ for $|\tau|\le4S$. Then its horizontal component $\gamma(\tau)'$ satisfies 
	\[
	|\gamma(\tau)'|\le16R+4S+16\varepsilon S^2\le5S<8S,
	\] 
	thus the function $\varphi(\tau):=\gamma(\tau)_d-\psi_{y_0}(\gamma(\tau)')$ is well defined. Since $\gamma(\tau)_d=x_d+\tau\,(w\cdot e_d)+\psi_x(\tau w)\,(\nu(x)\cdot e_d)$, at $\tau=4S$ and $\tau=-4S$ we get
	\[
	\varphi(4S)\ge-16R+2S\theta_0-16\varepsilon S^2-25\varepsilon S^2>0, \quad \varphi(-4S)\le-\left(-16R+2S\theta_0-16\varepsilon S^2-25\varepsilon S^2 \right)<0,
	\]
	by the choice of $S$ and $\varepsilon$. Hence, $\varphi$ vanishes at some $\tau^\sharp$. Set $y^\sharp:=\gamma(\tau^\sharp)\in U_x\cap U_{y_0}$. Since $U_x$ and $U_{y_0}$ are open subsets of the embedded hypersurface $\Gamma$, we get
	\[
		|\nu(x)-\nu(y_0)|\le|\nu(x)-\nu(y^\sharp)|+|\nu(y^\sharp)-\nu(y_0)|\le \theta_0/4+\theta_0/4 = \theta_0/2,
	\]
	which is a contradiction.
	
	Therefore, each sheet $U_x$ with $x\in\Gamma\cap B_{16R}(y_0)$ is, over $\{|y'|<4S\}$, the graph of a function over $e_d^\perp$ with gradient bounded by $2\theta_0$ and Hessian bounded by $4\varepsilon$, and two such graphs either coincide or are disjoint. Thus, in the cylinder $\mathbf C_{8R}\subset B_{16R}(y_0)$, we have that the set $\Gamma\cap\mathbf C_{8R}$ is the intersection of $\mathbf C_{8R}$ with the union of finitely many ordered graphs $\psi_1<\psi_2<\dots<\psi_\ell$ over $\{|y'|<8R\}$, with $|\nabla\psi_i|\le2\theta_0$ and $|D^2\psi_i|\le4\varepsilon$. The finiteness comes from \eqref{eq:areadens}. Moreover, let $i\in\{1,\dots,\ell\}$ and let $\xi\in\R^d$ be such that $|\psi_i(y')-\xi_d|\le16R$ for every $|y'|<8R$. Then the map $y'\mapsto\frac12|\xi-(y',\psi_i(y'))|^2$ is strictly convex on $\{|y'|<8R\}$, since its Hessian satisfies
	\begin{equation}\label{eq:convex}
		\Id+\nabla\psi_i\otimes\nabla\psi_i+(\psi_i(y')-\xi_d)D^2\psi_i\ \ge\
		\bigl(1-64R\varepsilon\bigr)\Id\ \ge\ \tfrac12\Id .
	\end{equation}
	In particular, it has at most one critical point, and the graph of $\psi_i$ contains
	at most one point closest to $\xi$ among those lying over $\{|y'|<8R\}$.
	
	\emph{(b) The opposite face.} Let $\psi_k$ with $k \in \{1,\dots,\ell\}$ be the graph containing $y_0$, consider the inward ray $x(\tau):=y_0-\tau e_d$, and let $\tau^*:=\sup\{\tau\ge0:\ \mathrm{dist}(x(\tau),\Gamma)=\tau\}$. For $\tau<\tau^*$, the open ball $B_\tau(x(\tau))$ doesn't meet $\Gamma$ and contains points of $E$ close to $y_0$, hence it is contained in $E$. Thus, $\tau^*\le R$ by assumption. Set $x^*:=x(\tau^*)$. We claim that $x^*$ has at least another nearest point $y_1\in\Gamma$ different from $y_0$. Assume this is false. Let $\tau_n\downarrow\tau^*$ and let $y_n$ be nearest points of $x(\tau_n)$, so that $x(\tau_n)=y_n-t_n\nu(y_n)$ with $t_n=\mathrm{dist}(x(\tau_n),\Gamma)<\tau_n$. By compactness and uniqueness we get $y_n\to y_0$ and $t_n\to\tau^*$. Since $\tau^*|\II|\le R\varepsilon<1$, the map $(y,t)\mapsto y-t\nu(y)$ is a local diffeomorphism near $(y_0,\tau^*)$. Thus, by injectivity we infer $(y_n,t_n)=(y_0,\tau_n)$ for $n$ large, which is a contradiction since $t_n<\tau_n$. Clearly we have $|y_1-y_0|\le2\tau^*\le2R$, so that $y_1\in\mathbf C_{8R}$. Since $x^*_d=-\tau^*\in[-R,0]$ and $|\psi_k|\le16\theta_0R$ on $\{|y'|<8R\}$, we have $|\psi_k(y')-x^*_d|\le2R$ for every $|y'|<8R$. We can thus use \eqref{eq:convex} to infer that $y_0$ is the only nearest point of $x^*$ on the graph of $\psi_k$. This implies that $y_1$ must lie on a different graph. The relatively open segment between $y_0$ and $y_1$ is a chord of $B_{\tau^*}(x^*)$, hence its intersection with $\Gamma$ is empty. By the ordering of the graphs, we have that $y_1$ lies on the graph of $\psi_{k-1}$, the region between the graphs of $\psi_{k-1}$ and $\psi_k$ over $\{|y'|<8R\}$ contains no point of $\Gamma$, and it is contained in $E$. We call
	\[
	F_1:=\operatorname{graph}\psi_k,\qquad F_0:=\operatorname{graph}\psi_{k-1}
	\]
	the two \emph{faces} of the "$E$-slab" at $y_0$. Since $|y_1-y_0|\le2R$ and the slopes are at most $2\theta_0$, we have $0<\psi_k-\psi_{k-1}\le3R$ on $\{|y'|<8R\}$. Moreover, $\nu$ is within $\theta_0$ of $e_d$ on $F_1$ and of $-e_d$ on $F_0$, since $E$ lies between them.
	
	\emph{(c) Nearest points.} Let $\xi$ be a point in the slab with $|\xi'|<4R$. Every $y\in\Gamma$ with $|y-\xi|\le4R$ lies in $\mathbf C_{8R}$, hence on one of the graphs. Moreover, if $y$ lies on a graph other than $\psi_{k-1},\psi_k$, then the segment $[\xi,y]$ meets $F_0$ or $F_1$ at a point strictly closer to $\xi$ than $y$. That is, all nearest points to $\xi$ on $\Gamma$ lie on $F_0\cup F_1$. Since $|\psi_k|\le16\theta_0R$ and $0<\psi_k-\psi_{k-1}\le3R$ on $\{|y'|<8R\}$, both faces and $\xi_d$ take values in $[-4R,R]$, so that $|\psi_i(y')-\xi_d|\le5R$ for $i\in\{k-1,k\}$ and every $|y'|<8R$. Using \eqref{eq:convex} again, we infer that each face $F_i$ contains exactly one point $\pi_i(\xi)$ closest to $\xi$. Hence the nearest points to $\xi$ on $\Gamma$ are among $\pi_0(\xi),\pi_1(\xi)$, and $d_i(\xi):=|\xi-\pi_i(\xi)|\le4R$.

	\noindent\textit{Step 3: the middle surface.}
	Consider now the "good" part of $E$ as $E_g:=E\cap\{\delta>50S\}$. Every point $\xi\in E_g$ has a nearest point $y_0\in\Gamma$ with $|\xi-y_0|\le R$, so that $\delta(y_0)\ge40S$, and $\xi$ lies on the inward normal segment of $y_0$. Thus, we can apply Step 2 at $y_0$, getting that $\xi$ lies in the corresponding slab, with faces $F_0,F_1$, maps $\pi_0,\pi_1$ and distances $d_0,d_1$ as in (c). We remark that these objects do not depend on the choice of $y_0$. We now define the middle surface
	\[
	\mathcal S:=\bigl\{\xi\in E_g:\ d_0(\xi)=d_1(\xi)\bigr\},
	\]
	that is, the set of points of $E_g$ with two nearest points on $\Gamma$. Since every $\xi$ in the slab has a unique closest point $\pi_i(\xi)$ on $F_i$ and
	$d_i(\xi)|\II|\le4R\varepsilon\le\frac12$, the proof of \cite[Lemma~14.16]{GT} shows
	that $d_0,d_1$ are smooth in the slab. Moreover, by \cite[Lemma~14.17]{GT}, in a
	principal coordinate system at $\pi_i(\xi)$, that is, with $e_d=-\nu(\pi_i(\xi))$ the
	inner normal and $e_1,\dots,e_{d-1}$ principal directions of $F_i$, we have
	\[
	D^2d_i(\xi)=\operatorname{diag}\Bigl(-\frac{\kappa_1}{1-\kappa_1d_i(\xi)},\dots,
	-\frac{\kappa_{d-1}}{1-\kappa_{d-1}d_i(\xi)},\,0\Bigr),
	\]
	where $\kappa_1,\dots,\kappa_{d-1}$ are the principal curvatures of $F_i$ at
	$\pi_i(\xi)$, that is, eigenvalues of $\II(\pi_i(\xi))$. Differentiating once more we also obtain
	\[
	|D^2d_i(\xi)|\le2|\II(\pi_i(\xi))|,\qquad |D^3d_i(\xi)|\le C\bigl(|\nabla^\Gamma\II|+|\II|^2\bigr)(\pi_i(\xi)).
	\]
	Moreover, $\nabla d_i(\xi)=-\nu(\pi_i(\xi))$, so that $\nabla(d_0-d_1)=\nu(\pi_1(\xi))-\nu(\pi_0(\xi))$ is within $2\theta_0$ from $2e_d$. Hence $\mathcal S$ is a smooth hypersurface, is a local graph over $e_d^\perp$, its gradient is bounded by $C\theta_0$, and with unit normal $\nu_{\mathcal S}:=\nabla(d_0-d_1)/|\nabla(d_0-d_1)|$ pointing towards $F_1$. Notice that the definition of $\nu_{\mathcal S}$ is only local and thus without a global orientation. The second fundamental form of a level set is the tangential Hessian divided by the modulus of the gradient. Hence, using the assumption $|\II|\le M$, we estimate
	\begin{align}
		|\mathrm B_{\mathcal S}(\xi)|&\le C\bigl(|\II(\pi_0(\xi))|+|\II(\pi_1(\xi))|\bigr)\le C\varepsilon,\label{eq:BS}\\
		|\nabla^{\mathcal S}\mathrm B_{\mathcal S}(\xi)|&\le C\sum_{i=0,1}\bigl(|\nabla^\Gamma\II|+|\II|\bigr)(\pi_i(\xi)).\label{eq:DBS}
	\end{align}
	The maps $\pi_i:\mathcal S\to F_i$ are injective, since the inward normal ray from
	$y\in F_i$ meets $\mathcal S$ only once.
	Moreover, since $\pi_i(\xi)=\xi-d_i(\xi)\nabla d_i(\xi)$, in the principal coordinate
	system at $\pi_i(\xi)$ we have
	\[
	D\pi_i(\xi)=\Id-\nabla d_i\otimes\nabla d_i-d_iD^2d_i
	=\operatorname{diag}\Bigl(\frac1{1-\kappa_1d_i},\dots,\frac1{1-\kappa_{d-1}d_i},0\Bigr).
	\]
	That is, $D\pi_i(\xi)=(\Id-d_i\II)^{-1}P_i$, where $P_i$ is the orthogonal projection onto the tangent plane $T_{\pi_i(\xi)}\Gamma$. 
	Recalling the bound $|\kappa_j|d_i\le\frac12$, the eigenvalues of $(\Id-d_i\II)^{-1}$ on $T_{\pi_i(\xi)}\Gamma$ lie in the interval $[\frac23,2]$. Moreover, given $v\in T_\xi\mathcal S$ we have
	$|v\cdot\nu(\pi_i(\xi))|\le C\theta_0|v|$, since $\nu_{\mathcal S}(\xi)$ and
	$\pm\nu(\pi_i(\xi))$ are within $C\theta_0$ from $e_d$. Hence combining the two facts we get
	$\frac12|v|\le|D\pi_i(\xi)v|\le2|v|$. Therefore, $\pi_i|_{\mathcal S}$ is a diffeomorphism
	onto its image, whose Jacobian takes values in the interval $[2^{1-d},2^{d-1}]$.
	
	For $\sigma\in\mathcal S$, the segment $\{\sigma+t\nu_{\mathcal S}(\sigma):|t|\le5R\}$ meets each face $F_i$ for $i=0,1$ exactly once and transversally, at a point
	\[
	X_i(\sigma)=\sigma+h_i(\sigma)\,\nu_{\mathcal S}(\sigma),\qquad h_0<0<h_1,\quad |h_i|\le4R,\quad |\nabla h_i|\le C\theta_0,
	\]
	since $\mathcal S$ and the faces $F_i$ are graphs over $e_d^\perp$ with gradients at most $C\theta_0$, while the normal $\nu_{\mathcal S}$ is within $C\theta_0$ from $e_d$. Since $|\nabla h_i|\le C\theta_0$ and $|h_i||\mathrm B_{\mathcal S}|\le CR\varepsilon$, the Jacobians of the maps $X_i$ are bounded above and below from zero. If we replace $\nu_{\mathcal S}$ with $-\nu_{\mathcal S}$, it exchanges only $(h_0,h_1)$ with $(-h_1,-h_0)$, leaving the points $X_0(\sigma),X_1(\sigma)$ unchanged. 

	We now show that the maps $X_i$ are injective. Let $y\in\Gamma$ with $\delta(y)\ge45S$, and consider the $E$-slab at $y$ given by Step 2, in coordinates with $y=0$ and $\nu(y)=e_d$. The function $d_0-d_1$ is negative on $F_0$, positive on $F_1$, and strictly increasing in the direction $e_d$. Hence, in the slab and over $\{|x'|<4R\}$, the set $\{d_0=d_1\}$ is the graph of a single function $\psi_{\mathcal S}$, with $|\nabla\psi_{\mathcal S}|\le C\theta_0$ and $|D^2\psi_{\mathcal S}|\le C\varepsilon$ by \eqref{eq:BS}. Let $\xi$ be a point in the closure of the slab with $|\xi'|<R$. Arguing as for \eqref{eq:convex}, the map $x'\mapsto\frac12|\xi-(x',\psi_{\mathcal S}(x'))|^2$ is strictly convex on $\{|x'|<4R\}$, and its critical points correspond to the points $\sigma$ of the graph such that $\xi-\sigma$ is parallel to $\nu_{\mathcal S}(\sigma)$. Therefore,
	\begin{equation}\label{eq:uniqueproj}
		\text{there is at most one }\sigma\in\mathcal S\text{ in the slab with }|\sigma'|<4R\text{ and }\xi\in\sigma+\R\,\nu_{\mathcal S}(\sigma).
	\end{equation}
	If $y=X_i(\sigma)$ for some $\sigma\in\mathcal S$, then we have that the segment between $\sigma$ and $y$ is contained in $E$ except for its endpoint $y$, so that $\sigma$ lies in the slab at $y$. Hence, by \eqref{eq:uniqueproj} with $\xi=y$, there is at most one such $\sigma$, and since $h_0<0<h_1$ also the index $i$ is unique. That is, $X_0$ and $X_1$ are injective and have disjoint images. Conversely, if $\delta(y)>55S$, such a $\sigma$ exists. Indeed, the distance of $y$ from the graph of $\psi_{\mathcal S}$ is at most $3R$, so it is attained at a point over $\{|x'|\le3R\}$, which belongs to $\mathcal S$ and is a critical point of the map above. We denote this point by $\sigma(y)$, so that $y\in\{X_0(\sigma(y)),X_1(\sigma(y))\}$.

	\noindent\textit{Step 4: normal graphs over $\mathcal S$.}
	Let $U\subset\mathcal S$ be relatively open and let $h\in C^2(U)$ such that $|h|\le5R$ and $|\nabla h|\le1/10$. Then we have that $G_h:=\{\sigma+h(\sigma)\nu_{\mathcal S}(\sigma):\sigma\in U\}$ is a smooth hypersurface whose area element is comparable to that of $\mathcal S$, and its second fundamental form satisfies, at $\sigma+h(\sigma)\nu_{\mathcal S}(\sigma)$,
	\begin{equation}\label{eq:normalgraph}
		|\mathrm B_{G_h}|\le C\bigl(|D^2h|+|\mathrm B_{\mathcal S}|+|\nabla^{\mathcal S}\mathrm B_{\mathcal S}|\bigr),\qquad
		|D^2h|\le C\bigl(|\mathrm B_{G_h}|+|\mathrm B_{\mathcal S}|+|\nabla^{\mathcal S}\mathrm B_{\mathcal S}|\bigr),
	\end{equation}
	where the right-hand sides are evaluated at $\sigma$, and $D^2h$ is the covariant Hessian of $h$ on $\mathcal S$. Indeed, setting $\Psi(\sigma):=\sigma+h(\sigma)\nu_{\mathcal S}(\sigma)$ and $w:=(\Id+h\,\mathrm B_{\mathcal S})^{-1}\nabla h$, for $\tau\in T_\sigma\mathcal S$ we have $d\Psi\,\tau=(\Id+h\,\mathrm B_{\mathcal S})\tau+(\partial_\tau h)\,\nu_{\mathcal S}$, so that the unit normal of $G_h$ at $\Psi(\sigma)$ is given by $(\nu_{\mathcal S}-w)/\sqrt{1+|w|^2}$. Differentiating $d\Psi\,\tau'$ in the direction $\tau$ and taking the scalar product with the normal, for every $\tau,\tau'\in T_\sigma\mathcal S$ we get
	\begin{align*}
		\sqrt{1+|w|^2}\;\mathrm B_{G_h}(d\Psi\,\tau,d\Psi\,\tau')={}&-D^2h(\tau,\tau')+\mathrm B_{\mathcal S}(\tau,\tau')+h\,\mathrm B_{\mathcal S}\tau\cdot\mathrm B_{\mathcal S}\tau'\\
		&+(\partial_\tau h)\,\mathrm B_{\mathcal S}(w,\tau')+(\partial_{\tau'}h)\,\mathrm B_{\mathcal S}(w,\tau)+h\,(\nabla^{\mathcal S}_\tau\mathrm B_{\mathcal S})(\tau',w).
	\end{align*}
	By \eqref{eq:BS} we have $|h||\mathrm B_{\mathcal S}|\le CR\varepsilon\le1/10$, hence $|w|\le2|\nabla h|\le1/5$ and $\frac12|\tau|\le|d\Psi\,\tau|\le2|\tau|$. Thus, $|\mathrm B_{G_h}|$ is comparable to the norm of the bilinear form on the left-hand side, and all the terms on the right-hand side except $D^2h$ are bounded by $C(|\mathrm B_{\mathcal S}|+|\nabla^{\mathcal S}\mathrm B_{\mathcal S}|)$. This gives both inequalities in \eqref{eq:normalgraph}.
	
	Applying \eqref{eq:normalgraph} with $h=h_i$ defined in Step 3, together with \eqref{eq:BS}--\eqref{eq:DBS}, we get $|D^2h_i|\le C\Theta$ on $\mathcal S$, where
	\[
	\Theta(\sigma):=\sum_{i=0,1}\Bigl[\bigl(|\II|+|\nabla^\Gamma\II|\bigr)(\pi_i(\sigma))+|\II|(X_i(\sigma))\Bigr].
	\]
	Every point of $\Gamma$ is the face point of at most one slab, and the maps $\pi_i,X_i$ are injective with Jacobians bounded below from zero. Therefore,
	\begin{equation}\label{eq:qbound}
		\int_{\mathcal S}\Theta^2\,d\Hd\le C\mathcal K,\qquad \Theta\le C .
	\end{equation}

	\begin{figure}[h]
		\centering
		\includegraphics[width=.7\textwidth]{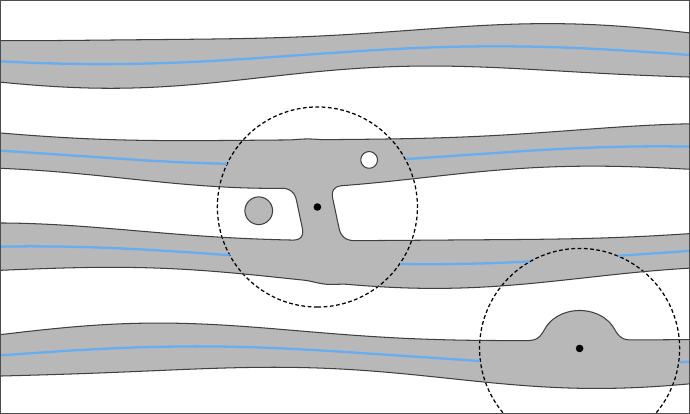}
		\caption{Schematic picture of Steps 1--4. The set $E$ is gray. Near the points of $\mathcal P$ the second fundamental form may be large, and $E$ may be irregular. Away from them, outside the dashed circles, $E$ is a union of thin slabs with almost flat faces, whose middle surface $\mathcal S$ is drawn in light blue.}
		\label{fig:slabs}
	\end{figure}

	\noindent\textit{Step 5: collapsing the slabs.}
	Let $\widetilde\delta$ be the convolution of the function $\min\{\delta,100S\}$ with a standard mollifier at scale $S$, so that $|\widetilde\delta-\min\{\delta,100S\}|\le S$, $|\nabla\widetilde\delta|\le1$ and $|D^2\widetilde\delta|\le C/S$. Fix a non-decreasing function $\vartheta\in C^\infty(\R;[0,1])$ with $\vartheta=0$ on $(-\infty,60]$ and $\vartheta=1$ on $[70,\infty)$, and set $\chi:=\vartheta(\widetilde\delta/S)$. Then we have
	\[
	\chi=0\ \text{ on }\{\delta\le59S\},\qquad \chi=1\ \text{ on }\{\delta\ge71S\},\qquad |\nabla\chi|\le C/S,\qquad |D^2\chi|\le C/S^2.
	\]
	By \eqref{eq:BS} and using the fact that $\varepsilon \leq 1/S$, we infer that the same bounds hold also for $\chi|_{\mathcal S}$ along $\mathcal{S}$. That is, $|\nabla^{\mathcal S}\chi|\le C/S$, and $|D^2_{\mathcal S}\chi|\le C$ on $\mathcal S$, since $D^2_{\mathcal S}\chi=P\,D^2\chi\,P-(\partial_{\nu_{\mathcal S}}\chi)\mathrm B_{\mathcal S}$, with $P$ the projection onto $T\mathcal S$. If $N=0$ we simply set $\chi\equiv1$.
	
	We define now $\Gamma^{\rm fix}:=\Gamma\cap\{\delta\le55S\}$ and $\Gamma^{\rm mov}:=\Gamma\cap\{\delta>55S\}$. By Step 2, every point $y\in\Gamma^{\rm mov}$ is a face point of a $E$-slab, with $|y-\sigma(y)|\le4R$ and $\delta(\sigma(y))>50S$. For $t\in[0,1)$ we define the map
	\[
	\Phi_t(y):=y\quad\text{for }y\in\Gamma^{\rm fix},\qquad
	\Phi_t(y):=\sigma(y)+\bigl(1-t\chi(\sigma(y))\bigr)\bigl(y-\sigma(y)\bigr)\quad\text{for }y\in\Gamma^{\rm mov}.
	\]
	If $55S<\delta(y)\le58S$, then $\delta(\sigma(y))<59S$, since $\delta$ is $1$-Lipschitz and $|y-\sigma(y)|\le4R<S$, so that $\chi(\sigma(y))=0$ and $\Phi_t(y)=y$. Hence, $\Phi_t$ is the identity on the open set $\Gamma\cap\{\delta<58S\}$, and it is given by the formula above on the open set $\Gamma\cap\{\delta>55S\}$. As these two sets cover $\Gamma$, the map $\Phi_t:\Gamma\to\TT$ is smooth in $(y,t)$, $\Phi_0=\mathrm{id}$, and $|\partial_t\Phi_t|\le4R$ by definition. We set $\Gamma_t:=\Phi_t(\Gamma)$, oriented by the continuity of the normal $\nu$, and we denote by $\nu_t$, $H_t$ and $\mathrm B_t$ its normal, mean curvature and second fundamental form. Notice that the definition of $\Phi_t$ doesn't depend on the local choice of $\nu_{\mathcal S}$. Moreover, it can also be rewritten as
	\[
	\Phi_t\bigl(X_i(\sigma)\bigr)=\sigma+h_{i,t}(\sigma)\,\nu_{\mathcal S}(\sigma),\qquad h_{i,t}:=(1-t\chi)h_i .
	\]
	Thus the part of $\Gamma_t$ that is moving is a union of normal graphs over $\mathcal S$ and each face is moving towards $\mathcal S$.

	Notice that the map $\Phi_t$ is injective for every $t\in[0,1)$. Indeed, assume that $\Phi_t(y)=\Phi_t(\hat y)=:\xi$. By definition, $\Phi_t(y)$ is either $y$ or a point in the interior of $E$, and the same holds for $\hat y$. Hence, if $\xi\in\Gamma$, then $y=\xi=\hat y$. Otherwise $y,\hat y\in\Gamma^{\rm mov}$, and the segments from $\xi$ to $\sigma(y)$ and to $\sigma(\hat y)$ are contained in the interior of $E$, so that $\sigma(y)$ and $\sigma(\hat y)$ lie in the same slab. By \eqref{eq:uniqueproj} we get $\sigma(y)=\sigma(\hat y)$, and since $h_{0,t}<0<h_{1,t}$ we conclude that $y=\hat y$. Since $\Gamma$ is compact and $\Phi_t$ is an immersion by the estimates below, we infer that $\Gamma_t$ is a smooth closed embedded hypersurface.
	
	We first estimate the functions $h_{i,t}$. Since
	$\nabla h_{i,t}=(1-t\chi)\nabla h_i-t\,h_i\nabla^{\mathcal S}\chi$, using the fact that $|\nabla h_i|\le C\theta_0$, $|h_i|\le4R$, $|\nabla^{\mathcal S}\chi|\le C/S$, $R/S\le\theta_0/32$, and the choice of $\theta_0$, we get
	\[
	|\nabla h_{i,t}|\le C\theta_0+CR/S\le1/10.
	\]
	Similarly,
	\[
	D^2h_{i,t}=(1-t\chi)D^2h_i-t\bigl(\nabla^{\mathcal S}\chi\otimes\nabla h_i
	+\nabla h_i\otimes\nabla^{\mathcal S}\chi\bigr)-t\,h_iD^2_{\mathcal S}\chi .
	\]
	The first term is bounded by $|D^2h_i|\le C\Theta$, by Step 4. The other two terms
	vanish outside the support of the derivatives of $\chi$, which is contained in the set
	$\mathcal T:=\mathcal S\cap\{59S\le\delta\le71S\}$, and they are bounded by a constant on $\mathcal{T}$.
	Hence we estimate
	\[
	|D^2h_{i,t}|\le C\bigl(\Theta+\mathbf 1_{\mathcal T}\bigr)\qquad\text{on }\sigma(\Gamma^{\rm mov}).
	\]
	Given $\sigma\in\sigma(\Gamma^{\rm mov})$, the point
	$\Phi_t(X_i(\sigma))=\sigma+h_{i,t}(\sigma)\nu_{\mathcal S}(\sigma)$ lies on the normal graph
	of $h_{i,t}$, which is contained in $\Gamma_t$. Since $|h_{i,t}|\le4R$ and
	$|\nabla h_{i,t}|\le1/10$, the first inequality in \eqref{eq:normalgraph}, together with
	$|\mathrm B_{\mathcal S}|+|\nabla^{\mathcal S}\mathrm B_{\mathcal S}|\le C\Theta$ from
	\eqref{eq:BS}--\eqref{eq:DBS}, gives
	\[
	\bigl|\mathrm B_t\bigl(\Phi_t(X_i(\sigma))\bigr)\bigr|
	\le C\bigl(|D^2h_{i,t}|+|\mathrm B_{\mathcal S}|+|\nabla^{\mathcal S}\mathrm B_{\mathcal S}|\bigr)(\sigma)
	\le C\bigl(\Theta+\mathbf 1_{\mathcal T}\bigr)(\sigma).
	\]
	
	We now integrate. Recall that surface $\Gamma_t$ is the union of $\Gamma^{\rm fix}$, where $\Phi_t$ is the identity, and of $\Phi_t(\Gamma^{\rm mov})$, which is covered by the normal graphs of $h_{0,t}$ and $h_{1,t}$ over $\sigma(\Gamma^{\rm mov})$. Using the fact that the area element of
	each normal graph is controlled by the one of $\mathcal S$ times a constant, by the area formula we have
	\[
	\int_{\Gamma_t}|\mathrm B_t|^2\,d\Hd
	\le\int_{\Gamma^{\rm fix}}|\II|^2\,d\Hd+C\int_{\mathcal S}\bigl(\Theta+\mathbf 1_{\mathcal T}\bigr)^2\,d\Hd
	\le\mathcal K+C\int_{\mathcal S}\Theta^2\,d\Hd+C\,\Hd(\mathcal T).
	\]
	Finally, if $\sigma\in\mathcal T$, we have that $|X_i(\sigma)-\sigma|\le4R$, hence using the fact that $\delta$ is $1$-Lipschitz
	$55S<\delta(X_i(\sigma))\le75S$. Therefore,
	$\mathcal T\subset\sigma\bigl(\Gamma\cap\{55S<\delta\le75S\}\bigr)$. The map
	$y\mapsto\sigma(y)$ is the inverse of the maps $X_i$, whose Jacobians are bounded away from zero, so its Jacobian is bounded above. Thus,
	\[
	\Hd(\mathcal T)\le C\,\Hd\bigl(\Gamma\cap\{\delta\le75S\}\bigr)\le CN\le C\mathcal K,
	\]
	by \eqref{eq:badarea} and \eqref{eq:Nbound}. Combining the above estimates with \eqref{eq:qbound}, we finally obtain
	\begin{equation}\label{eq:L2t}
		\int_{\Gamma_t}|\mathrm B_t|^2\,d\Hd\le C\mathcal K\qquad\text{for }0\le t<1 .
	\end{equation}

	\begin{figure}[h]
		\centering
		\begin{tabular}{cc}
			\includegraphics[width=.46\textwidth]{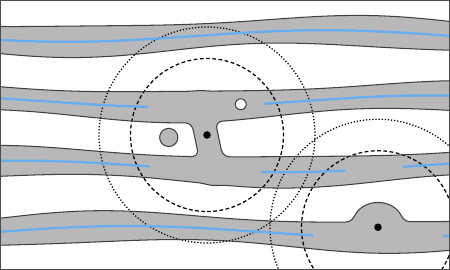} & \includegraphics[width=.46\textwidth]{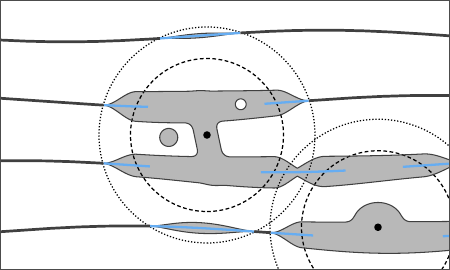}\\
			$t=0$ & $t\uparrow1$
		\end{tabular}
		\caption{The collapsing map of Step 5. Left: the initial configuration. Right: the limit configuration as $t\uparrow1$. Inside the dashed circles $\chi=0$ and $\Gamma$ does not move. Outside the dotted circles $\chi=1$, and the two faces of each slab collapse onto the middle surface $\mathcal S$ (dark lines). In between, the slabs are only partially collapsed.}
		\label{fig:collapse}
	\end{figure}

	\noindent\textit{Step 6: variation of the total mean curvature.}
	For a smooth family of closed oriented hypersurfaces $\Gamma_t=\Phi_t(\Gamma)$ with normal velocity $V_t:=\partial_t\Phi_t\cdot\nu_t$, using the case $r=1$ of Reilly's first variation formula for the integrals of the higher order mean curvatures (see \cite{Rei73}), we get
	\begin{equation}\label{eq:varH}
		\frac{d}{dt}\int_{\Gamma_t}H_t\,d\Hd=\int_{\Gamma_t}\bigl(H_t^2-|\mathrm B_t|^2\bigr)V_t\,d\Hd.
	\end{equation}
	Together with the bounds $|V_t|\le4R$ and $|H_t^2-|\mathrm B_t|^2|\le(d-1)|\mathrm B_t|^2$, by \eqref{eq:L2t} we estimate
	\begin{equation}\label{eq:Hstable}
		\Bigl|\int_{\Gamma_t}H_t\,d\Hd-\int_\Gamma H\,d\Hd\Bigr|\le4(d-1)R\int_0^t\!\!\int_{\Gamma_\tau}|\mathrm B_\tau|^2\,d\Hd\,d\tau\le C\mathcal K\qquad\text{for }0\le t<1 .
	\end{equation}
	Notice that for $d=2$ we have $H_t^2=|\mathrm B_t|^2$, so the integrand in \eqref{eq:varH} vanishes and $\int_{\Gamma_t}H_t\,d\Hd$ is constant along $t$, consistently with the Gauss--Bonnet theorem

	\noindent\textit{Step 7: cancellation as $t\uparrow1$.}
	We now split $\Gamma_t$ into three parts.
	
	First, the fixed part $\Gamma^{\rm fix}$ has area at most $CN$ by \eqref{eq:badarea}, and on $\Gamma^{\rm fix}$ we can bound $|H|\le\sqrt{d-1}\,M$. Thus, its contribution to $\int_{\Gamma_t}H_t$ is bounded by $CN$.
		
	Next, consider the images of the face points $y\in\Gamma^{\rm mov}$ with $\delta(\sigma(y))<71S$. They can be represented as graphs over $\mathcal S\cap\{\delta<71S\}$, which has area at most $CN$. Indeed, it is contained in $\sigma(\Gamma\cap\{\delta\le75S\})$, since $|X_i(\sigma)-\sigma|\le4R$, and the map $y\mapsto\sigma(y)$ has Jacobian bounded above, so that we can use \eqref{eq:badarea}. Thus, using \eqref{eq:normalgraph} and $\Theta\le C$, we infer that their curvature is bounded uniformly in $t$, so their contribution is also bounded by $CN$.
		
	Finally, consider the images of the face points $y\in\Gamma^{\rm mov}$ with $\delta(\sigma(y))\ge71S$. Over the set defined as $\mathcal U:=\{\sigma(y):y\in\Gamma^{\rm mov},\ \delta(\sigma(y))\ge71S\}$ we have that $\chi=1$. Thus this last part consists of the two graphs with heights $(1-t)h_0<0<(1-t)h_1$, converging to $\mathcal U$ in $C^2$ as $t\uparrow1$. Locally on $\mathcal U$, using the local choice of $\nu_{\mathcal S}$, the normal $\nu_t$ is close to $\nu_{\mathcal S}$ on the graph of $(1-t)h_1$ and to $-\nu_{\mathcal S}$ on the graph of $(1-t)h_0$. Therefore, their mean curvatures pulled back to $\mathcal U$ converge uniformly to $H_{\mathcal S}$ and to $-H_{\mathcal S}$, respectively, where $H_{\mathcal S}$ is the mean curvature of $\mathcal S$ with respect to $\nu_{\mathcal S}$. Their sum does not depend on the local choice of $\nu_{\mathcal S}$ and hence converges uniformly to zero on $\mathcal U$. Since $\Hd(\mathcal U)<\infty$, we conclude that the contribution of this part converges to zero.
		
	Therefore, we have $\limsup_{t\uparrow1}\bigl|\int_{\Gamma_t}H_t\,d\Hd\bigr|\le CN\le C\mathcal K$ by \eqref{eq:Nbound}, and together with \eqref{eq:Hstable} this proves \eqref{eq:curv}.
\end{proof}

We are now ready to prove the proposition.

\begin{proof}[Proof of Proposition \ref{prop:absorbtion}]
	Throughout the proof, $\nu=\nu_E$ is the outer normal, and $C,c>0$ denote constants depending only on $d,J,\overline m,\rho,R,K$, whose value may change from line to line. Increasing $K$, we may assume $K\ge2$. Since $|m|<\overline m$, we have $\frac{3J(1-\overline m^2)}{2}\le A^3\le\frac{3J}{2}$ and $1+m<2$. Moreover, $\cW(u)\le\mathcal D(u)$, since $1-m^2\le1$. By Lemma~\ref{lem:reg}, $v\in C^1(\TT)$, and $b$ is smooth in the interior of each phase and of class $C^1$ up to $\Gamma$ from each side.

	Set $h:=\min\{\rho/2,\,A/(16K)\}$ and define the tubular neighborhood
	\[
	U_h:=\{y+t\nu(y):\ y\in\Gamma,\ 0<t<h\}.
	\]
	For $y\in\Gamma$ and $0\le t\le h$ we always write $x:=y+t\nu(y)$. By the two-sided reach assumption, we have that the map $(y,t)\mapsto x$ is injective on $\Gamma\times[0,h]$, and on $U_h\subset\TT\setminus E$, so that $\ub=-(1+m)$ on $U_h$. Moreover, the principal curvatures of $\Gamma$ are bounded by $1/\rho$. Hence, we have that $dx=\det(\Id+t\II(y))\,dt\,d\Hd(y)$ on $U_h$, with $2^{1-d}\le\det(\Id+t\II(y))\le2^{d-1}$, and $|(\Id+t\II(y))^{-1}|\le2$.

	\noindent\textit{Step 1: the boundary mismatch.} We now show that
	\begin{equation}\label{eq:mismatch}
		\int_\Gamma|b-A\nu|^2\,d\Hd\le C\bigl(\cI(u)+\cH(u)\bigr).
	\end{equation}
	Recall that $\beta_0(r)=\frac{3A^2r-r^3}{2A^3}$ for $0\le r\le A$ and $\beta_0(r)=1$ for $r>A$. Hence, for all $0\le r\le A$ we have $1-\beta_0(r)=\frac12\bigl(1-\frac rA\bigr)^2\bigl(2+\frac rA\bigr)\ge\bigl(1-\frac rA\bigr)^2$ and $\beta_0(r)\ge\frac rA$. We first estimate $|b-A\nu|^2$ pointwise on $\Gamma$. If $b=0$, then we have $z=0$ and $|b-A\nu|^2=A^2(1-z\cdot\nu)$. If $0<|b|\le A$, then $z\cdot\nu=\beta_0(|b|)\,n\cdot\nu$ and
	\[
	|b-A\nu|^2=A^2\Bigl[\Bigl(1-\frac{|b|}{A}\Bigr)^2+2\,\frac{|b|}{A}\,(1-n\cdot\nu)\Bigr].
	\]
	If moreover $n\cdot\nu\ge0$, we get $1-z\cdot\nu=\bigl(1-\beta_0(|b|)\bigr)+\beta_0(|b|)(1-n\cdot\nu)\ge(1-|b|/A)^2+\frac{|b|}{A}(1-n\cdot\nu)$, while if $n\cdot\nu<0$ we have $|b-A\nu|^2\le2A^2\bigl(1+\frac{|b|}{A}|n\cdot\nu|\bigr)\le2A^2\bigl(1+\beta_0(|b|)|n\cdot\nu|\bigr)$. In both cases $|b-A\nu|^2\le2A^2(1-z\cdot\nu)$. If $|b|>A$ instead, then $z\cdot\nu=n\cdot\nu$ and $|b-A\nu|^2=(|b|-A)^2+2A|b|(1-z\cdot\nu)$. Therefore, since $|b|\le K$, in any case we have
	\[
	|b-A\nu|^2\le2A(A+K)(1-z\cdot\nu)+(|b|-A)_+^2\qquad\text{on }\Gamma .
	\]
	It remains to estimate $(|b|-A)_+^2$ on $\Gamma$. Fix $y\in\Gamma$ with $|b(y)|>A$. Since the segment $[y,x]$ is contained in $\overline{\TT\setminus E}$, where $|Db|\le K$, for $0\le t\le\min\{h,(|b(y)|-A)/(2K)\}$ we have $|b(x)|\ge|b(y)|-Kt\ge A+\frac12(|b(y)|-A)$, and thus $|b(x)|^2-A^2\ge A(|b(y)|-A)$. Since $|b(y)|-A\le K$, we infer
	\[
	\int_0^h\bigl(|b(x)|^2-A^2\bigr)_+\,dt\ge A\,(|b(y)|-A)\min\Bigl\{h,\frac{|b(y)|-A}{2K}\Bigr\}\ge\frac{A\min\{2h,1\}}{2K}\,(|b(y)|-A)^2 .
	\]
	Integrating over $\Gamma$ and using the lower bound on the Jacobian, we obtain
	\[
	\int_\Gamma(|b|-A)_+^2\,d\Hd\le C\int_{U_h}(|b|^2-A^2)_+\,dx\le C\cH(u).
	\]
	Since $\cI(u)=2J\int_\Gamma(1-z\cdot\nu)\,d\Hd$, this proves \eqref{eq:mismatch}.

	\noindent\textit{Step 2: the gradient of the mean curvature.} Since $\Gamma$ is of class $C^3$, we have $H\in C^1(\Gamma)$. Differentiating the Euler-Lagrange equation \eqref{eq:EL} along $\Gamma$, and recalling that $b=-\nabla v$, we get $J\nabla^\Gamma H=-2\nabla^\Gamma v=2b_{\tan}$. Since $b_{\tan}=(b-A\nu)_{\tan}$, by \eqref{eq:mismatch} we have
	\begin{equation}\label{eq:gradH}
		\int_\Gamma|\nabla^\Gamma H|^2\,d\Hd=\frac{4}{J^2}\int_\Gamma|b_{\tan}|^2\,d\Hd\le\frac{4}{J^2}\int_\Gamma|b-A\nu|^2\,d\Hd\le C\mathcal D(u).
	\end{equation}

	\noindent\textit{Step 3: the field $Z$ in the tubular neighborhood.} We call $y\in\Gamma$ a \emph{good point} if $|b(y)-A\nu(y)|\le A/16$, and we denote by $\Gamma'$ the set of good points. By \eqref{eq:mismatch}, we estimate
	\[
		\Hd(\Gamma\setminus\Gamma')\le256A^{-2}\int_\Gamma|b-A\nu|^2\,d\Hd\le C\mathcal D(u).
	\]
	We now define the vector field $Z$ on $\overline{U_h}$ as
	\[
	Z(x):=b(x)-(A-(1+m)t)\,\nu(y).
	\]
	The term $(1+m)t$ above accounts for the fact that, on optimal biased stripes, $|b|$ decreases with slope $1+m$ in the direction $\nu$ in the negative phase. By definition, the field $Z$ is $C^2$ in $U_h$ and of class $C^1$ up to $\Gamma$, $Z=b-A\nu$ on $\Gamma$, and $|Z|\le K+A$. Essentially, $Z$ measures how far $b$ is from the field of an optimal biased stripe, near $\Gamma$.

	\begin{figure}[h]
		\centering
		\input{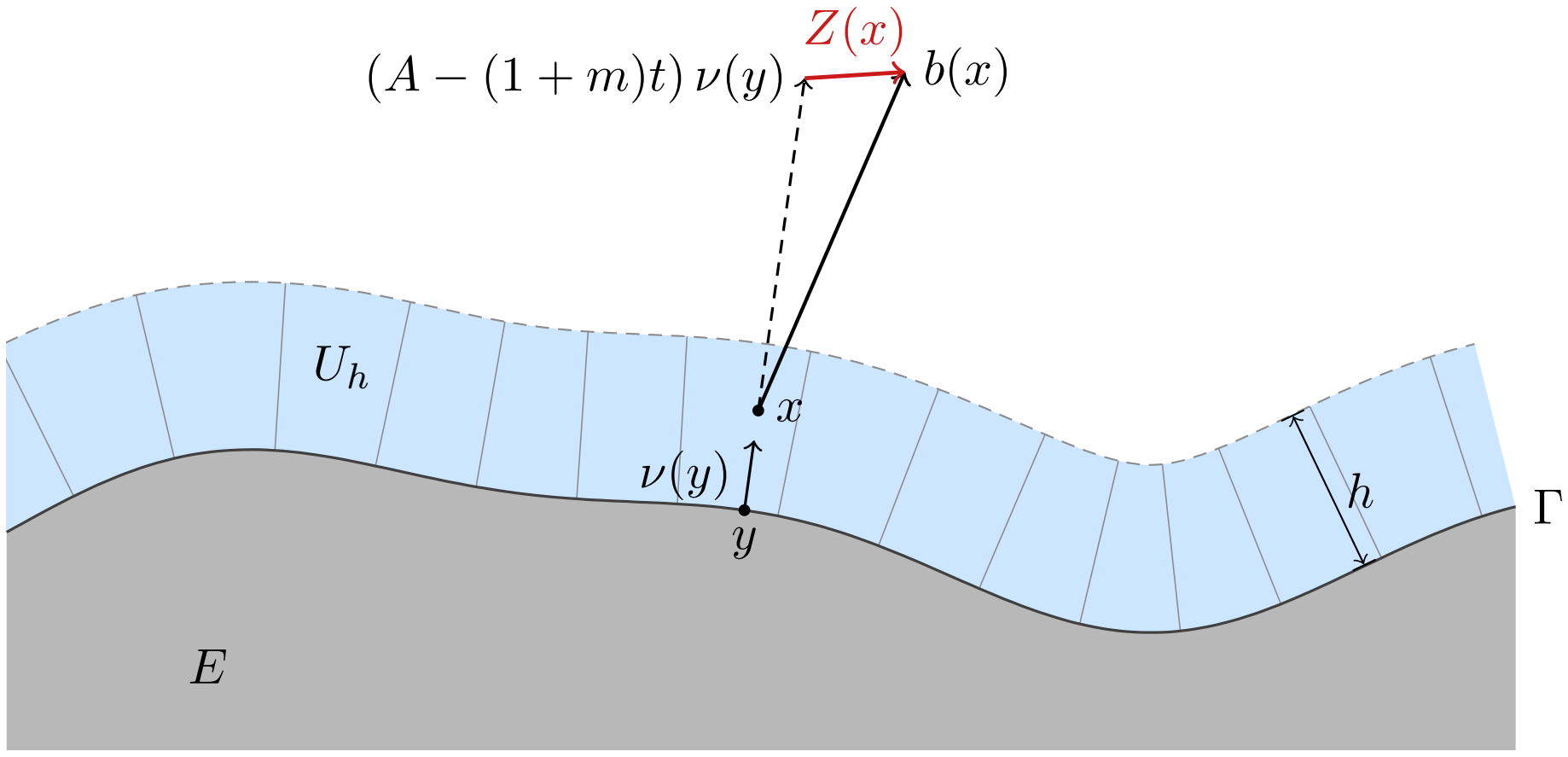}
		\caption{The tubular neighborhood $U_h$ (light blue) in the negative phase, and the field $Z(x)=b(x)-(A-(1+m)t)\,\nu(y)$ at a point $x=y+t\nu(y)\in U_h$. On optimal biased stripes we have $b(x)=(A-(1+m)t)\,\nu(y)$, and thus $Z=0$.}
		\label{fig:Z}
	\end{figure}

	Fix $y\in\Gamma'$ and $0<t\le h$. Since $|Db|\le K$ on the segment $[y,x]\subset\overline{\TT\setminus E}$ and $(1+m)h\le Kh\le A/16$, we have
	\[
	|Z(x)|\le|b(y)-A\nu(y)|+|b(x)-b(y)|+(1+m)t\le\frac{3A}{16},
	\]
	and thus $\frac34A\le|b(x)|\le\frac54A$. 
	Since $A-(1+m)t\ge\frac{15}{16}A$ by the choice of $h$, using the elementary inequality $\bigl|\frac{w}{|w|}-e\bigr|\le\frac{2|w-re|}{r}$, valid for $w\neq0$, $|e|=1$ and $r>0$, we also deduce that $|n(x)-\nu(y)|\le\frac3A|Z(x)|$, where we recall $n(x)=b(x)/|b(x)|$. Using the explicit expressions of the coefficients of $W$ given in Subsection~\ref{sec: ideas}, for $\frac34A\le|b|\le\frac54A$ the three coefficients of $W$ are bounded from below by $\frac{3}{32}A^2$ on $U_h$. Since $\ub=-(1+m)$ in $U_h$, if we estimate the difference of $Db$ from its rank-one structure in the optimal biased stripe, we obtain
	\begin{equation}\label{eq:WDb}
		|Db(x)-\ub\,n(x)\otimes n(x)|^2=\kappa^2+2|\zeta|^2+|M|^2\le\frac{64}{3A^2}\,W(x).
	\end{equation}
	Moreover, given $w\in T_y\Gamma$ we have that $Db(x)w=\bigl(Db(x)-\ub\,n(x)\otimes n(x)\bigr)w+\ub\,(n(x)\cdot w)\,n(x)$ and $|n(x)\cdot w|=|(n(x)-\nu(y))\cdot w|\le\frac3A|Z(x)|\,|w|$, hence
	\begin{equation}\label{eq:Dbtan}
		|Db(x)\,w|\le\Bigl(|Db(x)-\ub\,n(x)\otimes n(x)|+\frac6A|Z(x)|\Bigr)|w|\qquad\text{for every }w\in T_y\Gamma .
	\end{equation}
	Similarly, $\partial_t[t\mapsto Z(y+t\nu(y))]=(Db(x)-\ub\Id)\nu(y)$ and $|\nu(y)-(n(x)\cdot\nu(y))\,n(x)|\le|n(x)-\nu(y)|$ give
	\[
	\bigl|\partial_t[t\mapsto Z(y+t\nu(y))]\bigr|\le|Db(x)-\ub\,n(x)\otimes n(x)|+\frac6A|Z(x)| .
	\]
	Integrating in $t$ and using the fact that $6h/A\le1/4$, we infer
	\[
	\sup_{0\le s\le h}|Z(y+s\nu(y))|\le\frac43\Bigl(|b(y)-A\nu(y)|+\int_0^h|Db(x)-\ub\,n(x)\otimes n(x)|\,dt\Bigr),
	\]
	where the right-hand side depends only on $y$. By the Cauchy--Schwarz inequality and \eqref{eq:WDb}, the square of the left-hand side is bounded by $C|b(y)-A\nu(y)|^2+C\int_0^hW(x)\,dt$. We integrate over $y\in\Gamma'$ and $t\in(0,h)$. For $y\in\Gamma\setminus\Gamma'$ we use $|Z|\le K+A$ and the bound on $\Hd(\Gamma\setminus\Gamma')$. Since
	\[
	\int_\Gamma\int_0^hW(x)\,dt\,d\Hd(y)\le2^{d-1}\int_{U_h}W\,dx\le2^{d-1}\cW_-(u),
	\]
	by \eqref{eq:mismatch} and \eqref{eq:WDb} we conclude that
	\begin{equation}\label{eq:collar}
		\int_\Gamma\int_0^h|Z(x)|^2\,dt\,d\Hd(y)+\int_{\Gamma'}\int_0^h|Db(x)-\ub\,n(x)\otimes n(x)|^2\,dt\,d\Hd(y)+\Hd(\Gamma\setminus\Gamma')\le C\mathcal D(u).
	\end{equation}

	\noindent\textit{Step 4: the $L^2$ norm of $\II$.} Fix now $t\in(0,h)$. Recall that the map $y\mapsto Z(x)$ is of class $C^1$ on $\Gamma$. Moreover, we can write
	\[
	b(x)=\bigl(A-(1+m)t+Z(x)\cdot\nu(y)\bigr)\,\nu(y)+Z(x)_{\tan}.
	\]
	We differentiate this identity in $y$ along a $\tau\in T_y\Gamma$ and take the scalar product with a $\sigma\in T_y\Gamma$. We obtain
	\[
	\sigma\cdot Db(x)\bigl(\tau+t\II(y)\tau\bigr)=\bigl(A-(1+m)t+Z(x)\cdot\nu(y)\bigr)\,\sigma\cdot\II(y)\tau+\sigma\cdot\nabla^\Gamma_\tau Z_{\tan},
	\]
	where $\nabla^\Gamma_\tau Z_{\tan}$ is the covariant derivative of the tangent vector field $y\mapsto Z(x)_{\tan}$ on $\Gamma$. Let $\tau_1,\dots,\tau_{d-1}$ be an orthonormal basis of $T_y\Gamma$. Choosing $\tau=\tau_i$ and $\sigma=\tau_j$, multiplying the equality above by $\tau_j\cdot\II(y)\tau_i$ and summing over $i,j=1,\dots,d-1$, we get
	\[
	\bigl(A-(1+m)t+Z(x)\cdot\nu(y)\bigr)|\II(y)|^2=\sum_{i,j=1}^{d-1}\bigl(\tau_j\cdot\II(y)\tau_i\bigr)\,\tau_j\cdot Db(x)\bigl(\tau_i+t\II(y)\tau_i\bigr)-\langle\nabla^\Gamma Z_{\tan},\II\rangle(y).
	\]
	Notice that since $\Gamma$ has no boundary, integrating by parts and using the Codazzi equation $\diver_\Gamma\II=\nabla^\Gamma H$, we have
	\[
	\int_\Gamma\langle\nabla^\Gamma Z_{\tan},\II\rangle\,d\Hd=-\int_\Gamma Z_{\tan}\cdot\diver_\Gamma\II\,d\Hd=-\int_\Gamma Z_{\tan}\cdot\nabla^\Gamma H\,d\Hd .
	\]
	Recall that $|\II|\le K$ and $|Z|\le K+A$. By \eqref{eq:Dbtan} and the fact that $|\tau_i+t\II(y)\tau_i|\le\frac32$, the double sum above is bounded by $C|\II(y)|\bigl(|Db(x)-\ub\,n(x)\otimes n(x)|+|Z(x)|\bigr)$ if $y\in\Gamma'$, and by $C|\II(y)|$ if $y \in \Gamma \setminus \Gamma'$. Using also the fact that $A-(1+m)t\ge\frac{15}{16}A$, we get
	\begin{align*}
	\frac{15A}{16}\int_\Gamma|\II|^2\,d\Hd\le{}& C\int_\Gamma|\II(y)|\Bigl(\mathbf 1_{\Gamma'}(y)\,|Db(x)-\ub\,n(x)\otimes n(x)|+|Z(x)|\Bigr)\,d\Hd(y)\\
	&+C\int_{\Gamma\setminus\Gamma'}|\II|\,d\Hd+\int_\Gamma|Z(x)|\,|\nabla^\Gamma H(y)|\,d\Hd(y).
	\end{align*}
	We average this inequality over $t\in(0,h)$ and apply the Cauchy--Schwarz inequality on $\Gamma\times(0,h)$. By \eqref{eq:collar} first and then \eqref{eq:gradH}, we obtain
	\[
	\int_\Gamma|\II|^2\,d\Hd\le C\sqrt{\mathcal D(u)}\,\Bigl(\int_\Gamma|\II|^2\,d\Hd\Bigr)^{1/2}+C\mathcal D(u),
	\]
	and therefore,
	\begin{equation}\label{eq:IIL2}
		\int_\Gamma|\II|^2\,d\Hd\le C\mathcal D(u).
	\end{equation}

	\noindent\textit{Step 5: the $L^2$ norm of $\nabla^\Gamma\II$.} For smooth hypersurfaces of $\R^d$, using Simons' identity (see \cite{Sim68}) we get $\Delta_\Gamma\II=\nabla^\Gamma\nabla^\Gamma H+H\,\II^2-|\II|^2\,\II$. Taking the scalar product of the identity with $\II$, integrating by parts, and using the Codazzi equation $\diver_\Gamma\II=\nabla^\Gamma H$, we infer
	\[
	\int_\Gamma|\nabla^\Gamma\II|^2\,d\Hd=\int_\Gamma|\nabla^\Gamma H|^2\,d\Hd+\int_\Gamma\bigl(|\II|^4-H\tr(\II^3)\bigr)\,d\Hd .
	\]
	Since this identity involves only $\II$ and its first derivatives, it extends to $C^3$ hypersurfaces by approximation. Using the bounds $|\tr(\II^3)|\le|\II|^3$, $|H|\le\sqrt{d-1}\,|\II|$ and $|\II|\le K$, by \eqref{eq:gradH} and \eqref{eq:IIL2} we estimate
	\[
	\int_\Gamma|\nabla^\Gamma\II|^2\,d\Hd\le\int_\Gamma|\nabla^\Gamma H|^2\,d\Hd+(1+\sqrt{d-1})K^2\int_\Gamma|\II|^2\,d\Hd\le C\mathcal D(u).
	\]
	Together with \eqref{eq:mismatch} and \eqref{eq:IIL2}, this proves \eqref{eq:abs1}.

	\noindent\textit{Step 6: the total mean curvature.} Notice that the set $E$ satisfies the assumptions of Lemma~\ref{lem: curv} with $M=K$. Hence, using first \eqref{eq:curv} and then \eqref{eq:abs1}, we obtain
	\[
	\Bigl|\int_\Gamma H\,d\Hd\Bigr|\le C\int_\Gamma\bigl(|\II|^2+|\nabla^\Gamma\II|^2\bigr)\,d\Hd\le C\mathcal D(u).
	\]

	\noindent\textit{Step 7: the flux term.} Given a vector field $B$ of class $C^1$ we set
	\[
	Y[B]:=(\diver B)\,B-(DB)\,B,
	\]
	where we use the convention that $(DB)_{ij}=\partial_jB_i$. Notice that since $\diver b=\ub$ in each phase, we have $Y[b]=Y$ there. We now show two properties of $Y[B]$ that we are now going to use.

	First, on $\Gamma$ we have that the normal component of $Y[B]$ depends only on the values of $B$ on $\Gamma$. Indeed, if we write $\diver B=\diver_\Gamma B+\nu\cdot(DB)\nu$ and $B=B_{\tan}+(B\cdot\nu)\nu$, the two terms containing the normal derivative $(DB)\nu$ cancel, and it remains
	\[
	Y[B]\cdot\nu=(B\cdot\nu)\,\diver_\Gamma B-\nu\cdot(DB)B_{\tan}\qquad\text{on }\Gamma,
	\]
	which involves only derivatives of $B$ tangential to $\Gamma$.

	Second, if the field $B$ is of class $C^2$, the terms with second derivatives cancel in $\diver Y[B]$, and we get $\diver Y[B]=(\diver B)^2-\tr\bigl((DB)^2\bigr)$. 
	
	We now use that $\nabla[f(|B|)]=\frac{f'(|B|)}{|B|}(DB)^TB$ and the second property above to compute, for $B$ of class $C^2$,
	\begin{equation*}
		\diver\bigl(f(|B|)\,Y[B]\bigr)=f(|B|)\bigl((\diver B)^2-\tr((DB)^2)\bigr)+\frac{f'(|B|)}{|B|}\bigl((\diver B)\,B\cdot(DB)B-B\cdot(DB)^2B\bigr).
	\end{equation*}
	The right-hand side is a quadratic form in $DB$ with coefficients $f(|B|)$ and $\frac{f'(|B|)}{|B|}B_iB_j$. Recalling that $f(r)=\frac{r^2}{6}$ for $r\le A$ and $f(r)=\frac{2A^3}{3r}-\frac{A^4}{2r^2}$ for $r>A$, we have $\frac{f'(r)}{r}=\frac13$ for $r\le A$ and $\frac{f'(r)}{r}=\frac{A^4}{r^4}-\frac{2A^3}{3r^3}$ for $r>A$. In particular, these coefficients are Lipschitz functions of $B$ on bounded sets (in the values of $B$). Thus, if $B_0,B_1$ are two vector fields of class $C^2$ with the property that $|B_0|,|B_1|\le2A+K$, we can estimate
	\begin{equation}\label{eq:quadratic}
		\Bigl|\diver\bigl(f(|B_1|)\,Y[B_1]\bigr)-\diver\bigl(f(|B_0|)\,Y[B_0]\bigr)\Bigr|\le C\bigl(|DB_0|+|DB_1|\bigr)|D(B_1-B_0)|+C|B_1-B_0|\,|DB_0|^2 .
	\end{equation}

	We now fix $\varphi\in C^\infty(\R)$ with $0\le\varphi\le1$, $\varphi(0)=1$, $\varphi=0$ on $[h/2,+\infty)$, and $|\varphi'|\le4/h$. We define on $\overline{U_h}$ the vector fields
	\[
	B_0(x):=A\,\nu(y),\qquad B_1(x):=B_0(x)+\varphi(t)\,Z(x).
	\]
	Both fields are of class $C^2$ in $U_h$ by definition, and of class $C^1$ up to $\Gamma$. They satisfy $|B_0|=A$, $|B_1|\le2A+K$, $B_1=B_0$ for $t\ge h/2$, and $B_1=b$ on $\Gamma$. Hence, $f(|B_1|)Y[B_1]-f(|B_0|)Y[B_0]$ vanishes near the outer boundary of $U_h$. We now apply the divergence theorem on the set $\{y+t\nu(y):\ y\in\Gamma,\ s<t<h\}$ and let $s\downarrow0$ using that both fields $B_0$ and $B_1$ are continuous up to $\Gamma$ and that their divergences are bounded. Since the outer normal on $\Gamma$ is $-\nu$, we get
	\begin{align*}
	&\int_\Gamma\bigl(f(|B_1|)\,Y[B_1]-f(|B_0|)\,Y[B_0]\bigr)\cdot\nu\,d\Hd\\
	&\qquad=-\int_{U_h}\Bigl(\diver\bigl(f(|B_1|)\,Y[B_1]\bigr)-\diver\bigl(f(|B_0|)\,Y[B_0]\bigr)\Bigr)\,dx .
	\end{align*}
	Using that $B_1=b$ on $\Gamma$ and $Y[b]=Y$ in $\TT\setminus E$, by the first property above we have that $f(|B_1|)Y[B_1]\cdot\nu=f(|b|)Y\cdot\nu$ on $\Gamma$, whose integral over $\Gamma$ is by definition $\cF(u)$. Moreover, $B_0=A\nu$ on $\Gamma$, so that $(B_0)_{\tan}=0$ and $\diver_\Gamma B_0=AH$, which gives $f(|B_0|)Y[B_0]\cdot\nu=f(A)A^2H=\frac{A^4}{6}H$. Thus, by \eqref{eq:quadratic}, using the bound $|\varphi Z|\le K+A$ and the fact that $|DB_1|\le|DB_0|+|D(\varphi Z)|$, we infer
	\[
	\Bigl|\cF(u)-\frac{A^4}{6}\int_\Gamma H\,d\Hd\Bigr|\le C\int_{U_h}\Bigl(\bigl(|DB_0|+|D(\varphi Z)|\bigr)|D(\varphi Z)|+|DB_0|^2\Bigr)\,dx .
	\]
	Therefore, to conclude it remains only to estimate the right-hand side. Since $DB_0(x)\nu(y)=0$ and $DB_0(x)\bigl(\tau+t\II(y)\tau\bigr)=A\,\II(y)\tau$ for $\tau\in T_y\Gamma$, we have $|DB_0(x)|\le2A|\II(y)|$. Hence, by \eqref{eq:IIL2}, we estimate
	\[
	\int_{U_h}|DB_0|^2\,dx\le C\int_\Gamma|\II|^2\,d\Hd\le C\mathcal D(u).
	\]
	In a similar way, recall that $DZ(x)\nu(y)=\partial_t[t \mapsto Z(y+t\nu(y))]=(Db(x)-\ub\Id)\nu(y)$ and
	\[
	DZ(x)\bigl(\tau+t\II(y)\tau\bigr)=Db(x)\bigl(\tau+t\II(y)\tau\bigr)-(A-(1+m)t)\,\II(y)\tau\qquad\text{for }\tau\in T_y\Gamma.
	\]
	By Step 3 and \eqref{eq:Dbtan}, for $y\in\Gamma'$ we infer $|DZ(x)|\le C\bigl(|Db(x)-\ub\,n(x)\otimes n(x)|+|Z(x)|+|\II(y)|\bigr)$, while $|DZ(x)|\le C$ for $y\in\Gamma\setminus\Gamma'$. Since $|D(\varphi Z)|\le|DZ|+\frac4h|Z|$, using \eqref{eq:collar} and \eqref{eq:IIL2} we estimate
	\[
	\int_{U_h}|D(\varphi Z)|^2\,dx\le C\mathcal D(u).
	\]
	By the Cauchy--Schwarz inequality, we finally conclude that $\bigl|\cF(u)-\frac{A^4}{6}\int_\Gamma H\,d\Hd\bigr|\le C\mathcal D(u)$. Together with Step 6, this proves \eqref{eq:abs2}.
\end{proof}


\begin{thebibliography}{9}
\bibitem[AAC01]{AAC01} G.~Alberti, L.~Ambrosio and X.~Cabr\'e, \emph{On a long-standing conjecture of E.~De Giorgi: symmetry in 3D for general nonlinearities and a local minimality property}, Acta Appl.\ Math.\ \textbf{65} (2001), 9--33.
\bibitem[ABCT20]{ABCT20} S.~Alama, L.~Bronsard, R.~Choksi and I.~Topaloglu, \emph{Droplet phase in a nonlocal isoperimetric problem under confinement}, Commun. Pure Appl. Anal. \textbf{19} (2020), no.~1, 175--202.
\bibitem[ABDM03]{ABDM03} G.~Alberti, G.~Bouchitt\'e and G.~Dal Maso, \emph{The calibration method for the Mumford--Shah functional and free-discontinuity problems}, Calc.\ Var.\ Partial Differential Equations \textbf{16} (2003), 299--333.
\bibitem[ACC22]{ACC22} E.~Acerbi, C.-N.~Chen and Y.~S.~Choi, \emph{Stability of lamellar configurations in a nonlocal sharp interface model}, SIAM J. Math. Anal. \textbf{54} (2022), no.~1, 558--594.
\bibitem[ACO09]{ACO} G.~Alberti, R.~Choksi and F.~Otto, \emph{Uniform energy distribution for an isoperimetric problem with long-range interactions}, J.\ Amer.\ Math.\ Soc.\ \textbf{22} (2009), no.~2, 569--605.
\bibitem[AFM13]{AFM} E.~Acerbi, N.~Fusco, M.~Morini, \emph{Minimality via second variation for a nonlocal isoperimetric problem}, Comm.\ Math.\ Phys.\ \textbf{322} (2013), 515--557.
\bibitem[BC14]{BC14} M.~Bonacini and R.~Cristoferi, \emph{Local and global minimality results for a nonlocal isoperimetric problem on $\mathbb{R}^N$}, SIAM J. Math. Anal. \textbf{46} (2014), no.~4, 2310--2349.
\bibitem[Cab20]{Cab20} X.~Cabr\'e, \emph{Calibrations and null-Lagrangians for nonlocal perimeters and an application to the viscosity theory}, Ann.\ Mat.\ Pura Appl.\ \textbf{199} (2020), 1979--1995.
\bibitem[CCA15]{CCA15} B.~Chacko, C.~Chalmers and A.~J.~Archer, \emph{Two-dimensional colloidal fluids exhibiting pattern formation}, J. Chem. Phys. \textbf{143} (2015), 244904.
\bibitem[CiSp13]{CiSp13} M.~Cicalese and E.~Spadaro, \emph{Droplet minimizers of an isoperimetric problem with long-range interactions}, Comm. Pure Appl. Math. \textbf{66} (2013), no.~8, 1298--1333.
\bibitem[CMW11]{CMW11} R.~Choksi, M.~Mara\v{s} and J.~F.~Williams, \emph{2D phase diagram for minimizers of a Cahn--Hilliard functional with long-range interactions}, SIAM J. Appl. Dyn. Syst. \textbf{10} (2011), no.~4, 1344--1362.
\bibitem[CP10]{CP10} R.~Choksi and M.~A.~Peletier, \emph{Small volume fraction limit of the diblock copolymer problem: I. Sharp-interface functional}, SIAM J. Math. Anal. \textbf{42} (2010), no.~3, 1334--1370.
\bibitem[CP11]{CP11} R.~Choksi and M.~A.~Peletier, \emph{Small volume fraction limit of the diblock copolymer problem: II. Diffuse-interface functional}, SIAM J. Math. Anal. \textbf{43} (2011), no.~2, 739--763.
\bibitem[CR03]{CR03} R.~Choksi and X.~Ren, \emph{On the derivation of a density functional theory for microphase separation of diblock copolymers}, J. Stat. Phys. \textbf{113} (2003), nos.~1--2, 151--176.
\bibitem[CR25]{CR25} O.~Chodosh and I.~Ruohoniemi, \emph{On minimizers in the liquid drop model}, Comm. Pure Appl. Math. \textbf{78} (2025), 366--381.
\bibitem[Cri18]{Cri18} R.~Cristoferi, \emph{On periodic critical points and local minimizers of the Ohta--Kawasaki functional}, Nonlinear Anal. \textbf{168} (2018), 81--109.
\bibitem[CS07]{CS} R.~Choksi and P.~Sternberg, \emph{On the first and second variations of a nonlocal isoperimetric problem}, J.\ Reine Angew.\ Math.\ \textbf{611} (2007), 75--108.
\bibitem[Dal18]{Dal18} J.~Dalphin, \emph{Uniform ball property and existence of optimal shapes for a wide class of geometric functionals}, Interfaces Free Bound.\ \textbf{20} (2018), 211--260.
\bibitem[DKR22]{DKR22} S.~Daneri, A.~Kerschbaum and E.~Runa, \emph{One-dimensionality of the minimizers for a diffuse interface generalized antiferromagnetic model in general dimension}, J. Funct. Anal. \textbf{283} (2022), no.~12, 109715.
\bibitem[DPM14]{DPM14} G.~De Philippis and F.~Maggi, \emph{Sharp stability inequalities for the Plateau problem}, J.\ Differential Geom.\ \textbf{96} (2014), 399--456.
\bibitem[DPP09]{DPP09} G.~De Philippis and E.~Paolini, \emph{A short proof of the minimality of Simons cone}, Rend.\ Sem.\ Mat.\ Univ.\ Padova \textbf{121} (2009), 233--241.
\bibitem[DR19]{DR19} S.~Daneri and E.~Runa, \emph{Exact periodic stripes for minimizers of a local/nonlocal interaction functional in general dimension}, Arch. Ration. Mech. Anal. \textbf{231} (2019), no.~1, 519--589.
\bibitem[DR20]{DR20} S.~Daneri and E.~Runa, \emph{Pattern formation for a local/nonlocal interaction functional arising in colloidal systems}, SIAM J. Math. Anal. \textbf{52} (2020), no.~3, 2531--2560.
\bibitem[DR24]{DR24} S.~Daneri and E.~Runa, \emph{A rigorous approach to pattern formation for isotropic isoperimetric problems with competing nonlocal interactions}, preprint, arXiv:2406.13773 (2024).
\bibitem[dR69]{dR69} G.~de Rham, \emph{On the area of complex manifolds}, in: Global Analysis (Papers in Honor of K.~Kodaira), Univ.\ Tokyo Press, Tokyo, 1969, 141--148.
\bibitem[DFMSS26]{DFMSS26} G.~Di Fratta, C.~B.~Muratov, T.~M.~Simon and V.~V.~Slastikov, \emph{Uniqueness and radial symmetry of magnetic skyrmions}, preprint, arXiv:2611.02141 (2026).
\bibitem[Fed59]{Fed59} H.~Federer, \emph{Curvature measures}, Trans.\ Amer.\ Math.\ Soc.\ \textbf{93} (1959), 418--491.
\bibitem[FFMMM15]{FFMMM15} A.~Figalli, N.~Fusco, F.~Maggi, V.~Millot and M.~Morini, \emph{Isoperimetry and stability properties of balls with respect to nonlocal energies}, Comm. Math. Phys. \textbf{336} (2015), no.~1, 441--507.
\bibitem[FHLS25]{FHLS25} J.~Fischer, S.~Hensel, T.~Laux and T.~M.~Simon, \emph{The local structure of the energy landscape in multiphase mean curvature flow: weak-strong uniqueness and stability of evolutions}, J.\ Eur.\ Math.\ Soc., published online first (2025), DOI 10.4171/JEMS/1577.
\bibitem[Fio26]{Fio26} A.~Fiorini, \emph{Local and global minimality of the lamella for the anisotropic Ohta--Kawasaki energy}, preprint, arXiv:2604.13736 (2026).
\bibitem[FL19]{FL19} R.~L.~Frank and E.~H.~Lieb, \emph{Periodic energy minimizers for a one-dimensional liquid drop model}, Lett. Math. Phys. \textbf{109} (2019), no.~9, 2069--2081.
\bibitem[FLS26]{FLS26} R.~L.~Frank, M.~Lewin and R.~Seiringer, \emph{Liquid drop model for nuclear matter in the low density limit}, Comm. Pure Appl. Math. (2026), e70039.
\bibitem[GLL06]{GLL06} A.~Giuliani, J.~L.~Lebowitz and E.~H.~Lieb, \emph{Ising models with long-range antiferromagnetic and short-range ferromagnetic interactions}, Phys. Rev. B \textbf{74} (2006), 064420.
\bibitem[GLL09]{GLL09} A.~Giuliani, J.~L.~Lebowitz and E.~H.~Lieb, \emph{Periodic minimizers in 1D local mean field theory}, Comm. Math. Phys. \textbf{286} (2009), no.~1, 163--177.
\bibitem[GLL09b]{GLL09b} A.~Giuliani, J.~L.~Lebowitz and E.~H.~Lieb, \emph{Modulated phases of a one-dimensional sharp interface model in a magnetic field}, Phys.\ Rev.\ B \textbf{80} (2009), 134420.
\bibitem[GLS14]{GLS14} A.~Giuliani, E.~H.~Lieb and R.~Seiringer, \emph{Formation of stripes and slabs near the ferromagnetic transition}, Comm. Math. Phys. \textbf{331} (2014), no.~1, 333--350.
\bibitem[GMS13]{GMS13} D.~Goldman, C.~B.~Muratov and S.~Serfaty, \emph{The $\Gamma$-limit of the two-dimensional Ohta--Kawasaki energy. I. Droplet density}, Arch. Ration. Mech. Anal. \textbf{210} (2013), no.~2, 581--613.
\bibitem[GMS14]{GMS14} D.~Goldman, C.~B.~Muratov and S.~Serfaty, \emph{The $\Gamma$-limit of the two-dimensional Ohta--Kawasaki energy. Droplet arrangement via the renormalized energy}, Arch. Ration. Mech. Anal. \textbf{212} (2014), no.~2, 445--501.
\bibitem[GR19]{GR19} M.~Goldman and E.~Runa, \emph{On the optimality of stripes in a variational model with non-local interactions}, Calc. Var. Partial Differential Equations \textbf{58} (2019), no.~3, Paper No.~103.
\bibitem[GS16]{GS16} A.~Giuliani and R.~Seiringer, \emph{Periodic striped ground states in Ising models with competing interactions}, Comm. Math. Phys. \textbf{347} (2016), no.~3, 983--1007.
\bibitem[GT01]{GT} D.~Gilbarg and N.~S.~Trudinger, \emph{Elliptic Partial Differential Equations of Second Order}, Classics in Mathematics, Springer, Berlin, 2001.
\bibitem[H\'el94]{Hel94} F.~H\'elein, \emph{In\'egalit\'e isop\'erim\'etrique et calibration}, Ann.\ Inst.\ Fourier (Grenoble) \textbf{44} (1994), 1211--1218.
\bibitem[HL26]{HL26} S.~Hensel and T.~Laux, \emph{The quantitative isoperimetric inequality: a calibration argument}, preprint, arXiv:2606.17172 (2026).
\bibitem[HL82]{HL82} R.~Harvey and H.~B.~Lawson, Jr., \emph{Calibrated geometries}, Acta Math.\ \textbf{148} (1982), 47--157.
\bibitem[JP17]{JP17} V.~Julin and G.~Pisante, \emph{Minimality via second variation for microphase separation of diblock copolymer melts}, J. Reine Angew. Math. \textbf{729} (2017), 81--117.
\bibitem[Jul14]{Jul14} V.~Julin, \emph{Isoperimetric problem with a Coulomb repulsive term}, Indiana Univ. Math. J. \textbf{63} (2014), no.~1, 77--89.
\bibitem[Ker22]{Ker22} A.~Kerschbaum, \emph{Striped patterns for generalized antiferromagnetic functionals with power law kernels of exponent smaller than $d+2$}, Nonlinear Anal. \textbf{216} (2022), 112724.
\bibitem[KM13]{KM13} H.~Kn\"upfer and C.~B.~Muratov, \emph{On an isoperimetric problem with a competing nonlocal term I: The planar case}, Comm. Pure Appl. Math. \textbf{66} (2013), no.~7, 1129--1162.
\bibitem[KM14]{KM14} H.~Kn\"upfer and C.~B.~Muratov, \emph{On an isoperimetric problem with a competing nonlocal term II: The general case}, Comm. Pure Appl. Math. \textbf{67} (2014), no.~12, 1974--1994.
\bibitem[KMN16]{KMN16} H.~Kn\"upfer, C.~B.~Muratov and M.~Novaga, \emph{Low density phases in a uniformly charged liquid}, Comm. Math. Phys. \textbf{345} (2016), no.~1, 141--183.
\bibitem[KMN20]{KMN20} H.~Kn\"upfer, C.~B.~Muratov and M.~Novaga, \emph{Emergence of nontrivial minimizers for the three-dimensional Ohta--Kawasaki energy}, Pure Appl. Anal. \textbf{2} (2020), no.~1, 1--21.
\bibitem[LM94]{LM94} G.~Lawlor and F.~Morgan, \emph{Paired calibrations applied to soap films, immiscible fluids, and surfaces or networks minimizing other norms}, Pacific J.\ Math.\ \textbf{166} (1994), 55--83.
\bibitem[LN03]{LiNirenberg} Y.~Y.~Li and L.~Nirenberg, \emph{Estimates for elliptic systems from composite material}, Comm.\ Pure Appl.\ Math.\ \textbf{56} (2003), no.~7, 892--925.
\bibitem[Mag12]{Mag} F.~Maggi, \emph{Sets of Finite Perimeter and Geometric Variational Problems}, Cambridge Univ.\ Press, 2012.
\bibitem[MM01]{MM01} M.~G.~Mora and M.~Morini, \emph{Local calibrations for minimizers of the Mumford--Shah functional with a regular discontinuity set}, Ann.\ Inst.\ H.\ Poincar\'e Anal.\ Non Lin\'eaire \textbf{18} (2001), 403--436.
\bibitem[MS14]{MS14} M.~Morini and P.~Sternberg, \emph{Cascade of minimizers for a nonlocal isoperimetric problem in thin domains}, SIAM J. Math. Anal. \textbf{46} (2014), no.~3, 2033--2051.
\bibitem[MS26]{MS26}C.~B.~Muratov and T.~M.~Simon, \emph{Wigner crystallization in the plane}, preprint, arXiv:2612.00414 (2026).
\bibitem[Mu93]{Mu93} S.~M\"uller, \emph{Singular perturbations as a selection criterion for periodic minimizing sequences}, Calc. Var. Partial Differential Equations \textbf{1} (1993), no.~2, 169--204.
\bibitem[Mur10]{Mur10} C.~B.~Muratov, \emph{Droplet phases in non-local Ginzburg--Landau models with Coulomb repulsion in two dimensions}, Comm.\ Math.\ Phys.\ \textbf{299} (2010), 45--87.
\bibitem[OK86]{OK86} T.~Ohta and K.~Kawasaki, \emph{Equilibrium morphology of block copolymer melts}, Macromolecules \textbf{19} (1986), no.~10, 2621--2632.
\bibitem[Pag20]{Pag20} V.~Pagliari, \emph{Halfspaces minimise nonlocal perimeter: a proof via calibrations}, Ann.\ Mat.\ Pura Appl.\ \textbf{199} (2020), 1685--1696.
\bibitem[Reg26]{R} D.~Reggiani, \emph{Global minimality of lamellae for isotropic Ohta--Kawasaki and Yukawa energies}, preprint, arXiv:2610.08485 (2026).
\bibitem[Rei73]{Rei73} R.~C.~Reilly, \emph{Variational properties of functions of the mean curvatures for hypersurfaces in space forms}, J.\ Differential Geom.\ \textbf{8} (1973), 465--477.
\bibitem[RW00]{RW00} X.~Ren and J.~Wei, \emph{On the multiplicity of solutions of two nonlocal variational problems}, SIAM J. Math. Anal. \textbf{31} (2000), no.~4, 909--924.
\bibitem[RW03]{RW03} X.~Ren and J.~Wei, \emph{On energy minimizers of the diblock copolymer problem}, Interfaces Free Bound. \textbf{5} (2003), no.~2, 193--238.
\bibitem[RW05]{RW05} X.~Ren and J.~Wei, \emph{Wriggled lamellar solutions and their stability in the diblock copolymer problem}, SIAM J. Math. Anal. \textbf{37} (2005), no.~2, 455--489.
\bibitem[Sim68]{Sim68} J.~Simons, \emph{Minimal varieties in Riemannian manifolds}, Ann.\ of Math.\ (2) \textbf{88} (1968), 62--105.
\bibitem[Spa09]{Spa09} E.~N.~Spadaro, \emph{Uniform energy and density distribution: diblock copolymers' functional}, Interfaces Free Bound. \textbf{11} (2009), no.~3, 447--474.
\bibitem[ST11]{ST} P.~Sternberg and I.~Topaloglu, \emph{On the global minimizers of a nonlocal isoperimetric problem in two dimensions}, Interfaces Free Bound.\ \textbf{13} (2011), no.~1, 155--169.
\bibitem[Stradner04]{Stradner04} A.~Stradner, H.~Sedgwick, F.~Cardinaux, W.~C.~K.~Poon, S.~U.~Egelhaaf and P.~Schurtenberger, \emph{Equilibrium cluster formation in concentrated protein solutions and colloids}, Nature \textbf{432} (2004), 492--495.
\bibitem[Wir36]{Wir36} W.~Wirtinger, \emph{Eine Determinantenidentit\"at und ihre Anwendung auf analytische Gebilde in euklidischer und Hermitescher Ma\ss bestimmung}, Monatsh.\ Math.\ Phys.\ \textbf{44} (1936), 343--365.
\end{thebibliography}
\end{document}